\documentclass[11pt,a4paper]{article}

\usepackage{amsmath}
\usepackage{amssymb}
\usepackage{amsfonts}

\usepackage[utf8]{inputenc}

\usepackage{graphicx}
\usepackage[autostyle]{csquotes}
\usepackage[linktocpage]{hyperref}
\usepackage{fullpage}
\usepackage{slashed}
\usepackage{mathtools}
\usepackage{indentfirst}
\usepackage{bm}
\usepackage{mathrsfs} 
\usepackage{authblk}
\usepackage{tikz}
\usepackage{float}

\usepackage{enumitem}

\allowdisplaybreaks

\newtheorem{Defn}{Definition}
\newtheorem{Thm}{Theorem}

\newtheorem{Lem}{Lemma}
\newtheorem{Cor}{Corollary}
\newtheorem{Rmk}{Remark}
\newtheorem{Conj}{Conjecture}

\newcommand{\nat}{\mathbb{N}}
\newcommand{\intg}{\mathbb{Z}}
\newcommand{\rational}{\mathbb{Q}}

\newcommand{\complex}{\mathbb{C}}

\newcommand{\lb}{\left(}
\newcommand{\rb}{\right)}
\newcommand{\lsb}{\left[}
\newcommand{\rsb}{\right]}
\newcommand{\lac}{\left\{}
\newcommand{\rac}{\right\}}

\newcommand{\ptl}{\partial}

\newcommand{\RN}[1]{%
  \textup{\uppercase\expandafter{\romannumeral#1}}}

	\newcommand{\rotsimeq}{\rotatebox[origin=c]{90}{$\simeq$}}

\title{A supergroup series for knot complements II}
\author{John Chae}
\date{}  

\begin{document}

\maketitle

\begin{abstract}

This is a companion paper to the previous work that generalizes the super $F_K$ invariant associated with $sl(2|1)$ to all torus knots through an efficient algorithm. We analyze the classical and root-of-unity limits of the super $F_K$ for these knots, observing distinct differences from the $sl(2)$ case. Furthermore, we extend the super $\hat{Z}$ invariant in the presence of a loop operator and derive a defect Dehn surgery formula. Finally, we provide a physical interpretation of the super $F_K$ for torus knots.

\end{abstract}

\tableofcontents

\section{Introduction}

Categorification of link invariants has been a fruitful program that has deepened and broadened our understanding of quantum topology~\cite{CF} (see \cite{A,S} for survey). Beginning with the advent of Khovanov homology, which categorifies the (colored) Jones polynomials of links~\cite{K1,K2}, a series of constructions has extended this idea to other invariants—most notably $sl(N)$ link homology~\cite{KR1}, which categorifies the $sl(N)$ polynomial, and HOMFLY homology~\cite{KR2}, which categorifies the HOMFLY polynomial. Some homological theories admit multiple computational approaches. For instance, alongside the original matrix factorization formulation of~\cite{KR2}, there are formulations via braid varieties~\cite{Trinh} and the (local) Hilbert scheme of points~\cite{ORS}\footnote{These alternative approaches apply only to specific classes of links.}. Another notable example is the alternative categorification of the colored Jones polynomials developed in~\cite{BW,CK}. Together, these examples highlight the multi-faceted character of link homology theories.
\newline

A major challenge in this program has been categorifying the Witten–Reshetikhin–Turaev (WRT) invariant of closed $3$-manifolds $Y$. Evaluated at roots of unity, the WRT invariant lacks manifest integrality to serve directly as the graded Euler characteristic of a homology theory; a categorification strategy was proposed in~\cite{K3,EQ}. From physics, a three-dimensional supersymmetric quantum field theory arising from six dimensions predicted the existence of a $q$-series with integer coefficients related to the WRT invariant~\cite{GPV,GPPV}. Denoted $\hat{Z}_b(q)$ and labeled by $\mathrm{Spin}^c$ structures $b$ of $Y$, this invariant is associated with the Lie algebra $\mathfrak{sl}(2)$ and defines a topological invariant of $Y$ that broadly generalizes~\cite{LZ}. It was conjectured that $\hat{Z}_b(q)$ decomposes the WRT invariant as a linear combination—a conjecture proved for a broad class of $3$-manifolds in~\cite{Mu}—and that $\hat{Z}_b(q)$ itself arises as the graded Euler characteristic of a categorifying homology theory.
\newline

A generalization to $3$-manifolds with torus boundary—in particular, plumbed knot complements—was achieved in~\cite{GM}, yielding a two-variable series invariant $F_K(x,q)$ for the complement of a knot $K$ (see \cite{C5} for a survey).
\newline

Motivated by $\hat{Z}_b$, extensions to Lie superalgebras were introduced in~\cite{FP}. For $\mathfrak{sl}(2\vert{}1)$, a new $q$-series denoted $\hat{Z}_{b,c}(q)$ carries two labels $(b,c) \in \mathrm{Spin}^c(Y) \times \mathrm{Spin}^c(Y)$. For plumbed $3$-manifolds $Y(\Gamma)$, $\hat{Z}_{b,c}(q)$ was shown to decompose a quantum invariant of $Y(\Gamma)$ constructed in~\cite{H}.
\newline

The super $\hat{Z}_{b,c}$ was further generalized to knot complements in~\cite{C} as a three-variable series invariant:
$$
F_K  (y,z,q) = c + \sum_{ \substack{m,n \in \intg_{\geq 0}^2 \\ (m,n) \neq (0,0)}} f_{m,n}(K; q) \lb \frac{y^m}{z^n} - \frac{z^n}{y^m} \rb \quad \in \intg + q^{\Delta}\intg[q^{-1},q]] [[y/z, (y/z)^{-1} ]].
$$
While several properties of $F_K(y,z,q)$ were analzyed and explicit examples were computed for the torus knots $T(2,2l+1)$ ($l \in \mathbb{Z}_{>0}$), the structure of the $F_{T(2,2l+1)}$ remained mysterious. Moreover, the existing algorithm for $F_{T(2,2l+1)}(y,z,q)$ was complicated and inefficient, neither clarifying these structural features nor extending readily to general torus knots.
\newline

In this paper, we present an efficient algorithm for all torus knots $T(s,t)$ ($\gcd(s,t)=1$) in the three-sphere. This simple algorithm uncovers the hidden structural features of $F_{T(2,2l+1)}(y,z,q)$ including other torus knots. It enables us to analyze the classical and root-of-unity limits of $F_{T(s,t)}(y,z,q)$, revealing marked differences from the $\mathfrak{sl}(2)$ series $F_K(x,q)$. Furthermore, from the general structure of the super-series for $T(s,t)$, we reveal its underlying physical connections. We also extend $\hat{Z}_{b,c}(q)$ on closed plumbed $3$-manifolds to incorporate a loop operator and derive the corresponding Dehn surgery formula.
\newline

\noindent\textbf{Acknowledgment.} I thank Giorgi Butbaia and Toby Saunders-A'Court.
\newline

\noindent\textbf{AI Delcaration.} The core ideas, results, and text of this paper were developed and written by the author. A LLM was used for Remark 3 and polishing the paper.

\section{Background}

We begin with a closed manifold and then move on to a knot complement. A closed oriented plumbed 3-manifold $Y$ is described by a weighted graph $\Gamma$. It consists of vertices $\lac v_i \rac$ and edges. The former carry integer weights $\lac k_i \rac$ whereas the latter carry weight $1$. This plumbing graph data is summarized by an adjacency matrix $B$, which is a symmetric and whose size is set by the number of vertices $s$ of $\Gamma$:
$$
B_{i,j} = \begin{cases}
k_i , \quad v_i = v_j \\
1 , \quad v_i , v_j \quad \text{connected}\\
0 , \quad \text{otherwise}
\end{cases}
$$
In this paper, we assume that plumbing graphs are trees. An interpretation of $\Gamma$ is that each vertex $v_i$ represents an $S^1$-bundle over $S^2$ whose Euler number is $k_i$. An edge between two vertices represents gluing two $S^1$-bundles by cutting out a $D^2$ from each base space and attaching the two $T^2$ boundaries. Another useful interpretation is a surgery link $L(\Gamma)$ obtained by replacing a vertex with a $k_i$-framed unknot and an edge with a Hopf link between two unknots. Hence $L(\Gamma)$ is always a tree link. Applying Dehn surgery (see Section 6.3) on $L(\Gamma)$ results in the same $Y$. The first homology of $Y(\Gamma)$ is
$$
H_1 (Y(\Gamma)) \cong \intg^s / B \intg^s .
$$
If $B$ is nondegenerate, $Y$ is a rational homology sphere. When $B$ is negative definite, we refer to $Y$ as a negative definite plumbed 3-manifold.
\newline

\indent A plumbed 3-manifold can be represented by different plumbing graphs that are related by a set of Kirby-Neumann moves in Figure 1. In \cite{Ki,N,FR}, it was shown that two plumbing graphs $\Gamma$ and $\Gamma^{\prime}$ represent the same 3-manifold $Y(\Gamma) \simeq Y(\Gamma^{\prime})$ if and only if they are related by a sequence of these moves.   
\newline

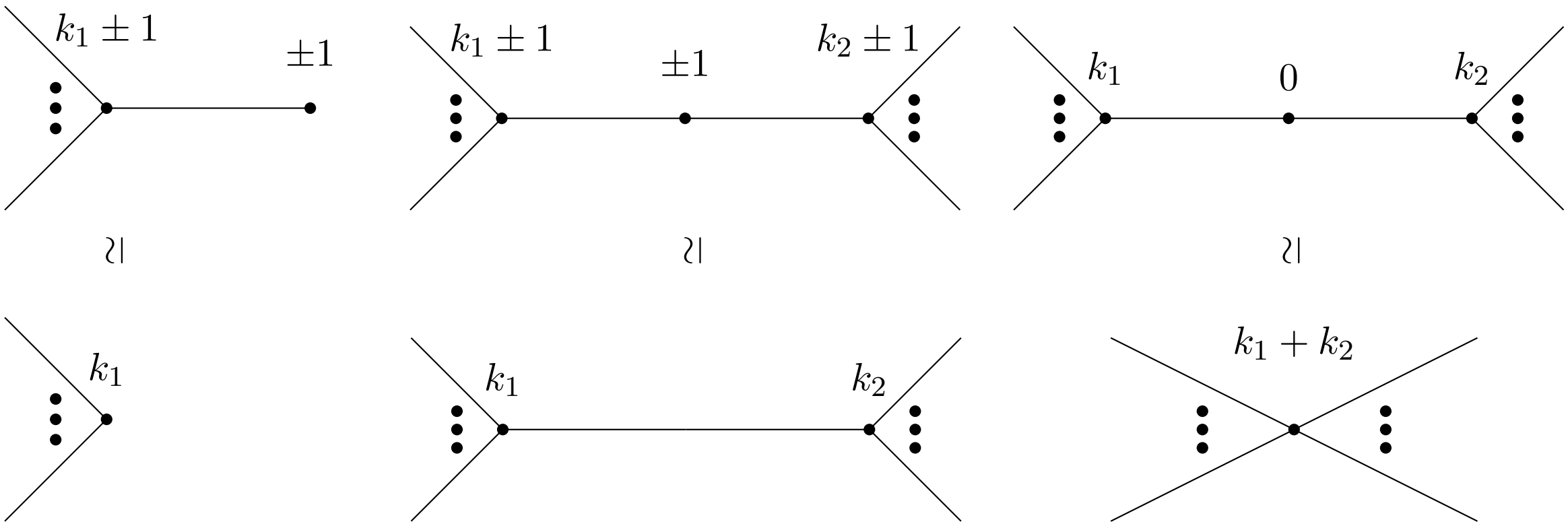
\begin{figure}[t!]
\begin{tikzpicture}[scale=1]
\tikzstyle{every node}=[draw,shape=circle]

\draw (0,0) node[circle,fill,inner sep=1pt,label=above:$k_1 \pm 1$](){};
\draw (0,0)  -- (2,0) node[circle,fill,inner sep=1pt,label=above:$\pm 1$](){};

\draw (0,0)  -- (-1,1); 
\draw (0,0)  -- (-1,-1); 

\draw (-0.5,0.2) node[circle,fill,inner sep=1pt](){};
\draw (-0.5,0) node[circle,fill,inner sep=1pt](){};
\draw (-0.5,-0.2) node[circle,fill,inner sep=1pt](){};

\end{tikzpicture}
\quad
\begin{tikzpicture}[scale=0.9]
\tikzstyle{every node}=[draw,shape=circle]

\draw (0,0) node[circle,fill,inner sep=1pt,label=above:$ \pm 1$](){};
\draw (0,0)  -- (-2,0) node[circle,fill,inner sep=1pt,label=above:$k_1 \pm 1$](){};
\draw (0,0)  -- (2,0) node[circle,fill,inner sep=1pt,label=above:$k_2 \pm 1$](){};

\draw (2,0)  -- (3,1); 
\draw (2,0)  -- (3,-1);

\draw (-2,0)  -- (-3,1); 
\draw (-2,0)  -- (-3,-1);

\draw (-2.5,0.2) node[circle,fill,inner sep=1pt](){};
\draw (-2.5,0) node[circle,fill,inner sep=1pt](){};
\draw (-2.5,-0.2) node[circle,fill,inner sep=1pt](){};

\draw (2.5,0.2) node[circle,fill,inner sep=1pt](){};
\draw (2.5,0) node[circle,fill,inner sep=1pt](){};
\draw (2.5,-0.2) node[circle,fill,inner sep=1pt](){};

\end{tikzpicture}
\quad
\begin{tikzpicture}[scale=0.9]
\tikzstyle{every node}=[draw,shape=circle]

\draw (0,0) node[circle,fill,inner sep=1pt,label=above:$ 0$](){};
\draw (0,0)  -- (-2,0) node[circle,fill,inner sep=1pt,label=above:$k_1$](){};
\draw (0,0)  -- (2,0) node[circle,fill,inner sep=1pt,label=above:$k_2 $](){};

\draw (2,0)  -- (3,1); 
\draw (2,0)  -- (3,-1);

\draw (-2,0)  -- (-3,1); 
\draw (-2,0)  -- (-3,-1);

\draw (-2.5,0.2) node[circle,fill,inner sep=1pt](){};
\draw (-2.5,0) node[circle,fill,inner sep=1pt](){};
\draw (-2.5,-0.2) node[circle,fill,inner sep=1pt](){};

\draw (2.5,0.2) node[circle,fill,inner sep=1pt](){};
\draw (2.5,0) node[circle,fill,inner sep=1pt](){};
\draw (2.5,-0.2) node[circle,fill,inner sep=1pt](){};

\end{tikzpicture}

\begin{tikzpicture}[scale=1]
\hspace{1cm}
\rotsimeq

\hspace{5.5cm}

\rotsimeq

\hspace{5.7cm}

\rotsimeq
\end{tikzpicture}

\begin{tikzpicture}[scale=1]
\tikzstyle{every node}=[draw,shape=circle]

\draw (0,0) node[circle,fill,inner sep=1pt,label=above:$k_1$](){};

\draw (0,0)  -- (-1,1); 
\draw (0,0)  -- (-1,-1); 

\draw (-0.5,0.2) node[circle,fill,inner sep=1pt](){};
\draw (-0.5,0) node[circle,fill,inner sep=1pt](){};
\draw (-0.5,-0.2) node[circle,fill,inner sep=1pt](){};

\end{tikzpicture}
\hspace{2.3cm}
\begin{tikzpicture}[scale=0.9]
\tikzstyle{every node}=[draw,shape=circle]

\draw (0,0)  -- (-2,0) node[circle,fill,inner sep=1pt,label=above:$k_1$](){};
\draw (0,0)  -- (2,0) node[circle,fill,inner sep=1pt,label=above:$k_2 $](){};

\draw (2,0)  -- (3,1); 
\draw (2,0)  -- (3,-1);

\draw (-2,0)  -- (-3,1); 
\draw (-2,0)  -- (-3,-1);

\draw (-2.5,0.2) node[circle,fill,inner sep=1pt](){};
\draw (-2.5,0) node[circle,fill,inner sep=1pt](){};
\draw (-2.5,-0.2) node[circle,fill,inner sep=1pt](){};

\draw (2.5,0.2) node[circle,fill,inner sep=1pt](){};
\draw (2.5,0) node[circle,fill,inner sep=1pt](){};
\draw (2.5,-0.2) node[circle,fill,inner sep=1pt](){};

\end{tikzpicture}
\hspace{1.2cm}
\begin{tikzpicture}[scale=0.9]
\tikzstyle{every node}=[draw,shape=circle]

\draw (0,0) node[circle,fill,inner sep=1pt,label=above:$ k_1 + k_2 $](){};

\draw (0,0)  -- (2,1);
\draw (0,0)  -- (2,-1);

\draw (0,0)  -- (-2,1);
\draw (0,0)  -- (-2,-1);

\draw (1,0.2) node[circle,fill,inner sep=1pt](){};
\draw (1,0) node[circle,fill,inner sep=1pt](){};
\draw (1,-0.2) node[circle,fill,inner sep=1pt](){};

\draw (-1,0.2) node[circle,fill,inner sep=1pt](){};
\draw (-1,0) node[circle,fill,inner sep=1pt](){};
\draw (-1,-0.2) node[circle,fill,inner sep=1pt](){};

\end{tikzpicture}

\caption{Kirby-Neumann moves on plumbing trees. Move 1: blow up/down (left), move 2: absorption/desorption  (middle), move 3: fusion/fission (right).}
\end{figure}

A well known class of plumbed 3-manifolds consists of Seifert fibered manifolds. Their graphs are star-shaped; they consist of one central vertex of degree $\geq 2$~\footnote{Degree of a vertex is number of legs emanating from it. Degree two case is a Lens space (a special Seifert fibered manifold).} and finite number of legs attached to the central vertex. The degrees of the vertices on the legs are one or two. These legs correspond to the singular fibers of the manifold. The graph data can be summarized as follows:
$$
M \lb b \bigg| \frac{a_1}{b_1} , ..., \frac{a_n}{b_n} \rb,\qquad gcd(a_i,b_i)=1
$$
$$
e = b + \sum_{i=1}^{n} \frac{a_i}{b_i} \in \rational, \qquad ( b \in \intg )
$$
where $e$ is the Euler number, $b$ is the weight of the central vertex, $n$ is the number of singular fibers and $(a_i , b_i )$ are called the Seifert invariants. Their continued fraction expansions yield the weights of the vertices on the legs.
$$
\frac{b_i}{a_i} = 
k^{i}_1 -\cfrac{1}{k^{i}_2 -\cfrac{1}{\ddots - \frac{1}{k^{i}_s}}}.
$$
where $s$ depends on the singular fibers. A vertex attached to the central vertex has weight $-k^{i}_1$ and the last vertex on the same leg has weight $-k^{i}_s$.  
\newline
\indent For negative definite plumbed 3-manifolds, $b<0$ and $0< a_i < b_i $. It was shown in \cite{NR} that the sign of $e$ determines the positive or negative definiteness of the manifold (converse also holds).
\newline
The $\intg HS^3$ condition is
$$
e \prod_{i=1}^{n} b_i = \pm 1.
$$
This subclass of manifolds are denoted by $\Sigma ( b_1, \cdots, b_n)$.
\newline

Plumbed knot complements, more generally, plumbed 3-manifolds with a torus boundary, are represented by a weighted graph $\Gamma$ with one distinguished vertex $v_{\ast}$~\cite{GM}. This vertex represents the torus boundary. We are interested in the case where the degree of $v_{\ast}$ is one. From the viewpoint of the surgery link $L(\Gamma)$ described above, an unknot corresponding to $v_{\ast}$ acts as a spectator during the surgery operation. Furthermore, removing $v_{\ast}$ and the edge connecting it to $\Gamma$ represents an ambient plumbed 3-manifold $Y(\hat{\Gamma})$. 
\newline
\indent Additional data describing a knot is the framing, which takes values in $\intg$. Roughly speaking, this value characterizes the twisting of a longitude of the knot around the knot. This information is captured by the weight $k_{v_{\ast}}$ of $v_{\ast}$. This is called the \textit{graph framing}. Therefore, the complement of a plumbed knot in $Y(\hat{\Gamma})$ is specified by $(\Gamma , v_{\ast})$. A simple example is shown in Figure 2. The Neumann moves in Figure 1 apply to plumbing graphs of knots with the condition that the vertices of the graph need to be regular vertices. Throughout this paper, we will focus on plumbing graphs whose $B$ is (weakly) negative definite.
\newline

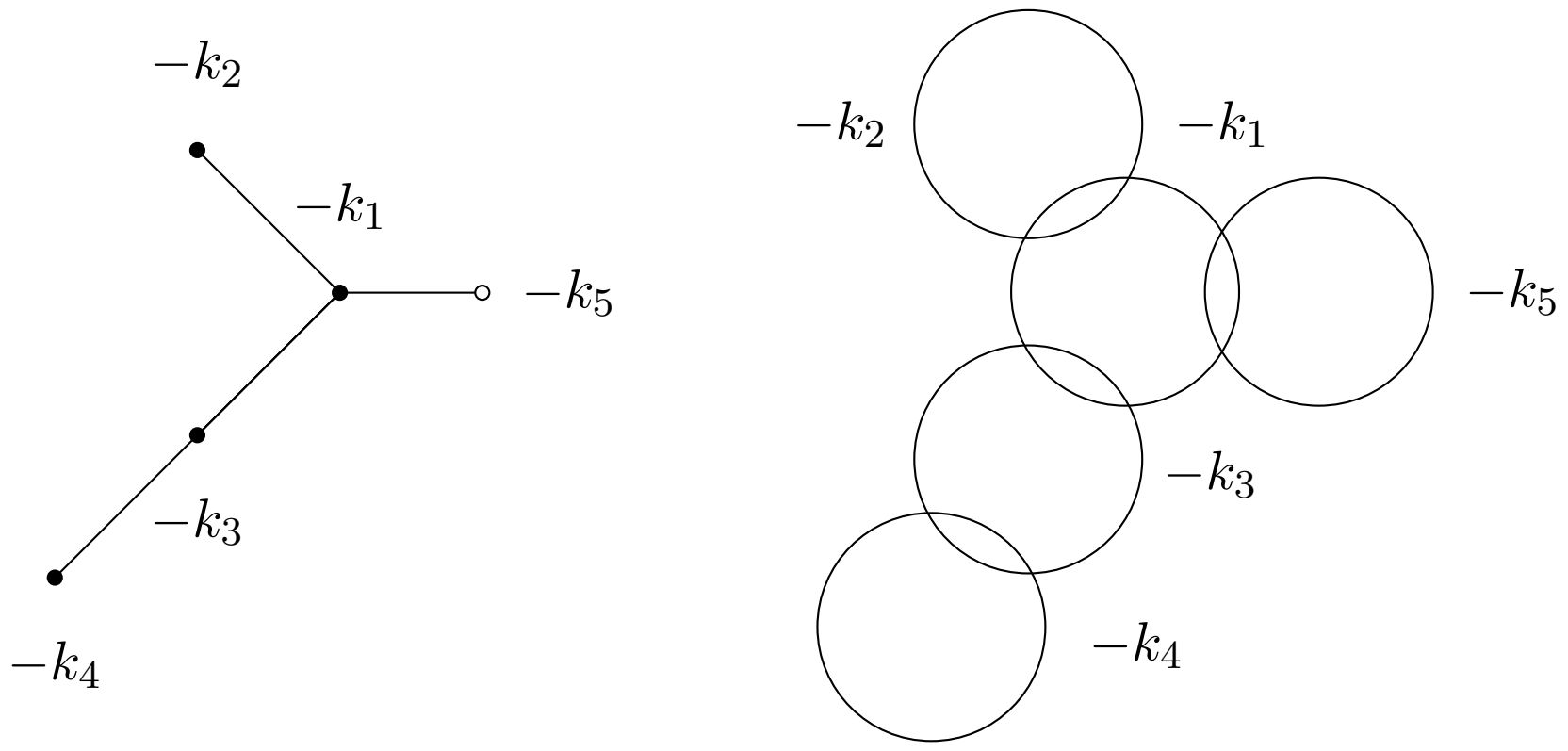
\begin{figure}[t!]
\begin{center}
\begin{tikzpicture}[scale=1]
\centering
\tikzstyle{every node}=[draw,shape=circle]

\draw (0,0) node[circle,fill,inner sep=1pt,label=above:$-k_1$](){};
\draw (0,0)  -- (1,0) node[circle,fill=white,inner sep=1pt,label=right:$-k_5$](){};
\draw (0,0)  -- (-1,1) node[circle,fill,inner sep=1pt,label=above:$-k_2$](){};
\draw (0,0)  -- (-1,-1) node[circle,fill,inner sep=1pt,label=below:$-k_3$](){};
\draw (0,0)  -- (-2,-2) node[circle,fill,inner sep=1pt,label=below:$-k_4$](){};

\end{tikzpicture}
\qquad
\begin{tikzpicture}[scale=0.8]
\centering

\draw (0,0) circle (1cm);
\draw (-0.85,1.47) circle (1cm);
\draw (-0.85,-1.47) circle (1cm);
\draw (-1.7,-2.94) circle (1cm);
\draw (1.7,0) circle (1cm);

\node at (0.85,1.47) {$-k_1$};
\node at (-2.5,1.47) {$-k_2$};
\node at (0.75,-1.6) {$-k_3$};
\node at (0.1,-3.1) {$-k_4$};
\node at (3.4,0) {$-k_5$};

\end{tikzpicture}

\end{center}
\caption{A plumbing graph $\Gamma$ of a knot $\subset S^3$ (left) and corresponding surgery link $L(\Gamma)$. The linking between two link components is the Hopf link. This link diagram can be transformed into a knot diagram through the Kirby moves.}
\end{figure}

We next review the super $\hat{Z}$~\cite{FP} and the super $F_K$~\cite{C} associated with the complex $sl(2|1)$. The former is an element of a ring of power series with integer coefficients:
$$
\hat{Z}^{sl(2|1)}_{b,c}[Y; q]  \in \rational + q^{\Delta_{b,c}}\intg[[q]],\qquad |q|<1,
$$
In case of a particular class of closed oriented 3-manifolds called plumbed manifolds $Y = Y(\Gamma)$, it was shown in \cite{FP} that the super $\hat{Z}$ is given by
\begin{equation}
\hat{Z}_{b,c}[Y(\Gamma); q] = (-1)^{\pi}  \prod_{v \in V} \int\limits_{\Omega} \frac{dy_v}{i2\pi y_v}\frac{dz_v}{i2\pi z_v} \lb \frac{y_v - z_v}{(1-y_v)(1-z_v)} \rb^{2- \text{deg}(v_s)} \bigg|_{\alpha_i} \Theta_{b,c}(\vec{y},\vec{z},q),
\end{equation}
\begin{equation*}
\Theta_{b,c}  = \sum_{\substack{ \vec{l_1} \in B \intg^s + \vec{b} \\ \vec{l_2} \in B \intg^s + \vec{c}}} q^{(\vec{l_1}, B^{-1} \vec{l_2}) } \prod_{v \in V} y_{v}^{l_{1,v}}z_{v}^{l_{2,v}}, 
\end{equation*}
where $V$ is the vertex set of $\Gamma$, $\pi$ is the number of positive eigenvalues of $B$ and $\alpha_i$ indicates a (good) chamber($i=\pm$). Further, $\Omega$ is an integration contour tied to a choice of $\alpha_i$ chamber.
\newline 

\noindent The super $\hat{Z}$ (1) is associated with the 3-manifold invariant constructed from the super quantum group at roots of unity~\cite{H}. The topological invariance of (1) was proven in \cite{C}.
\begin{Rmk} The super $\hat{Z}_{b,c}$ is independent of a choice of a good chamber $\alpha_{\pm}$ (see Section 6.3 for details). 
\end{Rmk}
\begin{Rmk} The above integrations are equivalent to picking constant terms in the integrand after its series expansion.
\end{Rmk}

\noindent \underline{Generic plumbing graphs} A notion of genericity of plumbing graphs was introduced in \cite{FP}. The definition states that, for a plumbing graph containing at least one vertex whose degree is greater than two, the graph does not admit a splitting $V|_{\text{deg}\neq 2} = U \sqcup W$ such that if $i\in U$ and $j\in W$, then $B^{-1}_{ij}=0$, where $V|_{\text{deg}\neq 2}$ denotes the set of vertices whose degrees are not equal to two.
\newline

\noindent \underline{Good Chambers} The integration contour $\Omega$ in (1) is equivalent to the choice of an expansion chamber $\alpha_i$. In order for the super $\hat{Z}$ (1) to yield a well defined power series, a (generic) plumbing graph containing at least one vertex of degree greater than two must have good chambers. The condition for the existence of good chambers is~\cite{FP}: If there exists a vector
$$
\alpha_i = \pm 1, \qquad i \in V|_{\text{deg}\neq 2}
$$
such that 
\begin{equation*}
X_{ij} : = -B^{-1}_{ij} \alpha_i \alpha_j,\quad i,j \in  V|_{\text{deg}> 2}
\end{equation*}
is \textit{copositive} and
\begin{align*}
B^{-1}_{ij} \alpha_i \alpha_j & \leq 0 ,\qquad \forall i \in  V|_{\text{deg}=1},\qquad j \in  V|_{\text{deg}\neq 2}\\
B^{-1}_{ij} \alpha_i \alpha_j & < 0 ,\qquad \forall i,j \in  V|_{\text{deg}=1},\qquad i \neq j
\end{align*}
The matrix $X$ is called \textit{copositive} if for any vector $v$ such that $v_i \geq 0, \forall i$, with at least one $v_i \neq 0$ and have $\sum_{i,j} X_{ij} v_i v_j >0$. 
\newline

If a good chamber $\alpha$ exists for a generic plumbing graph, then there are exactly two such chambers and the domains of $y_i$ and $z_i$ corresponding to a vertex $v_i$ are given by
\begin{equation}
deg(i) = 1 : \begin{cases}
|y_i|^{\alpha_i} < 1\\
|z_i|^{\alpha_i} > 1
\end{cases} \qquad
deg(i) > 2 : \bigg|\frac{y_i}{z_i}\bigg|^{\alpha_i} < 1.
\end{equation}
This translates to the following allowed expansions. For vertices $i \in V$ of degree $\text{deg}(i) = 2+ K > 2$,  expansions are
\begin{equation}
\lb \frac{(1-y_i)(1-z_i)}{y_i - z_i} \rb^K = 
\begin{cases}
(z_i -1)^K (1- y_{K}^{-1})^K \sum\limits_{r = 0}^{\infty}  \frac{(r +1)(r +2)\cdots (r +K-1)}{(K-1)!} \lb\frac{z_i}{y_i}\rb^r, & |y_i | > |z_i|\\
(1- z_{K}^{-1})^K (1- y_{K})^K \sum\limits_{r = 0}^{\infty}  \frac{(r +1)(r +2)\cdots (r +K-1)}{(K-1)!} \lb\frac{y_i}{ z_i }\rb^r, & |z_i | > |y_i|.\\
\end{cases}
\end{equation}
For vertices $i \in V$ of degree $\text{deg}(i)=1$, expansions are
\begin{equation}
\frac{y_i - z_i}{(1-y_i)(1-z_i)} = 
\begin{cases}
1+ \sum\limits_{r=1}^{\infty} y_{i}^{r} + \sum\limits_{r=1}^{\infty} z_{i}^{-r} , &  |y_i | < 1 , |z_i|>1 \\
-1- \sum\limits_{r=1}^{\infty} y_{i}^{-r} - \sum\limits_{r=1}^{\infty} z_{i}^{r} , &  |y_i| > 1 , |z_i|<1 . \\
\end{cases}
\end{equation}
\newline

For a plumbed knot complement $Y_K =(\Gamma_K, v_s)$ with a generic $\Gamma_K$ admitting good chambers $\alpha_i$, $i=\pm$ and a weakly negative definite $\Gamma_K$, the corresponding super series invariant was introduced in \cite{C}.
\begin{align}
\hat{Z}^{(\alpha_i)}_{b,c}(Y_K; y , z , n,m,q) & = (-1)^{\pi} \lb \frac{y-z}{(1-y)(1-z)} \rb^{1-\text{deg}(v_s)}\bigg|_{\alpha_i} \prod_{\substack{ v \in V \\ v \neq v_s } } \int\limits_{\Omega} \frac{dy_v}{i2\pi y_v}\frac{dz_v}{i2\pi z_v}\\
& \times \lb \frac{y_v - z_v}{(1-y_v)(1-z_v)} \rb^{2- \text{deg}(v_s)}\bigg|_{\alpha_i}  \Theta_{b,c}(\vec{y},\vec{z},q),\nonumber\\
\Theta_{b,c}(\vec{y},\vec{z},q) & = \sum_{\substack{ \vec{l_1} \in B \intg^s + \vec{b} \\ \vec{l_2} \in B \intg^s + \vec{c}}} q^{(\vec{l_1}, B^{-1} \vec{l_2}) } \prod_{v \in V} y_{v}^{l_{1,v}}z_{v}^{l_{2,v}},\nonumber
\end{align}
where the last components of $\vec{n} \in \vec{l_1} = B \vec{n} + \vec{b} $  and  $\vec{m} \in \vec{l_2} = B \vec{m} + \vec{c} $ are  $n$ and $m$, respectively.\\
\noindent The complete series invariant is given by the sum of the two chamber contributions
\begin{equation}
\hat{Z}_{b,c} [Y_K; y , z , n,m,q] = \hat{Z}^{(\alpha_+)}_{b,c}[Y_K; y , z , n,m,q] + \hat{Z}^{(\alpha_-)}_{b,c}[Y_K; y , z , n,m,q].
\end{equation}
\newline
\noindent It was shown that (6) reduces to a three variable series denoted by $F_K (y,z,q)$. The general form of super $F_K (y,z,q)$ is
$$
F_K  (y,z,q) = c + \sum_{ \substack{m,n \in \intg_{\geq 0}^2 \\ (m,n) \neq (0,0)}} f_{m,n}(K; q) \lb \frac{y^m}{z^n} - \frac{z^n}{y^m} \rb \quad \in \intg + q^{\Delta}\intg[q^{-1},q]] [[y/z, (y/z)^{-1} ]].
$$
The super $F_K (y,z,q)$ enjoys the Weyl (skew)symmetry $y \leftrightarrow 1/y,\,z\leftrightarrow 1/z$.

\section{Torus knots}

\subsection{The algorithm}

We present an efficient algorithm for finding the super $F_{T(s,t)} (y,z,q)$. We will see that it is determined by a set for a fixed $T(s,t)$. The algorithm enables us to circumvent the plumbing graph method. The super $F_{T(s,t)} (y,z,q)$ can be divided into its classical and quantum parts:
\begin{equation}
F_{T(s,t)} (y,z,q) = F_{T(s,t)}^{(c)} (y,z) + F_{T(s,t)}^{(Q)} (y,z,q).
\end{equation}
The former is given by
$$
F_K^{(c)} (y,z) = \lsb 1+ F_{O}|_{\alpha_{+}} - \sum_{r\in G} \lb y^r + \frac{1}{z^r} \rb \rsb + \lsb -1 + F_{O}|_{\alpha_{-}}  + \sum_{r\in G} \lb \frac{1}{y^r} + z^r  \rb \rsb, 
$$
where $G=G(T(s,t))$ and $F_{O}= (y-z)/(1-y)(1-z)$ is the unknot and the vertical bars denote the expansion in $\alpha_{\pm}$ chambers (4). The latter is
\begin{align}
F_{K}^{(Q)} (y,z,q) & = F_{K}^{(Q),+} - F_{K}^{(Q),-},\\
F_{K}^{(Q),+} (y,z,q) & = \sum_{r \in G}\sum_{m=1}^{\infty} \epsilon_{m,m+r} q^{\frac{m(m+r)}{st}} \lb \frac{y^m}{z^{m+r}} + \frac{y^{m+r}}{z^{m}} \rb\nonumber \\
F_{K}^{(Q),-} (y,z,q) & = F_{K}^{(Q),+}(1/y, 1/z,q)\nonumber
\end{align}
where $\epsilon_{m,m+r}=\epsilon_{m,m+r} (T(s,t)) \in \lac 0,\pm 1 \rac$. Both parts depends on the $G$-set:
$$
G=G(T(s,t))=\lac |si-tj|\, | 1\leq i \leq t-1 , 1\leq j \leq s-1 \rac \subset \intg_{+}^2.
$$
In Appendix C, we show that every lattice point of the set correspond to a state of a physical object. We next present an algorithm for extracting $\lac \epsilon_{m,m+r} \rac$ from the $G$.
\newline

\noindent\textbf{The algorithm for} $T(s,t),\, s\geq 3$

\begin{itemize}

	\item $s,t=$odd
		
	\begin{enumerate}[label=(\arabic*)]
		\item Plot $G=\lac |si-tj|\, | 1\leq i \leq t-1 , 1\leq j \leq s-1 \rac$ in $\intg_{+}^2$.
		
		\item Find a vertical line that exhibits reflection symmetry, and then fold a rectangular lattice about the line.

		\item Values associated with lattice points that degenerate are paired. We identify pairs that are related by permutation $(r_k,v_k) \sim (v_k,r_k)$ and denote them by $\lac (r_k,v_k)\rac$. This set is a perfect matching set. 
%
	%
    %
		
	\end{enumerate}

	\item $s=$odd, $t=$even
	
		\begin{enumerate}[label=(\arabic*)]
				\item Plot $G=\lac |si-tj|\, | 1\leq i \leq t-1 , 1\leq j \leq s-1 \rac$ in $\intg_{+}^2$.
		
		\item Find a vertical line that exhibits reflection symmetry, and then fold a rectangular lattice about the line.

		\item Values associated with lattice points that degenerate are paired. We identify pairs that are related by permutation $(r_k,v_k) \sim (v_k,r_k)$ and denote them by $\lac (r_k,v_k)\rac$. This set is a perfect matching set. 
%
	%
    %
		
\item Values of lattice points on the symmetry line are ``self-paired" and denote them by $\lac h_v \rac$. They yield additional sign functions	
$$
	\epsilon_{m,m+h_v} =  \begin{cases}
+1, \, m \equiv x,y   \quad \text{mod} \, st\\
-1, \,  m \equiv z, 0  \quad \text{mod} \, st \\
0,  \, \text{otherwise}
\end{cases}
$$
where $x+y  = z,\, x-y = h_v,\, -h_v \equiv z \, \text{mod} \, st$.		
		
	\end{enumerate}

	\item $s=$even, $t=$odd
	
			\begin{enumerate}[label=(\arabic*)]
				\item Plot $G=\lac |si-tj|\, | 1\leq i \leq t-1 , 1\leq j \leq s-1 \rac$ in $\intg_{+}^2$.
		
		\item Find a horizontal line that exhibits reflection symmetry, and then fold the lattice about the line.

		\item Values associated with lattice points that degenerate are paired. We identify pairs that are related by permutation $(r_k,v_k) \sim (v_k,r_k)$ and denote them by $\lac (r_k,v_k)\rac$. This set is a perfect matching set. 

	%
    %
		%
\item Values of lattice points on the symmetry line are ``self-paired" and denote them by $\lac h_v \rac$. They yield additional sign functions	
$$
	\epsilon_{m,m+h_v} =  \begin{cases}
+1, \, m \equiv x,y   \quad \text{mod} \, st\\
-1, \,  m \equiv z, 0  \quad \text{mod} \, st \\
0,  \, \text{otherwise}
\end{cases}
$$
where $x+y  = z,\, x-y = h_v,\, -h_v \equiv z \, \text{mod} \, st$.		
	\end{enumerate}
	
\end{itemize}
\noindent The final step of the procedure for all the above cases:\\
\noindent We assign sign functions to $(r_k,v_k) \mapsto (\epsilon_{m,m+r_k},\epsilon_{m,m+v_k})$, where 
$$
	\epsilon_{m,m+r_k} =  \begin{cases}
+1, \, m \equiv a,   b \quad \text{mod} \, st\\
-1, \,  m \equiv c, 0  \quad \text{mod} \, st \\
0,  \, \text{otherwise}
\end{cases}
	$$
where $ -r_k \equiv c\quad mod\, st,\, a+b =c, b-a = v_k$ for $c<st,\, a,b\in \intg_{+}$.
$$
	\epsilon_{m,m+v_k} =  \begin{cases}
+1, \, m \equiv g,   h \quad \text{mod} \, st\\
-1, \,  m \equiv d, 0  \quad \text{mod} \, st \\
0,  \, \text{otherwise}
\end{cases}
$$
where $-v_k \equiv d\quad mod\, st,\, g+h=d, g-h=r_k $ for $d<st,\, g,h\in \intg_{+}$.
\newline

\noindent We will see in Section 5 that the sign functions associated with the lattice points on a symmetry line have interesting effects in the classical limit ($q\rightarrow 0$) of the super $F_K$.
\newline

\noindent In the case of $T(2,2l+1)$ family $(l\geq 1)$, there are formulas for $\lac \epsilon_{m,m+r} \rac $:
$$
\epsilon_{m,m+2l-1} = \begin{cases}
+1, \, m \equiv 2, 2l+1 \quad \text{mod} \, 2(2l+1)\\
-1, \,  m \equiv 2l+3, 0 \quad \text{mod} \, 2(2l+1) \\
0,  \, \text{otherwise}
\end{cases}
$$

$$
\epsilon_{m,m+2l-3} = \begin{cases}
+1, \, m \equiv 4,   2l+1 \quad \text{mod} \, 2(2l+1)\\
-1, \,  m \equiv 2l+5, 0  \quad \text{mod} \, 2(2l+1) \\
0,  \, \text{otherwise}
\end{cases}
$$

$$
\epsilon_{m,m+2l-5} = \begin{cases}
+1, \, m \equiv 6,   2l+1 \quad \text{mod} \, 2(2l+1)\\
-1, \,  m \equiv 2l+7, 0  \quad \text{mod} \, 2(2l+1) \\
0,  \, \text{otherwise}
\end{cases}
$$

$$\vdots$$

$$
\epsilon_{m,m+1} = \begin{cases}
+1, \, m \equiv 2l,   2l+1 \quad \text{mod} \, 2(2l+1)\\
-1, \,  m \equiv 4l+1, 0  \quad \text{mod} \, 2(2l+1) \\
0,  \, \text{otherwise}
\end{cases}
$$

\begin{Rmk} An element $|si-tj|$ of the $G(T(s,t))$ is tied to the (perpendicular) distance between a $(i,j)$ lattice point and the line through the origin in the direction of $t/s$.
\end{Rmk} 

\begin{Conj} The cardinality of $G$ is given by a genus $|G(T(s,t))|=g_{T(s,t)}=(s-1)(t-1)/2$.
\end{Conj}



\subsection{Examples}

We apply the algorithm to torus knots. Additional examples are recorded in Appendix B.
\newline

\noindent $\underline{T(3,4)}$
\begin{enumerate}[label=(\arabic*)]

	\item The rectangular lattice from $G(T(3,4))$ is given below. 
	\begin{figure}[h!]
    \centering
    \includegraphics[scale=0.4]{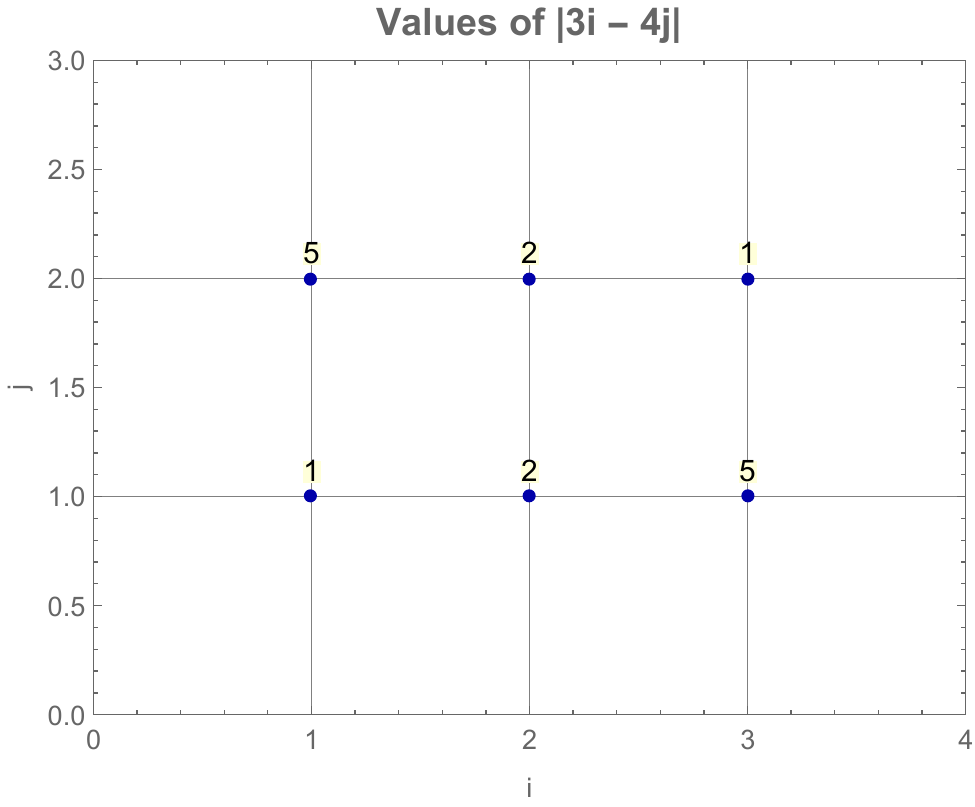}
\end{figure}

  \item The vertical symmetry line is $i=2$.
	
		\item After folding, we get $\lac(5,1)\rac$.  
	
		\item We get $\lac 2 \rac$ from  the line and its sign function is
		$$
	\epsilon_{m,m+2} =  \begin{cases}
+1, \, m \equiv 4,6  \quad \text{mod} \, 15\\
-1, \,  m \equiv 0,10 \quad \text{mod} \, 15 \\
0,  \, \text{otherwise}
\end{cases}
	$$
	
	\item We also have $\lac (\epsilon_{m,m+5} , \epsilon_{m,m+1}) \rac$ and they are
\newline
	$
	\epsilon_{m,m+5} =  \begin{cases}
+1, \, m \equiv 3,4  \quad \text{mod} \, 12\\
-1, \,  m \equiv 0,7 \quad \text{mod} \, 12 \\
0,  \, \text{otherwise}
\end{cases}
	$
	$
	\epsilon_{m,m+1} =  \begin{cases}
+1, \, m \equiv 3,8  \quad \text{mod} \, 12\\
-1, \,  m \equiv 0,11 \quad \text{mod} \, 12 \\
0,  \, \text{otherwise}
\end{cases}
	$
\end{enumerate}
Substituting these functions into (8) yields 
\begin{align*}
F^{(Q),+}_{T(3,4)} & = q \left(\frac{y^3}{z^4}+\frac{y^4}{z^3}\right)+q^2 \left(\frac{y^3}{z^8}+\frac{y^4}{z^6}+\frac{y^6}{z^4}+\frac{y^8}{z^3}\right)+q^3 \left(\frac{y^4}{z^9}+\frac{y^9}{z^4}\right)+ q^4 \left(\frac{y^6}{z^8}+\frac{y^8}{z^6}\right)\\
& +q^6 \left(\frac{y^8}{z^9}+\frac{y^9}{z^8}\right)+q^7 \left(-\frac{y^7}{z^{12}}-\frac{y^{12}}{z^7}\right) +q^{10} \left(-\frac{y^{10}}{z^{12}}-\frac{y^{12}}{z^{10}}\right)  + \cdots
\end{align*}
The negative part can be obtained as $F^{(Q),-}_{T(3,4)} (y,z,q) = F^{(Q),+}_{T(3,4)} (1/y,1/z,q)$. The classical part is
$$
\sum_{\substack{ n=1 \\ n\notin G}}^{\infty} \lb y^n + \frac{1}{z^n} - \frac{1}{y^n} - z^n \rb 
$$
This result agrees with that of the method (5).
\newline

\noindent $\underline{T(3,5)}$
\begin{enumerate}[label=(\arabic*)]

  \item The rectangular lattice from $G(T(3,5))$ is given below.  
	\begin{figure}[h!]
    \centering
    \includegraphics[scale=0.4]{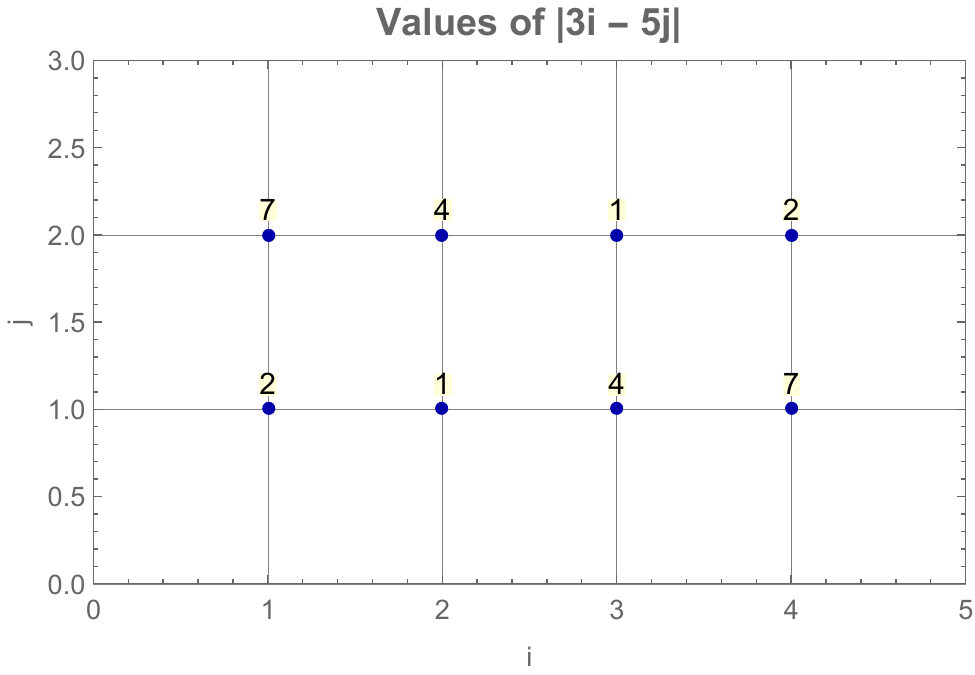}
\end{figure}

  \item The vertical symmetry line is $i=2.5$.
	
	\item After folding, we get $\lac (7,2), (4,1)\rac$.
	
	\item This leads to $(\epsilon_{m,m+7} , \epsilon_{m,m+2}), (\epsilon_{m,m+4} , \epsilon_{m,m+1})$ and
	\newline
		$
	\epsilon_{m,m+7} =  \begin{cases}
+1, \, m \equiv 3,5  \quad \text{mod} \, 15\\
-1, \,  m \equiv 0,8 \quad \text{mod} \, 15 \\
0,  \, \text{otherwise}
\end{cases}
	$
	$
	\epsilon_{m,m+2} =  \begin{cases}
+1, \, m \equiv 3,10  \quad \text{mod} \, 15\\
-1, \,  m \equiv 0,13 \quad \text{mod} \, 15 \\
0,  \, \text{otherwise}
\end{cases}
	$
		\newline
$
	\epsilon_{m,m+4} =  \begin{cases}
+1, \, m \equiv 5,6  \quad \text{mod} \, 15\\
-1, \,  m \equiv 0,11 \quad \text{mod} \, 15 \\
0,  \, \text{otherwise}
\end{cases}
	$
		$
	\epsilon_{m,m+1} =  \begin{cases}
+1, \, m \equiv 5,9  \quad \text{mod} \, 15\\
-1, \,  m \equiv 0,14 \quad \text{mod} \, 15 \\
0,  \, \text{otherwise}
\end{cases}
	$
\end{enumerate}
Substituting these functions into (8) yields $F^{(Q),+}_{T(3,5)}$
\begin{align*}
F^{(Q),+}_{T(3,5)} & = q \left(\frac{y^3}{z^5}+\frac{y^5}{z^3}\right)+q^2\left(\frac{y^3}{z^{10}}+\frac{y^5}{z^6}+\frac{y^6}{z^5}+\frac{y^{10}}{z^3}\right)+q^3
   \left(\frac{y^5}{z^9}+\frac{y^9}{z^5}\right)\\
	& +q^4\left(\frac{y^5}{z^{12}}+\frac{y^6}{z^{10}}+\frac{y^{10}}{z^6}+\frac{y^{12}}{z^5}\right) +q^6\left(\frac{y^9}{z^{10}}+\frac{y^{10}}{z^9}\right)+q^8 \left(-\frac{y^8}{z^{15}}+\frac{y^{10}}{z^{12}}+\frac{y^{12}}{z^{10}}-\frac{y^{15}}{z^8}\right)\\
	& +q^{11}  \left(-\frac{y^{11}}{z^{15}}-\frac{y^{15}}{z^{11}}\right) +q^{13}\left(-\frac{y^{13}}{z^{15}}-\frac{y^{15}}{z^{13}}\right) + \cdots
\end{align*}
The negative part can be obtained as $F^{(Q),-}_{T(3,5)} (y,z,q) = F^{(Q),+}_{T(3,5)} (1/y,1/z,q)$. The classical part is
$$
\sum_{\substack{ n=1 \\ n\notin G}}^{\infty} \lb y^n + \frac{1}{z^n} - \frac{1}{y^n} - z^n \rb 
$$
This result agrees with that of the method (5).
\newline

\noindent $\underline{T(4,5)}$
\begin{enumerate}[label=(\arabic*)]

    \item The rectangular lattice from $G(T(4,5))$ is given by 
		\begin{figure}[h!]
    \centering
    \includegraphics[scale=0.4]{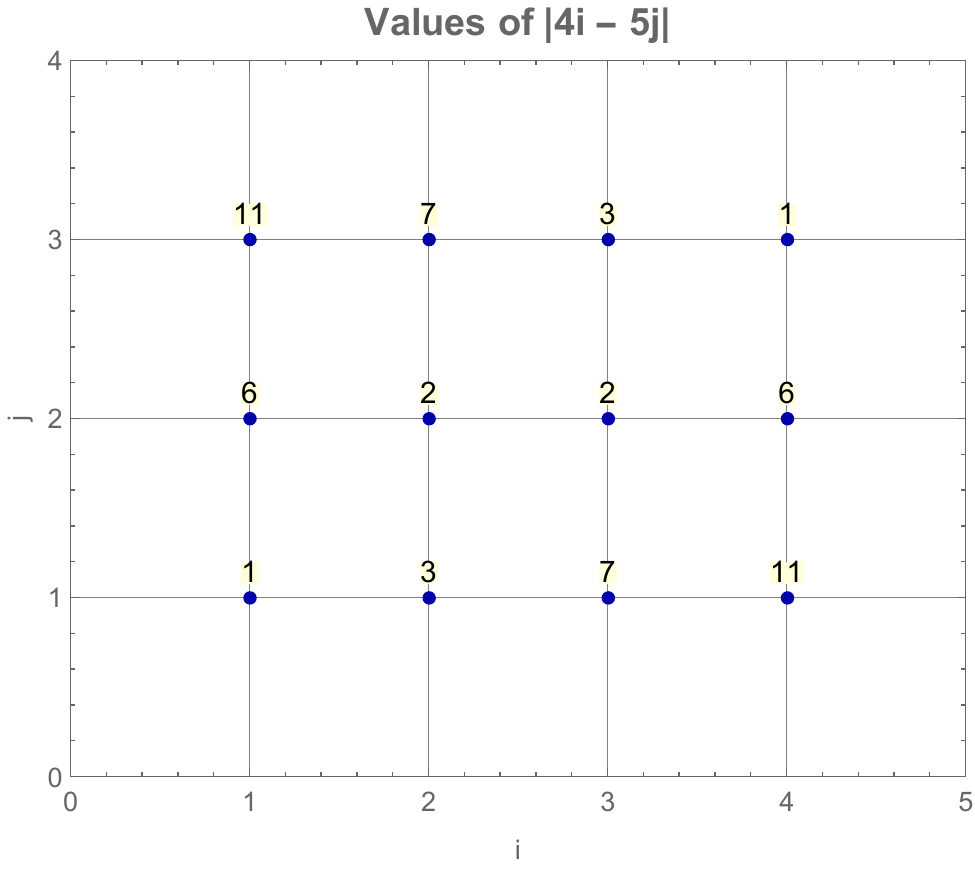}
\end{figure}

  \item The horizontal symmetry line is $j=2$.
	
	\item After folding, we get $\lac (11,1), (7,3)\rac$.
	
	\item From the line we have $\lac 2,6\rac$ and their sign functions are
	\newline
		$
	\epsilon_{m,m+6} =  \begin{cases}
+1, \, m \equiv 4,10  \quad \text{mod} \, 20\\
-1, \,  m \equiv 0,14 \quad \text{mod} \, 20 \\
0,  \, \text{otherwise}
\end{cases}
	$
		$
	\epsilon_{m,m+2} =  \begin{cases}
+1, \, m \equiv 8,10  \quad \text{mod} \, 20\\
-1, \,  m \equiv 0,18 \quad \text{mod} \, 20 \\
0,  \, \text{otherwise}
\end{cases}
	$
 
	\item From the other set we have $(\epsilon_{m,m+11} , \epsilon_{m,m+1}), (\epsilon_{m,m+7} , \epsilon_{m,m+3})$ and
		\newline
	$
	\epsilon_{m,m+11} =  \begin{cases}
+1, \, m \equiv 4,5  \quad \text{mod} \, 20\\
-1, \,  m \equiv 0,9 \quad \text{mod} \, 20 \\
0,  \, \text{otherwise}
\end{cases}
	$
	$
	\epsilon_{m,m+1} =  \begin{cases}
+1, \, m \equiv 4,15  \quad \text{mod} \, 20\\
-1, \,  m \equiv 0,19 \quad \text{mod} \, 20 \\
0,  \, \text{otherwise}
\end{cases}
	$
	\newline
	$
	\epsilon_{m,m+7} =  \begin{cases}
+1, \, m \equiv 5,8  \quad \text{mod} \, 20\\
-1, \,  m \equiv 0,13 \quad \text{mod} \, 20 \\
0,  \, \text{otherwise}
\end{cases}
	$
	$
	\epsilon_{m,m+3} =  \begin{cases}
+1, \, m \equiv 5,12  \quad \text{mod} \, 20\\
-1, \,  m \equiv 0,17 \quad \text{mod} \, 20 \\
0,  \, \text{otherwise}
\end{cases}
	$
\end{enumerate}	
Substituting these functions into (8) yields $F^{(Q),+}_{T(4,5)}$
\begin{align*}
F^{(Q),+}_{T(4,5)} & = q \left(\frac{y^4}{z^5}+\frac{y^5}{z^4}\right)+q^2\left(\frac{y^4}{z^{10}}+\frac{y^5}{z^8}+\frac{y^8}{z^5}+\frac{y^{10}}{z^4}\right) +q^3    \left(\frac{y^4}{z^{15}}+\frac{y^5}{z^{12}}+\frac{y^{12}}{z^5}+\frac{y^{15}}{z^4}\right)\\
& +q^4 \left(\frac{y^5}{z^{16}}+\frac{y^8}{z^{10}}+\frac{y^{10}}{z^8}+\frac{y^{16}}{z^5}\right) +q^6 \left(\frac{y^8}{z^{15}}+\frac{y^{10}}{z^{12}}+\frac{y^{12}}{z^{10}}+\frac{y^{15}}{z^8}\right) + \cdots
\end{align*}
The negative part can be obtained as $F^{(Q),-}_{T(4,5)} (y,z,q) = F^{(Q),+}_{T(4,5)} (1/y,1/z,q)$. The classical part is
$$
\sum_{\substack{ n=1 \\ n\notin G}}^{\infty} \lb y^n + \frac{1}{z^n} - \frac{1}{y^n} - z^n \rb 
$$
This result agrees with that of the method (5).
\newline

\noindent $\underline{T(4,7)}$

\begin{enumerate}[label=(\arabic*)]

    \item The rectangular lattice from $G(T(4,7))$ is given by 
		\begin{figure}[h!]
    \centering
    \includegraphics[scale=0.4]{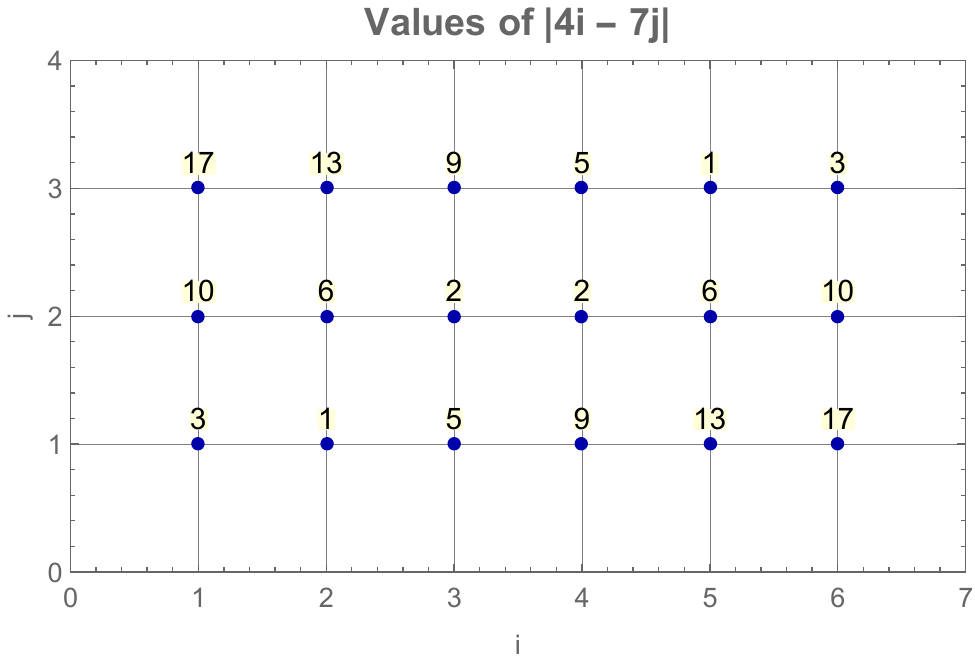}
\end{figure}

  \item The horizontal symmetry line is $j=2$.
	
	\item After folding, we get $\lac (17,3), (13,1), (9,5)\rac$.
	
	\item From the line we have $\lac 2,6,10\rac$ and they are
	\newline
		$
	\epsilon_{m,m+2} =  \begin{cases}
+1, \, m \equiv 12,14  \quad \text{mod} \, 28\\
-1, \,  m \equiv 0,26 \quad \text{mod} \, 28 \\
0,  \, \text{otherwise}
\end{cases}
	$
		$
	\epsilon_{m,m+6} =  \begin{cases}
+1, \, m \equiv 8,14  \quad \text{mod} \, 28\\
-1, \,  m \equiv 0,22 \quad \text{mod} \, 28 \\
0,  \, \text{otherwise}
\end{cases}
	$
	\newline
		$
	\epsilon_{m,m+10} =  \begin{cases}
+1, \, m \equiv 4,14  \quad \text{mod} \, 28\\
-1, \,  m \equiv 0,18 \quad \text{mod} \, 28 \\
0,  \, \text{otherwise}
\end{cases}
	$	
	
	\item From the other set we have $(\epsilon_{m,m+17} , \epsilon_{m,m+3}), (\epsilon_{m,m+13} , \epsilon_{m,m+1}),  (\epsilon_{m,m+9} , \epsilon_{m,m+5})$ and
		\newline
		$
	\epsilon_{m,m+17} =  \begin{cases}
+1, \, m \equiv 4,7  \quad \text{mod} \, 28\\
-1, \,  m \equiv 0,11 \quad \text{mod} \, 28 \\
0,  \, \text{otherwise}
\end{cases}
	$
		$
	\epsilon_{m,m+3} =  \begin{cases}
+1, \, m \equiv 4,21  \quad \text{mod} \, 28\\
-1, \,  m \equiv 0,25 \quad \text{mod} \, 28 \\
0,  \, \text{otherwise}
\end{cases}
	$
	\newline
			$
	\epsilon_{m,m+13} =  \begin{cases}
+1, \, m \equiv 7,8  \quad \text{mod} \, 28\\
-1, \,  m \equiv 0,15 \quad \text{mod} \, 28 \\
0,  \, \text{otherwise}
\end{cases}
	$
		$
	\epsilon_{m,m+1} =  \begin{cases}
+1, \, m \equiv 20,7  \quad \text{mod} \, 28\\
-1, \,  m \equiv 0,27 \quad \text{mod} \, 28 \\
0,  \, \text{otherwise}
\end{cases}
	$
	\newline
 		$
	\epsilon_{m,m+9} =  \begin{cases}
+1, \, m \equiv 7,12  \quad \text{mod} \, 28\\
-1, \,  m \equiv 0,19 \quad \text{mod} \, 28 \\
0,  \, \text{otherwise}
\end{cases}
	$
		$
	\epsilon_{m,m+5} =  \begin{cases}
+1, \, m \equiv 7,16  \quad \text{mod} \, 28\\
-1, \,  m \equiv 0,23 \quad \text{mod} \, 28 \\
0,  \, \text{otherwise}
\end{cases}
	$
\end{enumerate}
Substituting these functions into (8) yields $F^{(Q),+}_{T(4,7)}$
\begin{align*}
F^{(Q),+}_{T(4,7)} & = q \left(\frac{y^4}{z^7}+\frac{y^7}{z^4}\right)+q^2\left(\frac{y^4}{z^{14}}+\frac{y^7}{z^8}+\frac{y^8}{z^7}+\frac{y^{14}}{z^4}\right)\\
& +q^3  \left(\frac{y^4}{z^{21}}+\frac{y^7}{z^{12}}+\frac{y^{12}}{z^7}+\frac{y^{21}}{z^4}\right)+q^4 \left(\frac{y^7}{z^{16}}+\frac{y^8}{z^{14}}+\frac{y^{14}}{z^8}+\frac{y^{16}}{z^7}\right)\\
& +q^5 \left(\frac{y^7}{z^{20}}+\frac{y^{20}}{z^7}\right)+q^6\left(\frac{y^7}{z^{24}}+\frac{y^8}{z^{21}}+\frac{y^{12}}{z^{14}}+\frac{y^{14}}{z^{12}}+\frac{y^{21}}{z^8}+\frac{y^{24}}{z^7}\right) + \cdots
\end{align*}
The negative part can be obtained as $F^{(Q),-}_{T(4,7)} (y,z,q) = F^{(Q),+}_{T(4,7)} (1/y,1/z,q)$. The classical part is
$$
\sum_{\substack{ n=1 \\ n\notin G}}^{\infty} \lb y^n + \frac{1}{z^n} - \frac{1}{y^n} - z^n \rb 
$$
This result agrees with that of the method (5).


\section{Classical limit}

As another application of the algorithm, we analyze the classical limits. The semi-classical limit $q \rightarrow e^{\hbar}$  of $F^{sl(2)}_L (x,q)$ was conjectured in \cite{GM} and was proven in \cite{P3} for a certain class of links~\footnote{This class is homogeneous (braid) links}. For our purpose, we focus on knots and the (strictly) classical limit $q \rightarrow 1$. We will see that the classical limit of the super $F_{T(s,t)} (y,z,q)$ is qualitatively different from that of $F_K (x,q)$and does not have an uniform behavior. However, for a fixed family of $T(s,t)$, the classical limit of $F_{T(s,t)} (y,z,q)$ exhibits uniform behaviors.
\newline

\begin{Thm}(\cite{P3}) For any knot $K \subset S^3$, the classical limit $q \rightarrow 1$ of $F_K (x,q)$ is given by
$$
\lim_{q \rightarrow 1} F_{K} (x,q) =  s.e \lsb \frac{1}{\Delta_{K} (x)} \rsb,
$$
\end{Thm}
where s.e is the symmetric expansion at $x=0$ and $x=\infty$.\\
\begin{Rmk} In \cite{P3}, it was shown that the semi-classical limit leads to the Melin-Morton-Rozansky expansion of $F^{sl(2)}_K (x,\hbar)$, which coincides with that of the $sl(2)$ colored Jones polynomials~\cite{MM,R,R2}.
\end{Rmk}

\noindent After applying the limit to (8),
\begin{align*}
\lim_{q \rightarrow 1}  F_{K}^{(Q)} & = \lim_{q \rightarrow 1} F_{K}^{(Q),+} - \lim_{q \rightarrow 1} F_{K}^{(Q),-},\\
& = \sum_{r \in G}\sum_{m=1}^{\infty} \epsilon_{m,m+r}  \lb \frac{1}{z^{r}} w^m  + y^r w^m \rb - \sum_{r \in G}\sum_{m=1}^{\infty} \epsilon_{m,m+r}  \lb z^r w^{-m}  + \frac{1}{y^r} w^{-m} \rb \\
& = \sum_{r \in G}  \lb \frac{1}{z^{r}}   + y^r \rb \sum_{m=1}^{\infty} \epsilon_{m,m+r} w^m - \sum_{r \in G}  \lb  z^r   + \frac{1}{y^r}\rb \sum_{m=1}^{\infty} \epsilon_{m,m+r} w^{-m},
\end{align*}
where $w=y/z$.
\newline

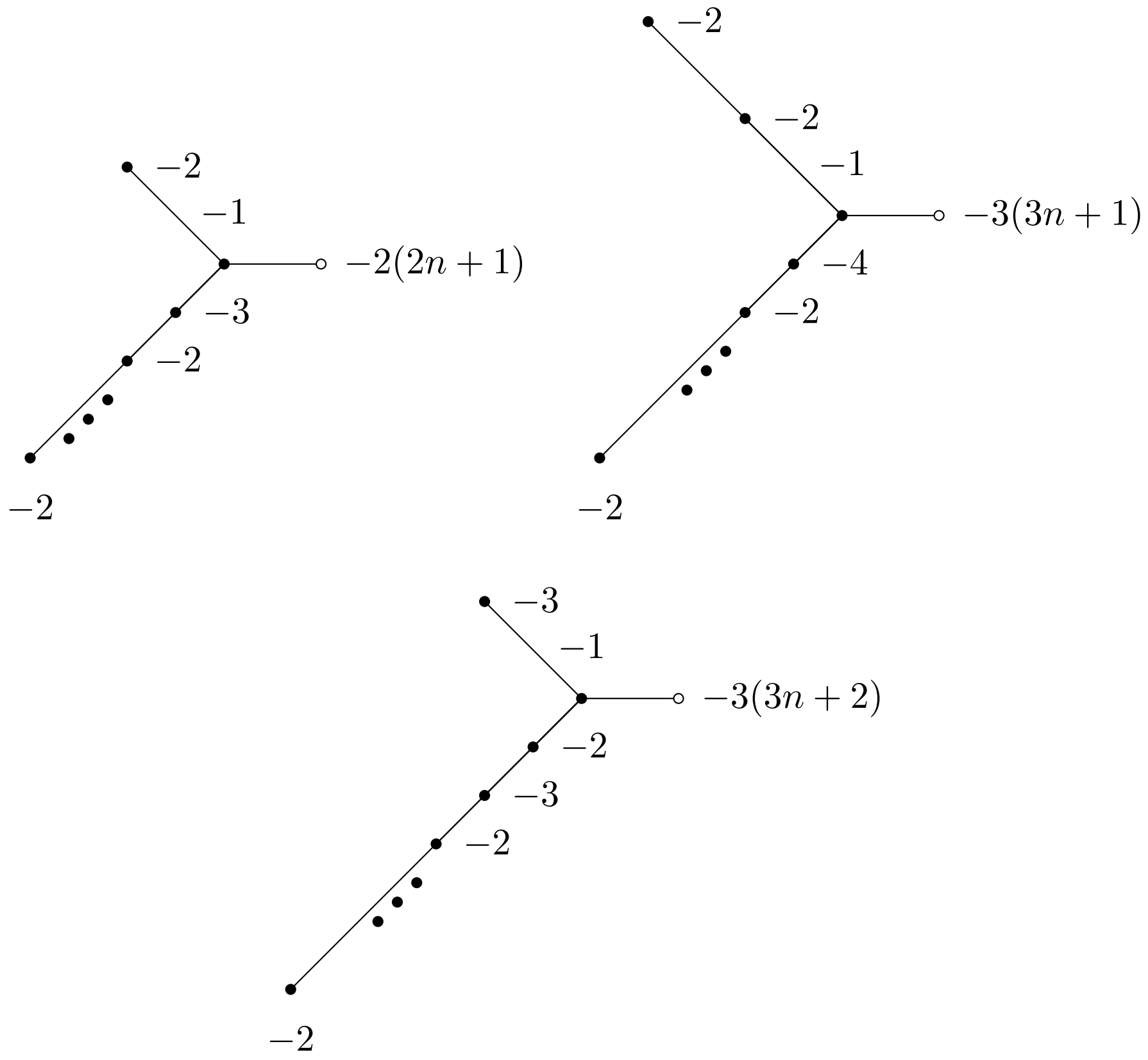
\begin{figure}[t!]
\begin{center}
\begin{tikzpicture}[scale=1]
\centering
\tikzstyle{every node}=[draw,shape=circle]

\draw (0,0)  node[circle,fill,inner sep=1pt,label=above:$-1$](){}; 
\draw (0,0) -- (1,0) node[circle,fill=white,inner sep=1pt,label=right:$-2(2n+1)$](){};
\draw (0,0)  -- (-1,1) node[circle,fill,inner sep=1pt,label=right:$-2$](-2){};

\draw (0,0) -- (-0.5,-0.5) node[circle,fill,inner sep=1pt,label=right:$-3$](-3){};
\draw (0,0)  -- (-1,-1) node[circle,fill,inner sep=1pt,label=right:$-2$](-2){};
\draw (0,0) -- (-2,-2) node[circle,fill,inner sep=1pt,label=below:$-2$](){};

\draw (-1.2,-1.4) node[circle,fill,inner sep=1pt,label=above:$$](){};
\draw (-1.4,-1.6) node[circle,fill,inner sep=1pt,label=above:$$](){};
\draw (-1.6,-1.8) node[circle,fill,inner sep=1pt,label=above:$$](){};

\end{tikzpicture}
\begin{tikzpicture}[scale=1]
\tikzstyle{every node}=[draw,shape=circle]

\draw (0,0) node[circle,fill,inner sep=1pt,label=above:$-1$](){};
\draw (0,0) -- (1,0) node[circle,fill=white,inner sep=1pt,label=right	:$-3(3n+1)$](){};
\draw (0,0)  -- (-1,1) node[circle,fill,inner sep=1pt,label=right:$-2$](-2){};
\draw (0,0)  -- (-2,2) node[circle,fill,inner sep=1pt,label=right:$-2$](-2){};

\draw (0,0) -- (-0.5,-0.5) node[circle,fill,inner sep=1pt,label=right:$-4$](-4){};
\draw (0,0)  -- (-1,-1) node[circle,fill,inner sep=1pt,label=right:$-2$](-2){};
\draw (0,0) -- (-2.5,-2.5) node[circle,fill,inner sep=1pt,label=below:$-2$](-2){};

\draw (-1.2,-1.4) node[circle,fill,inner sep=1pt,label=above:$$](){};
\draw (-1.4,-1.6) node[circle,fill,inner sep=1pt,label=above:$$](){};
\draw (-1.6,-1.8) node[circle,fill,inner sep=1pt,label=above:$$](){};

\end{tikzpicture}
\begin{tikzpicture}[scale=1]
\centering
\tikzstyle{every node}=[draw,shape=circle]

\draw (0,0) node[circle,fill,inner sep=1pt,label=above:$-1$](-1){}; 
\draw (0,0) -- (1,0) node[circle,fill=white,inner sep=1pt,label=right:$-3(3n+2)$](){};
\draw (0,0)  -- (-1,1) node[circle,fill,inner sep=1pt,label=right:$-3$](-3){};

\draw (0,0) -- (-0.5,-0.5) node[circle,fill,inner sep=1pt,label=right:$-2$](-2){};
\draw (0,0)  -- (-1,-1) node[circle,fill,inner sep=1pt,label=right:$-3$](-3){};
\draw (0,0)  -- (-1.5,-1.5) node[circle,fill,inner sep=1pt,label=right:$-2$](-2){};
\draw (0,0) -- (-3,-3) node[circle,fill,inner sep=1pt,label=below:$-2$](-2){};

\draw (-1.7,-1.9) node[circle,fill,inner sep=1pt,label=above:$$](){};
\draw (-1.9,-2.1) node[circle,fill,inner sep=1pt,label=above:$$](){};
\draw (-2.1,-2.3) node[circle,fill,inner sep=1pt,label=above:$$](){};

\end{tikzpicture}
\end{center}
\caption{Plumbing graphs of $T(2,2n+1)$ (left), $T(3,3n+1)$ (right) and, $T(3,3n+2)$ (bottom). The ellipsis indicates intermediate vertices with framing $-2$ along the legs. The total number of successive $-2$ vertices on the leg is $n-1$ for $T(2,2n+1), T(3,3n+1)$ and $T(3,3n+2)$.}
\end{figure}

Let us look at the examples and observe the effects of the odd part of $sl(2|1)$. We present $ F_{K}^{(Q),+}$ part; the other $ F_{K}^{(Q),-}$ part can be obtained by $y\rightarrow 1/y$ and  $1/z\rightarrow z$. 
\begin{align*}
\lim_{q \rightarrow 1} F_{3_1}^{(Q),+} (y,z,q) & = \lb \frac{1}{z} + y \rb \frac{w}{\Delta_{3_1} (w)}\\
\lim_{q \rightarrow 1} F_{5_1}^{(Q),+} (y,z,q) & = \lb \frac{1}{z} + y \rb \frac{1 }{\Delta_{5_1}(w)} w^2 + \lb \frac{1}{z^3} + y^3 \rb  \frac{\Delta_{3_1} (w) }{\Delta_{5_1}(w)} w \\
\lim_{q \rightarrow 1} F_{7_1}^{(Q),+} (y,z,q) & = \lb \frac{1}{z} + y \rb \frac{ 1 }{\Delta_{7_1}(w)} w^3  + \lb \frac{1}{z^3} + y^3 \rb  \frac{\Delta_{3_1} (w) }{\Delta_{7_1}(w)} w^2 \\
& + \lb \frac{1}{z^5} + y^5 \rb  \frac{\Delta_{5_1} (w) }{\Delta_{7_1}(w)} w\\
\lim_{q \rightarrow 1} F_{9_1}^{(Q),+} (y,z,q) & = \lb \frac{1}{z} + y \rb  \frac{1 }{\Delta_{9_1}(w)} w^4 + \lb \frac{1}{z^3} + y^3 \rb  \frac{\Delta_{3_1} (w) }{\Delta_{9_1}(w)}w^3 \\
& + \lb \frac{1}{z^5} + y^5 \rb \frac{\Delta_{5_1} (w) }{\Delta_{9_1}(w)} w^2  + \lb \frac{1}{z^7} + y^7 \rb \frac{\Delta_{7_1} (w) }{\Delta_{9_1}(w)}  w 
\end{align*}
where $\Delta_{K}(w)$ is the symmetrized Alexander polynomials of $K$. The leading terms are contributions of $sl(2)$ part of the even subalgebra of $sl(2|1)$. The additional terms are consequences of the odd part of $sl(2|1)$. The super $F_{T(2,2l+1)}$ remembers the other knots in the same family. This is a consequence of the plumbing graph of $T(2,2r+1)$ is embedded in the graph of $T(2,2s+1)$ for $r<s$ (see Figure 3). This phenomenon was observed to persist for larger values of $l$, which leads to following conjecture.
\begin{Conj} The classical limit of the super $F_{T(2,2l+1)}^{(Q),+}$  is given by
$$
\lim_{q \rightarrow 1} F_{T(2,2l+1)}^{(Q),+} (y,z,q)  = \sum_{r\in G} \lb  y^r + \frac{1}{z^r} \rb   \frac{\Delta_{T(2,r)} (w) }{\Delta_{T(2,2l+1)}(w)} w^{n_r},\quad w=y/z,
$$
where $\Delta_K$ is the symmetrized Alexander polynomial of $K$ and $n_1 = |G(T(2,2l+1))| , n_3 = |G(T(2,2l+1))|-1, \cdots, n_{2l-1}=1$.
\end{Conj}
We emphasize that the appearance of the Alexander polynomial of a different knot in the numerator is nontrivial. As we will see in the next examples, this is not the case for all terms in the classical limit.
\begin{Rmk} The set $G(T(2,2l+1))$ of this knot family is a special in the sense that it forms a line and thus there is no pairing of lattice points.
\end{Rmk}

\noindent A slightly different phenomenon occurs for $T(3,3l+1)$.
\begin{align*}
\lim_{q \rightarrow 1} F_{T(3,4)}^{(Q),+} (y,z,q) & = \sum_{\substack{ r\in G \\ r\neq 2}}  \lb \frac{1}{z^r} + y^r \rb   \frac{H_r (w)}{\Delta_{T(3,4)}(w)}  + \lb \frac{1}{z^2} + y^2 \rb  \frac{\Delta_{T(3,2)}(w)}{\Delta_{T(3,4)}(w)}w^2\\
\lim_{q \rightarrow 1} F_{T(3,10)}^{(Q),+} (y,z,q)   & = \sum_{\substack{ r\in G \\ r\neq 5}}  \lb \frac{1}{z^r} + y^r \rb   \frac{H_r (w)}{\Delta_{T(3,10)}(w)} +  \lb \frac{1}{z^5} + y^5 \rb \frac{\Delta_{T(3,5)}(w) }{\Delta_{T(3,10)}(w)}w^5\\
\lim_{q \rightarrow 1} F_{T(3,16)}^{(Q),+} (y,z,q) & = \sum_{\substack{ r\in G \\ r\neq 8 }}  \lb \frac{1}{z^r} + y^r \rb   \frac{H_r (w)}{\Delta_{T(3,16)}(w)} +  \lb \frac{1}{z^8} + y^8 \rb   \frac{\Delta_{T(3,8)}(w) }{\Delta_{T(3,16)}(w)}w^8,
\end{align*}
where $H_r$ are polynomials of appropriate knots. We observe that $\Delta_{T(3,3l+2)}$ appears for $3l+1$ being even.
\newline

\noindent In the case of $T(3,3l+2)$, we get
\begin{align*}
\lim_{q \rightarrow 1} F_{T(3,8)}^{(Q),+} (y,z,q) & = \sum_{\substack{ r\in G \\ r\neq 4}}  \lb \frac{1}{z^r} + y^r \rb   \frac{H_r (w)}{\Delta_{T(3,8)}(w)} +  \lb \frac{1}{z^4} + y^4 \rb  \frac{\Delta_{T(3,4)}(w) }{\Delta_{T(3,8)}(w)} w^4\\
\lim_{q \rightarrow 1} F_{T(3,14)}^{(Q),+} (y,z,q) & = \sum_{\substack{ r\in G \\ r\neq 7}}  \lb \frac{1}{z^r} + y^r \rb   \frac{H_r (w)}{\Delta_{T(3,8)}(w)} +  \lb \frac{1}{z^7} + y^7 \rb  \frac{\Delta_{T(3,7)}(w) }{\Delta_{T(3,14)}(w)} w^7\\
\lim_{q \rightarrow 1} F_{T(3,20)}^{(Q),+} (y,z,q) & = \sum_{\substack{ r\in G \\ r\neq 10 }}  \lb \frac{1}{z^r} + y^r \rb   \frac{H_r (w)}{\Delta_{T(3,8)}(w)} +  \lb \frac{1}{z^{10}} + y^{10} \rb  \frac{\Delta_{T(3,10)}(w) }{\Delta_{T(3,20)}(w)} w^{10},
\end{align*}
where $H_r$ are polynomials of appropriate knots. In this cased $\Delta_{T(3,3l+1)}$ appears for $3l+2=$even values.\\
\begin{Rmk} In both of the above families, in the case of $3l+1$ or $3l+2$ is even, its symmetry line in Section 3.1  passes through lattice points of its $G$. They are the source of the Alexander polynomials in the numerators.
\end{Rmk}
\begin{Conj} The classical limit of the super $F_{T(3,3l+n)}^{(Q),+} (y,z,q), n=1,2$ for $3l+n=$even  is given by
\begin{align*}
\lim_{q \rightarrow 1} F_{T(3,3l+n)}^{(Q),+} (y,z,q) & = \sum_{\substack{ r\in G \\ r \neq (3l+n)/2 }} \lb  y^r + \frac{1}{z^r} \rb  \frac{H_r (w)}{\Delta_{T(3,3l+n)}(w)}\\
& +  \lb  y^{\frac{3l+n}{2}} + \frac{1}{z^{\frac{3l+n}{2}}} \rb \frac{\Delta_{T \lb 3,\frac{3l+n}{2} \rb} (w) }{\Delta_{T(3,3l+n)}(w)} w^{\frac{3l+n}{2}},\quad w=y/z,
\end{align*}
where $\Delta_K$ are symmetrized Alexander polynomials and $H_r (w) \in \intg [w^{\pm 1}]$ and $H_r \neq \Delta_{T(s,t)}$.
\end{Conj}

\noindent In the case of $T(4,4l+w)$, we observe $\Delta_{K}$ in the numerator corresponding to unexpected knots.
\begin{align*}
\lim_{q \rightarrow 1} F_{T(4,5)}^{(Q),+} (y,z,q) & = \sum_{ \substack {r\in G \\ r \neq 2,6 } }  \lb \frac{1}{z^r} + y^r \rb   \frac{H_r (w)}{\Delta_{T(4,5)}(w)} +  \lb \frac{1}{z^{2}} + y^{2} \rb  \frac{\Delta_{T(2,5)}(w) }{\Delta_{T(4,5)}(w)} w^{4}\\
 & +  \lb \frac{1}{z^{6}} + y^{6} \rb  \frac{\Delta_{C_{(2,5)}(3_1)}(w) }{\Delta_{T(4,5)}(w)} w^{2}\\
\lim_{q \rightarrow 1} F_{T(4,9)}^{(Q),+} (y,z,q) & = \sum_{ \substack {r\in G \\ r \neq 2,6,10,14 } }  \lb \frac{1}{z^r} + y^r \rb   \frac{H_r (w)}{\Delta_{T(4,5)}(w)} +  \lb \frac{1}{z^{2}} + y^{2} \rb  \frac{\Delta_{T(2,9)}(w) }{\Delta_{T(4,9)}(w)} w^{8}\\
 & +  \lb \frac{1}{z^{6}} + y^{6} \rb  \frac{\Delta_{C_{(2,9)}(3_1)}(w) }{\Delta_{T(4,9)}(w)} w^{6} +  \lb \frac{1}{z^{10}} + y^{10} \rb  \frac{\Delta_{C_{(2,9)}(5_1)}(w) }{\Delta_{T(4,9)}(w)} w^{4}\\
& +  \lb \frac{1}{z^{14}} + y^{14} \rb  \frac{\Delta_{C_{(2,9)}(7_1)}(w) }{\Delta_{T(4,9)}(w)} w^{2}\\
\lim_{q \rightarrow 1} F_{T(4,7)}^{(Q),+} (y,z,q) & = \sum_{ \substack {r\in G \\ r \neq 2,6,10 }  }  \lb \frac{1}{z^r} + y^r \rb   \frac{H_r (w)}{\Delta_{T(4,7)}(w)} +  \lb \frac{1}{z^{2}} + y^{2} \rb  \frac{\Delta_{T(2,7)}(w) }{\Delta_{T(4,7)}(w)} w^{6}\\
 & +  \lb \frac{1}{z^{6}} + y^{6} \rb  \frac{\Delta_{C_{(2,7)}(3_1)}(w) }{\Delta_{T(4,7)}(w)} w^{4} +  \lb \frac{1}{z^{10}} + y^{10} \rb  \frac{\Delta_{C_{(2,7)}(5_1)}(w) }{\Delta_{T(4,7)}(w)} w^{2}\\
\end{align*}
where $C_{(2,2m+1)}(K^{\prime})$ are cable knots. The $\Delta_K (w)$'s in the numerators are associated with step 4 in Section 3.1. Additional examples are recorded in Appendix B.
\newline
We conjecture the following classical limits for torus knots.
\begin{Conj} The classical limit of the super $F_{T(2n,2nl+c)}^{(Q),+} (y,z,q)$ for $c>0$ and odd and $n>1$ and $l\geq 1$ is given by 
\begin{align*}
\lim_{q \rightarrow 1} F_{T(2n,2nl+c)}^{(Q),+} (y,z,q) &  \cong \sum_{  r\in G\backslash B } \lb  y^r + \frac{1}{z^r} \rb  \frac{H_r (w)}{\Delta_{T(2n,2nl+c)}(w)} +  \lb  y^n + \frac{1}{z^n} \rb  \frac{\Delta_{T(n,2nl+c)} (w)}{\Delta_{T(2n,2nl+c)}(w)}\\
& + \sum_{b \in B\backslash \lac n\rac }   \lb  y^b + \frac{1}{z^b} \rb \frac{\Delta_{C_{(n,2nl+c)}(T(2,2k_b +1))} (w) }{\Delta_{T(2n,2nl+c)}(w)}, \quad w=y/z,
\end{align*}
where $\cong$ denotes up to $w$-monomials in each term. The set $B \subset G$ consisting of elements corresponding to lattice points on a symmetry line and $\Delta_{C_{(n,2nl+c)}(T(2,2k_b +1))}$ are the symmetrized Alexander polynomials of the cable knots, $k_b=1,2,\cdots, h$ such that $k_b=1$ for $b=min(B\backslash \lac n\rac)$ and $h=|B\backslash \lac n\rac|$ and $k_b=h$ for $b=max(B\backslash \lac n\rac)$. Further, $H_r (w) \in \intg [w^{\pm 1}]$ and $H_r \neq \Delta_{T(s,t)}$.
\end{Conj}

\begin{Conj} The classical limit of the super $F_{T(s,sl+d)}^{(Q),+} (y,z,q)$ for $s>3$ and odd and $d,l\geq 1$ and $sl+d=$even is given by
\begin{align*}
\lim_{q \rightarrow 1} F_{T(s,sl+d)}^{(Q),+} (y,z,q) & \cong \sum_{  r\in G\backslash B } \lb  y^r + \frac{1}{z^r} \rb  \frac{H_r (w)}{\Delta_{T(s,sl+d)}(w)} +  \lb  y^{\frac{sl+d}{2}} + \frac{1}{z^{\frac{sl+d}{2}}} \rb  \frac{\Delta_{T\lb s,\frac{sl+d}{2}\rb} (w)}{\Delta_{T(s,sl+d)}(w)}\\
& + \sum_{b \in B\backslash \lac \frac{sl+d}{2} \rac }   \lb  y^b + \frac{1}{z^b} \rb \frac{\Delta_{C_{\lb \frac{sl+d}{2},s \rb}(T(2,2k_b +1))} (w) }{\Delta_{T(s,sl+d)}(w)}, \quad w=y/z,
\end{align*}
where where $\cong$ denotes up to $w$-monomials in each term. The set $B \subset G$ consisting of elements corresponding to lattice points on a symmetry line and $\Delta_{C_{\lb (sl+d)/2,s\rb}(T(2,2k_b +1))}$ are the symmetrized Alexander polynomials of the cable knots, $k_b=1,2,\cdots, h$ such that $k_b=1$ for $b=min(B\backslash \lac (sl+d)/2\rac)$ and $h=|B\backslash \lac (sl+d)/2\rac|$ and $k_b=h$ for $b=max(B\backslash \lac (sl+d)/2\rac)$. Further, $H_r (w) \in \intg [w^{\pm 1}]$ and $H_r \neq \Delta_{T(s,t)}$.
\end{Conj}
\begin{Rmk} The cabling formula for the Alexander polynomial of a knot is given by $\Delta_{C_{(s,t)}(K)} (w) = \Delta_K (w^s) \Delta_{T(s,t)}(w)$.
\end{Rmk}


\section{Roots of unity}

Another important limit of quantum topological invariants at generic $q$ is roots of unity. In \cite{GHNPPS}, the roots of unity limit of $sl(2)\, F_K (x,q)$ was analyzed and led to the following conjecture.
\begin{Conj}(\cite{GHNPPS}) For any knot K in $S^3$, 
$$
F_K (x, q)\vert_{q=\zeta_{p}} =  \lb x^{1/2}-x^{-1/2} \rb \frac{ ADO_{p}(K; x,\zeta_{p})}{\Delta_{K}(x^p)}\qquad \zeta_{p}=e^{i 2 \pi/p},\quad p \in \intg_{+}.
$$
\end{Conj}
where $ADO_{p}$ is the ADO polynomials~\cite{ADO}. This conjecture was further verified and extended in \cite{C1}.
\newline

Using the algorithm in Section 3, we analyze roots of unity limit of the super $F_K (y,z,q)$, which yields $sl(2|1)$ version of the ``ADO polynomials". As in the classical limit, we first write the quantum part (8) as
\begin{align*}
F_{K}^{(Q)} (y,z,q) & = F_{K}^{(Q),+} - F_{K}^{(Q),-},\quad |q|<1\\
F_{K}^{(Q),+} & = \sum_{r \in G}\sum_{m=1}^{\infty} \lb  y^{r}  + \frac{1}{z^{r}} \rb \epsilon_{m,m+r} q^{\frac{m(m+r)}{st}} w^m ,\quad w=y/z \\
F_{K}^{(Q),-} & = \sum_{r \in G}\sum_{m=1}^{\infty} \lb \frac{1}{y^{r}} + z^{r} \rb   \epsilon_{m,m+r} q^{\frac{m(m+r)}{st}} \frac{1}{w^m} 
\end{align*}
For each value of $r\in G$, we have similar formula as $sl(2)\, F_{T(s,t)}(x,q)$, however, we get a family of ``super ADO polynomials" whose size is determined by $|G(T(s,t)|$. We conjecture the following for the super $F_{T(s,t)} (y,z,q)$.
\begin{Conj} For any $T(s,t) \subset S^3\, (gcd(s,t)=1)$,
\begin{align*}
F_{T(s,t)}^{(Q),+} (y,z,q)\vert_{q=\zeta_{p}} &  = \sum_{r \in G} \lb  y^r  + \frac{1}{z^{r}} \rb w^{c_r} \frac{ D^{+}_{r}(K; w,\zeta_{p})}{\Delta_{K}(w^p)}\\
F_{T(s,t)}^{(Q),-} (y,z,q)\vert_{q=\zeta_{p}} & = F_{T(s,t)}^{(Q),+} (1/y,1/z,q)\vert_{q=\zeta_{p}},\qquad \zeta_{p}=e^{i 2 \pi/p},\quad p \in \intg_{\geq 2}.
\end{align*}
\end{Conj}
where $\Delta_{K}$ is the symmetrized Alexander polynomial of $K$ and $c_r= c_r (K) \in \intg/2$. Further, $H_{r} \in \intg [w^{\pm 1/2}]$ whose maximum and minimum powers are same.
\begin{Rmk} We note that the complete invariant is $D^{+}_{r}(K; w,\zeta_{p}) - D^{+}_{r}(K; 1/w,\zeta_{p})$.
\end{Rmk}

\subsection{Examples}

We compute examples. Additional examples are recorded in Appendix B.\\

\noindent $\underline{T(2,3)}$
\begin{itemize}
	\item $p=2:\, D^{+}_1= w-\frac{1}{w}+1$
	
	\item $p=3:\, D^{+}_1= w^2 + w + \zeta_{3}^{-1} w^{-1} + \zeta_{3}^{-1}w^{-2}$
	
	\item $p=4:\, D^{+}_1= w^3 + w^2 - \zeta_4 - w^{-2} + \zeta_4 w^{-3}$
\end{itemize}

\noindent $\underline{T(2,5)}$
\begin{itemize}
	\item $p=2$
		\begin{align*}
		D^{+}_1 &= w^2+\frac{1}{w^2}+w-\frac{1}{w}-1\\
		D^{+}_3 &= w^3-\frac{1}{w^3}-w+\frac{1}{w}+1
	\end{align*}
	
	\item $p=3$
	\begin{align*}
		D^{+}_1 &= w^4 + w^3 - w - 1 + \zeta_{3}^{1/2} w^{-1} + w^{-3} - \zeta_{3}^{1/2} w^{-4}\\
		D^{+}_3 &= w^5 - \zeta_{3} + \zeta_{3} w^{-5}
	\end{align*}
	
	\item $p=4$
	\begin{align*}
		D^{+}_1 &= w^6 + w^5 - w^2 + \zeta_4 + w^{-2} - \zeta_4 w^{-5} - w^{-6}\\
		D^{+}_3 &= w^7 + w^4 - w^3 - \zeta_4 w^2 - 1 + \zeta_4 w^{-2} - \zeta_4 w^{-3} + w^{-4} + \zeta_4 w^{-7}
	\end{align*}
\end{itemize}

\noindent $\underline{T(3,4)}$
\begin{itemize}
	\item $p=2$
		\begin{align*}
		D^{+}_1 &= w^{9/2}+w^{7/2}-w^{5/2}-w^{3/2}+\frac{1}{w^{5/2}}-\frac{1}{w^{9/2}}+\sqrt{w}\\
		D^{+}_2 &= w^4+\frac{1}{w^4}-1\\
		D^{+}_5 &= w^{9/2}-w^{5/2}+\frac{1}{w^{3/2}}-\frac{1}{w^{5/2}}-\frac{1}{w^{7/2}}+\frac{1}{w^{9/2}}+\frac{1}{\sqrt{w}}
	\end{align*}
	
	\item $p=3$ 
	\begin{align*}
		D^{+}_1 &= w^{15/2} + w^{13/2} - w^{9/2} - \zeta_{3}^{1/2}w^{7/2} + \zeta_3 w^{1/2} + w^{-5/2} - \zeta_3 w^{-9/2} + \zeta_3 w^{-15/2}\\
		D^{+}_2 &= w^7 + w^5 - w^4 - w^2 - \zeta_{3}^{-1} w - \zeta_3 w^{-1} - \zeta_3 w^{-2} - \zeta_{3}^{-1} w^{-4} + \zeta_{3} w^{-5} + \zeta_{3}^{-1} w^{-7}\\
		D^{+}_5 &= w^{15/2} - w^{9/2} + w^{5/2} + \zeta_3 w^{-1/2} + \zeta_{3}^{-1} w^{-7/2} - \zeta_{3}^{-1} w^{-9/2} + w^{-13/2} + \zeta_{3}^{-1} w^{-15/2}
	\end{align*}
	
	\item $p=4$ 
	\begin{align*}
		D^{+}_1 &= w^{21/2} + w^{19/2} - (1 + \zeta_4) w^{13/2} - w^{11/2} + \zeta_4 w^{5/2} + w^{3/2} + (1 - \zeta_4) w^{-3/2} + \zeta_4 w^{-5/2}\\
		&\quad - w^{-11/2} - \zeta_4 w^{-13/2} + \zeta_4 w^{-21/2}\\
		D^{+}_2 &= w^{10} + w^8 - w^6 - w^2 - 1 + w^{-2} + w^{-6} + w^{-8} - w^{-10}\\
		D^{+}_5 &= w^{21/2} - w^{13/2} + w^{11/2} + w^{5/2} - (1 - \zeta_4) w^{3/2} - \zeta_4 w^{-3/2} - \zeta_4 w^{-5/2} + \zeta_4 w^{-11/2}\\
		&\quad + (1 + \zeta_4) w^{-13/2} - \zeta_4 w^{-19/2} - w^{-21/2}
	\end{align*}
\end{itemize}

\noindent $\underline{T(3,5)}$
\begin{itemize}
	\item $p=2$
		\begin{align*}
		D^{+}_1 &= w^{11/2}+w^{9/2}-w^{7/2}-w^{5/2}+\frac{1}{w^{3/2}}-\frac{1}{w^{7/2}}+\frac{1}{w^{11/2}}\\	
		D^{+}_2 &=  w^{13/2}-w^{5/2}+w^{3/2}+\frac{1}{w^{9/2}}-\frac{1}{w^{13/2}}+\sqrt{w}-\frac{1}{\sqrt{w}}\\
		D^{+}_4 &= w^{11/2}-w^{7/2}+w^{3/2}-\frac{1}{w^{5/2}}+\frac{1}{w^{7/2}}+\frac{1}{w^{9/2}}-\frac{1}{w^{11/2}}\\
		D^{+}_7 &= w^{13/2}-w^{9/2}-\frac{1}{w^{3/2}}-\frac{1}{w^{5/2}}+\frac{1}{w^{13/2}}+\sqrt{w}+\frac{1}{\sqrt{w}}
	\end{align*}
	
	\item $p=3$ 
	\begin{align*}
		D^{+}_1 &= w^{19/2} + w^{17/2} - w^{13/2} - w^{11/2} - \zeta_3^{-1} w^{7/2} - \zeta_3 w^{1/2} - w^{-5/2} + w^{-11/2} \\
		&\quad - \zeta_3^{-1} w^{-13/2} + \zeta_3^{-1} w^{-19/2}\\
		D^{+}_2 &= w^{21/2} + w^{17/2} - w^{15/2} + \zeta_3^{-1} w^{11/2} + \zeta_3 w^{5/2} + w^{3/2} + w^{-1/2} - \zeta_3 w^{-3/2}\\
		&\quad + \zeta_3 w^{-7/2} - \zeta_3 w^{-15/2} + \zeta_3 w^{-21/2} \\
		D^{+}_4 &= w^{19/2} - w^{13/2} + w^{11/2} - w^{5/2} - \zeta_3 w^{-1/2} - \zeta_3^{-1} w^{-7/2} - \zeta_3 w^{-11/2} + \zeta_3 w^{-17/2}\\
		&\quad - w^{-19/2}\\
		D^{+}_7 &= w^{21/2} - w^{15/2} + w^{7/2} + w^{3/2} + \zeta_3 w^{1/2} + \zeta_3^{-1} w^{-3/2} + \zeta_3^{-1} w^{-5/2} + w^{-11/2}\\
		&\quad - \zeta_3^{-1} w^{-15/2} + \zeta_3 w^{-17/2} + \zeta_3^{-1} w^{-21/2}
	\end{align*}
	
	\item $p=4$ 
	\begin{align*}
		D^{+}_1 &= w^{27/2} + w^{25/2} - w^{19/2} - w^{17/2} + w^{15/2} + w^{3/2} - \frac{1}{w^{3/2}} - \frac{1}{w^{7/2}} + \frac{1}{w^{9/2}}\\
		&\quad + \frac{1}{w^{11/2}} - \frac{1}{w^{27/2}} + \sqrt{w} - \frac{1}{\sqrt{w}}\\
		D^{+}_2 &= w^{29/2} + w^{25/2} - w^{21/2} - \zeta_4 w^{19/2} - w^{17/2} + \zeta_4 w^{11/2} - \frac{1}{w^{7/2}} - \frac{\zeta_4}{w^{9/2}}\\
		&\quad + \frac{1}{w^{15/2}} - \frac{\zeta_4}{w^{21/2}} + \frac{\zeta_4}{w^{29/2}} + \sqrt{w} + \frac{\zeta_4}{\sqrt{w}}\\
		D^{+}_4 &= w^{27/2} - w^{11/2} + \zeta_4 w^{9/2} - w^{7/2} + w^{3/2} - \frac{\zeta_4}{w^{3/2}} + \frac{\zeta_4}{w^{15/2}} - \frac{1}{w^{17/2}}\\
		&\quad + \frac{\zeta_4}{w^{19/2}} + \frac{1}{w^{25/2}} - \frac{\zeta_4}{w^{27/2}} - \zeta_4 \sqrt{w} + \frac{1}{\sqrt{w}}\\
		D^{+}_7 &= w^{29/2} - w^{21/2} + w^{15/2} + w^{9/2} - w^{7/2} + \frac{1}{w^{11/2}} - \frac{1}{w^{17/2}} - \frac{1}{w^{19/2}} + \frac{1}{w^{21/2}}\\
		&\quad + \frac{1}{w^{25/2}} - \frac{1}{w^{29/2}} - \sqrt{w} + \frac{1}{\sqrt{w}}
	\end{align*}
\end{itemize}

\section{Loop operator}

\subsection{Surgery formula for $sl(2)$}

In this section, we rectify the surgery formula in \cite{CCKPS} (Definition 2) by providing a derivation and highlighting its flaws. For example, Dehn surgeries on the trefoil along the slope $-1/r,\, r \in 2\intg_{+}$ for any highest weight representations of $sl(2)$ yield trivial results. However, applications of the following plumbing formula in the presence of a loop operator in \cite{CCKPS} (Definition 1) results in nonvanishing results~\footnote{Note that the examples in Section 4.4 in \cite{CCKPS} focus on integer surgeries.}.
\begin{Defn}(\cite{CCKPS}) Consider a weakly negative plumbed manifold $Y$, and defects associated to a set of nodes $V_W$ in $Y$, with the highest weight representation
with highest weight $\nu \vec{\omega}$. The defect $\hat{Z}$-invariants is given by
\begin{align}
\hat{Z}_b (Y;W_{\nu_v};q) &= (-1)^{\pi} q^{\frac{3\sigma - TrB}{4}}  \prod_{v\neq v_1} \oint \frac{dz_v}{i2\pi z_v}(z_v - z_{v}^{-1})^{2-\deg(v)} \nonumber\\
& \times \lb \prod_{v\in V_W} \chi_{\nu_v}(z_v) \rb \sum_{\vec{l} \in 2B\intg^L + \vec{b} +\vec{\nu}} q^{-\frac{(\vec{l},B^{-1}\vec{l})}{4}} \prod_{v} z_{v}^{l_v}.
\end{align}
\end{Defn}
where $\chi_{\nu_v}$ is the $sl(2)$ character,
$$
\chi_{\nu_v}(z) = \frac{z^{\nu +1} - z^{-\nu -1} }{z - z^{-1}} = \sum_{k=0}^{\nu} z^{\nu -2k} \in \intg [z^{\pm 1}].  
$$
We derive the following surgery formula that is consistent with (9).
\begin{Thm} Let $Y$ be the complement of a knot $K$ in an integral homology sphere $\hat{Y}$ and let $(Y_{p/r}, W_{\nu})$ be the result of Dehn surgery along $K$ in the presence of a Wilson line $W_{\nu}$ associated with the highest weight representation of $sl(2)$ of highest weight $\nu \in \nat$ with slope $p/r \in \rational^{\ast}$. Suppose that both $\hat{Y}$ and $\hat{Y_{p/r}}$ are negative definite plumbed manifolds. Let $F_K (x,q)$ be the series associated with $K$. Then, the invariants of $(Y_{p/r}, W_{\nu})$ are givne by
\begin{align}
\hat{Z}_{b+\nu} (Y_{p/r}; W_{\nu}, q)  & = \epsilon q^d  \mathcal{L}^{(b+\nu)}_{p/r} \lsb (x^{\frac{1}{2r}} - x^{-\frac{1}{2r}} ) F_K (x,q) \chi_{v}(x^{\frac{1}{2}})\rsb,\\
\mathcal{L}^{(b+\nu)}_{p/r} : x^u q^v & \mapsto \begin{cases}
q^{-r u^2/p}q^v , & \text{if}\quad ru - \frac{b+\nu}{2} \in p\intg\\
 0  , & \text{otherwise}
\end{cases} \nonumber\\
\frac{b+\nu}{2} & \in \intg + \frac{r+1}{2} + \frac{r\nu}{2}\quad \text{mod}\, p \nonumber
\end{align}
\end{Thm}
\begin{Rmk} In the absence of the loop operator $b \in \intg  + (r+1)/2$~\cite{GM}. The $Spin^c$ structure label $b$ and that of \cite{GM} differ by $1/2$. 
\end{Rmk}
In \cite{CCKPS}, it states the shift $b \rightarrow b+ \nu$ when a loop operator is present. This shift is necessary but insufficient. Specifically, there is an additional $r\nu/2$ term, which cannot be obtained from the shift. Consequently, this extra term is not stated in \cite{CCKPS}. Another flaw is that the argument of the character was stated as $x^{1/2r}$ in \cite{CCKPS}, however, it needs to be $x^{1/2}$.
\newline

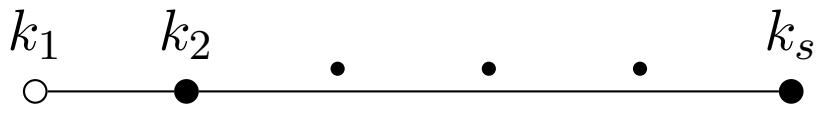
\begin{figure}[t]
\centering
\begin{tikzpicture}[
    scale=1,
    vertex/.style={draw, circle, fill=white, inner sep=1.5pt},
    dot/.style={draw, circle, fill=black, inner sep=0.8pt}
]
    \node[vertex, label=above:$k_1$] (v1) at (0,0) {};
    \node[vertex,fill=black, label=above:$k_2$] (v2) at (1,0) {};
    \node[vertex,fill=black, label=above:$k_s$] (vs) at (5,0) {};

    \draw (v1) -- (v2);
    \draw (v2) -- (vs);

    \node[dot] at (2,0.15) {};
    \node[dot] at (3,0.15) {};
    \node[dot] at (4,0.15) {};
\end{tikzpicture}
\caption{Plumbing graphs of the solid torus $S_{p/r}$. The distinguished vertex is the first vertex as indicated by an open circle. The ellipsis indicates intermediate vertices on the leg whose framing coefficients are determined by the continued fraction expansion of $p/r$.}
\end{figure}

\noindent To derive the above formula, we first need  $\hat{Z}$ of the solid torus $S_{p/r}$ with the loop operator wrapping the distinguished vertex (see Figure 4). This is an extension of the result in \cite{GM}. From the partial surgery formula, we get
\begin{align}
\hat{Z}_{b+\nu}(S_{p/r},W_{\nu},z_1,n,q) &= (-1)^{\pi} q^{\frac{3\sigma - TrB}{4}} \chi_{\nu}(z_1) \prod_{v\neq v_1} \oint \frac{dz_v}{i2\pi z_v}(z_v - z_{v}^{-1})^{2-\deg(v)} \nonumber\\
& \times \sum_{\vec{l} \in 2B\intg^L + \vec{b} +\vec{\nu}} q^{-\frac{(\vec{l},B^{-1}\vec{l})}{4}} \prod_{v} z_{v}^{l_v} \nonumber\\
&  = (-1)^{\pi}  q^{\frac{3\sigma - TrB}{4}} \frac{z_1^{\nu+1}- z_1^{-\nu -1}}{z_1 - z_1^{-1}} \lb -\sum_{\Lambda^{+}} q^{-\frac{(\vec{l},B^{-1}\vec{l})}{4}} z_{1}^{l_1} + \sum_{\Lambda^{-}} q^{-\frac{(\vec{l},B^{-1}\vec{l})}{4}} z_{1}^{l_1} \rb,
\end{align}
where
$$
\Lambda^{\pm} = \lac \vec{l}=(2j_{\pm} + 1+\nu,\vec{0},\pm 1 ) \rac.
$$
\noindent The adjacency matrix of $S_{p/r}$ is
$$
B= \begin{pmatrix}
k_1 & 1   & 0 & \dots  &  \dots &  \dots\\
1   & k_2 & 1 & 0 &  \dots &  \dots\\
0   & 1   & k_3 & 0 &  \dots &  \dots\\
0   & \dots &  \dots   &  \ddots &  \dots &  \dots\\
0   & \dots &  \dots   & \dots &  k_{s-1} & 1 \\
0   & \dots &  \dots & \dots &  1 & k_s \\
\end{pmatrix}
$$
where $k_i$'s come from the continued fraction expansions of $p/r$,
$$
\frac{p}{r} = 
k^{i}_1 -\cfrac{1}{k^{i}_2 -\cfrac{1}{\ddots - \frac{1}{k^{i}_s}}}.
$$
The determinant of $B$ is $\pm p$. The $q$ exponent in (11) is
\begin{align*}
-\frac{(\vec{l},B^{-1}\vec{l})}{4} & = -\frac{1}{4p} \lb r(2j_{\pm} +1+\nu )^2 \pm 2\epsilon (2j_{\pm} +1+\nu ) + D \rb\\
  & =  -\frac{r}{p} \lb j_{\pm} + \frac{1+\nu}{2} \pm \frac{\epsilon}{2r} \rb^2 + \frac{1}{4pr} - \frac{D}{p} 
\end{align*}
where $B^{-1}_{11}=r/p, B^{-1}_{1s}=\epsilon/p, B^{-1}_{ss}= D/p$ and $D$ is the determinant of the top-left $(s-1) \times (s-1)$ minor in $B$ and $\epsilon=sign(p) (-1)^{\pi +1}$ are used.
\newline

\noindent In the presence of the loop operator, the contributing values of $j_{\pm}$ are
\begin{equation}
r \lb j_{+} + \frac{1+\nu}{2} + \frac{\epsilon}{2r} \rb = pn + \frac{b+\nu}{2} = r \lb j_{-} + \frac{1+\nu}{2} - \frac{\epsilon}{2r} \rb
\end{equation}
Then substituting this into (11) yields
$$
\hat{Z}_{b+\nu}(S_{p/r},W_{\nu},z_1,n,q) = (-1)^{\pi} q^{\alpha(p,r)}  q^{-\frac{\lb pn+\frac{b+\nu}{2}\rb^2}{pr}} \chi_{\nu}(z_1) \begin{cases}
z_1^{2j_{\pm} +1} , & \text{if}\quad j_{\pm}= \frac{pn + (b+\nu)/2}{r} - \frac{1+\nu}{2} \mp \frac{\epsilon}{2r} \in \intg\\
0 , & \text{otherwise}
\end{cases}
$$
where
$$
\alpha(p,r) = \frac{3\sigma - TrB}{4}+ \frac{1}{4pr} - \frac{D}{p}.
$$
The relative $Spin^c$ conjugation symmetry 
$$
\hat{Z}_{-(b+\nu)}(Y_K, W_{\nu}; z,n,q) = -\hat{Z}_{b+\nu}(Y_K, W_{\nu}; z^{-1},-n,q)
$$
determines $Spin^c (S_{p/r},\ptl S_{p/r}; W_{\nu})$. From above, we have
\begin{align}
\hat{Z}_{b+\nu}(S_{p/r},W_{\nu},z_1,q) & = (-1)^{\pi} q^{\alpha(p,r)} \chi_{\nu}(z_1) \lb - \sum_{\Lambda^{+}} z_1^{2j_{+} +1+\nu} q^{-\frac{r}{p}\lb j_{+} + \frac{1+\nu}{2} + \frac{\epsilon}{2r} \rb^2 } \right.\\
& \left. + \sum_{\Lambda^{-}} z_1^{2j_{-} +1+\nu} q^{-\frac{r}{p}\lb j_{-} + \frac{1+\nu}{2} - \frac{\epsilon}{2r} \rb^2 } \rb \nonumber
\end{align}
It is straightforward to deduce from the symmetry that
$$
\frac{b+\nu}{2} \in \intg + \frac{r+1}{2} +  \frac{r\nu}{2} \quad \text{mod}\, p
$$
This in turn implies that
$$
Spin^c (S_{p/r},\ptl S_{p/r}; W_{\nu}) \cong \begin{cases}
\intg  , & \text{if}\quad (r,\nu)= (odd,even)\\
\intg + \frac{1}{2} , & otherwise   \\
\end{cases}
$$

\noindent \textit{Proof of Theorem 2}. The surgery $Y_{p/r}$ is obtained by gluing a (knotted) solid torus $S_{p/r}$ with a loop operator wrapping the boundary of $S_{p/r}$ to a knot complement $F_K (x,q)$. In its plumbing graph presentation, the loop operator $W_{\nu}$ is inserted at the distinguished vertex of $\Gamma(S_{p/r})$. We apply the gluing formula,
$$
\hat{Z}_{b+\nu} (Y_{p/r}; W_{\nu}, q) = (-1)^\tau q^{\zeta} \sum_{n}  \oint \frac{dz}{i2\pi z} f_k (z,q) (z-z^{-1}) \hat{Z}_{b+\nu}(S_{p/r}; W_{\nu}; z,n, q).
$$
where $x=z^2$ and $F_K = f_K (z-z^{-1})$. After substituting (13),
$$
\hat{Z}_{b+\nu} (Y_{p/r}; W_{\nu}, q)  =  (-1)^\tau q^{\zeta + \frac{3\sigma - Tr B}{4} + \frac{1}{4pr} - \frac{D}{4p}}  \oint \frac{dz}{i2\pi z} f_k (z,q) (z^{\nu+1} - z^{-\nu-1})
$$
$$
\times \lb -\sum_{\Lambda^{+} } z^{2j_{+} +1 +\nu} q^{-\frac{r}{p} (j_{+} + \frac{1+\nu}{2} + \frac{\epsilon}{2r} )^2 } +  \sum_{\Lambda^{-} } z^{2j_{-} +1 +\nu} q^{-\frac{r}{p} (j_{-} + \frac{1+\nu}{2} - \frac{\epsilon}{2r} )^2 } \rb
$$
$$
= (-1)^\tau q^{\zeta + \frac{3\sigma - Tr B}{4} + \frac{1}{4pr} - \frac{D}{4p}} \oint \frac{dz}{i2\pi z}  \sum_{t,g} c_{t,g} z^{2t} q^g \lsb \sum_{\Lambda^{+} } q^{-\frac{r}{p} (j_{+} + \frac{1+\nu}{2} + \frac{\epsilon}{2r} )^2 } \lb -z^{2j_{+} +2 +2\nu} + z^{2j_{+}} \rb \right.
$$
$$
\left. + \sum_{\Lambda^{-} } q^{-\frac{r}{p} (j_{-} + \frac{1+\nu}{2} - \frac{\epsilon}{2r} )^2 } \lb  z^{2j_{-} +2 +2\nu} -  z^{2j_{-} } \rb \rsb
$$
where $f_k (z,q)= \sum_{t,g} c_{t,g} z^{2t} q^g$ is used. The integral picks out constant terms (see Remark 2~\footnote{This also holds for the $sl(2)$ case.}).
$$
t= -(j_{\pm} +1 + \nu ),   \quad t= -j_{\pm}.
$$
Then we get
$$
\hat{Z}_{b+\nu} (Y_{p/r}; W_{\nu}, q)  =  (-1)^\tau q^{\zeta + \frac{3\sigma - Tr B}{4} + \frac{1}{4pr} - \frac{D}{4p}} \sum_{g} q^g \lsb -\sum_{\Lambda^{+} } q^{-\frac{r}{p} (t+ \frac{1+\nu}{2} - \frac{\epsilon}{2r})^2} \right.
$$
$$
\left.  + \sum_{\Lambda^{+} }  q^{-\frac{r}{p} (t - \frac{1+\nu}{2} - \frac{\epsilon}{2r})^2} + \sum_{\Lambda^{-} }   q^{-\frac{r}{p} (t+ \frac{1+\nu}{2} +\frac{\epsilon}{2r})^2} -  \sum_{\Lambda^{-} }   q^{-\frac{r}{p} (t - \frac{1+\nu}{2} +\frac{\epsilon}{2r})^2} \rsb
$$
Since 
$$
(x^{1/2r} - 	x^{-1/2r}) F_K (x,q) \chi_{\nu}(x^{1/2})= \sum_{t,g}c_{t,g}q^g \lb x^{t+\frac{1}{2r}+\frac{1+\nu}{2}} + x^{t-\frac{1}{2r}-\frac{1+\nu}{2}} -x^{t-\frac{1}{2r}+\frac{1+\nu}{2}} -x^{t+\frac{1}{2r}-\frac{1+\nu}{2}} \rb,
$$
we let $u= t \pm \frac{1+\nu}{2} \pm \frac{\epsilon}{2}$, this implies the Laplace transform in Theorem 2 after setting 
$$
\epsilon= sign(p) (-1)^{\tau +1},\quad d= \zeta +  \frac{3\sigma - Tr B}{4} + \frac{1}{4pr} - \frac{D}{4p}.
$$
Furthermore, the relations $u(t(j_{\pm}))$ and (12) lead to
$$
ru - \frac{b+\nu}{2} \in p\intg.
$$
Note that $-(b+\nu)$ is equivalent to  $b+\nu$ by the $Spin^c$ conjugation symmetry of $\hat{Z}$. This is consistent with the fact that $u$ appears as $u^2$ in the Laplace transform, thus the signs of $u$ are irrelevant.

\subsection{Examples}

\begin{figure}[t]
\begin{center}
\begin{tikzpicture}[scale=1]
\centering
\tikzstyle{every node}=[draw,shape=circle]

\draw (0,0) node[circle,fill,inner sep=1pt,label=above:$-1$](){}; 
\draw (0,0)  -- (1,1) node[circle,fill,inner sep=1pt,label=right:$-3$](){};
\draw (0,0)  -- (-1,1) node[circle,fill,inner sep=1pt,label=left:$-2$](){};

\draw (0,0) -- (0,-1) node[circle,fill,inner sep=1pt,label=right:$-7$](){};

\end{tikzpicture}
\quad 
\begin{tikzpicture}[scale=1]
\centering
\tikzstyle{every node}=[draw,shape=circle]

\draw (0,0) node[circle,fill,inner sep=1pt,label=above:$-1$](){}; 
\draw (0,0)  -- (1,1) node[circle,fill,inner sep=1pt,label=right:$-3$](){};
\draw (0,0)  -- (-1,1) node[circle,fill,inner sep=1pt,label=left:$-2$](){};

\draw (0,0) -- (0,-1) node[circle,fill,inner sep=1pt,label=right:$-7$](){};

\draw (0,0) -- (0,-2) node[circle,fill,inner sep=1pt,label=right:$-2$](){};

\end{tikzpicture}
\quad 
\begin{tikzpicture}[scale=1]
\centering
\tikzstyle{every node}=[draw,shape=circle]

\draw (0,0) node[circle,fill,inner sep=1pt,label=above:$-1$](){}; 
\draw (0,0)  -- (1,1) node[circle,fill,inner sep=1pt,label=right:$-3$](){};
\draw (0,0)  -- (-1,1) node[circle,fill,inner sep=1pt,label=left:$-2$](){};

\draw (0,0) -- (0,-1) node[circle,fill,inner sep=1pt,label=right:$-7$](){};
\draw (0,0) -- (0,-2) node[circle,fill,inner sep=1pt,label=right:$-2$](){};
\draw (0,0) -- (0,-3) node[circle,fill,inner sep=1pt,label=right:$-2$](){};

\end{tikzpicture}
\end{center}
\caption{The plumbing graphs of $\Sigma(2,3,7)$ (left), $\Sigma(2,3,13)$ (middle) and $\Sigma(2,3,19)$ (right).}
\end{figure}
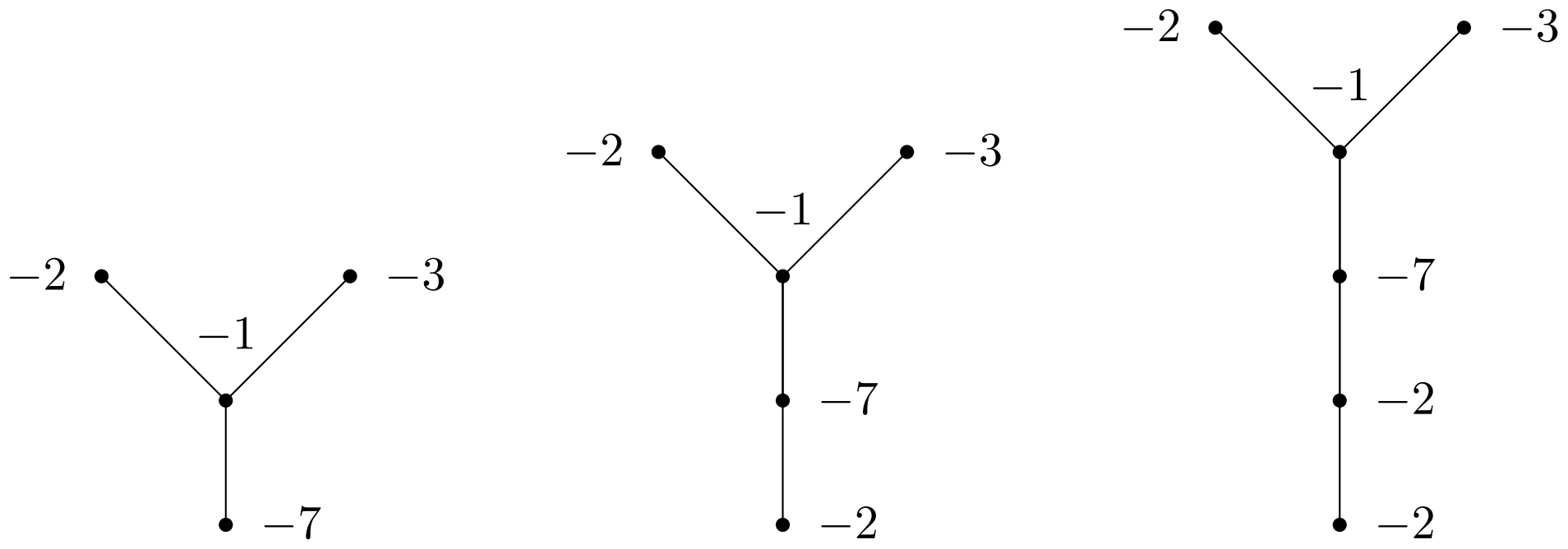

We verify the examples that, according to Definition 2 in \cite{CCKPS}, produce vanishing or inconsistent results compared to that of Definition 1. From (10), we get

\begin{itemize}
	\item $(\frac{p}{r}=-\frac{1}{2}, w=1)$ : $\hat{Z}[S^3_{-\frac{1}{2}}(3_1),W_1] \cong 1-q^2-q^6+q^{10}-q^{15}-q^{16}+q^{21}+q^{22}-q^{29}+q^{37}+q^{49}-q^{59} + \cdots$ 
	
	\item $(\frac{p}{r}=-\frac{1}{2}, w=2)$ : $\hat{Z}[S^3_{-\frac{1}{2}}(3_1),W_2] \cong 1-q-q^3+q^4-q^8-q^9+q^{13}+q^{14}-q^{19}-q^{20}+q^{26}+q^{27}-q^{35} + \cdots$ 
	
	\item $(\frac{p}{r}=-\frac{1}{2}, w=3)$ : $\hat{Z}[S^3_{-\frac{1}{2}}(3_1),W_3] \cong 1-q^2-q^4+q^5+q^6+q^8-q^9-q^{10}+q^{14}+q^{15}-q^{20}-q^{21}+q^{27} + \cdots$ 
	
	\item 
	$(\frac{p}{r}=-\frac{1}{3}, w=1)$ : $\hat{Z}[S^3_{-\frac{1}{3}}(3_1),W_1] \cong 1-q^2-q^9+q^{13}-q^{23}-q^{24}+q^{29}+q^{30}-q^{44}+q^{52}+q^{73}-q^{83} + \cdots$ 
	
	\item $(\frac{p}{r}=-\frac{1}{3}, w=2)$ : $\hat{Z}[S^3_{-\frac{1}{3}}(3_1),W_2] \cong 1-q-q^3+q^4-q^{12}-q^{13}+q^{17}+q^{18}-q^{29}-q^{30}+q^{36}+q^{37} + \cdots$ 
	
	\item $(\frac{p}{r}=-\frac{1}{3}, w=3)$ : $\hat{Z}[S^3_{-\frac{1}{3}}(3_1),W_3] \cong 1-q^2-q^7+q^8+q^9+q^{11}-q^{12}-q^{13}+q^{22}+q^{23}-q^{28}-q^{29} + \cdots,$ 
	
\end{itemize}
where $\cong$ denotes up to an overall $q$ factor. These results are in agreement with that of (9), where $S^3_{-1/r}(3_1) \approx \Sigma(2,3,6r+1)$ was used~\cite{M}.

\subsection{Invariance for $sl(2|1)$}

We move onto the complex $sl(2|1)$ case. The supercharacter $\chi_{+}$ and character $\chi_{-}$ of finite dimensional typical representations $R$ of highest weights $\Lambda=(j,u)\in (\nat/2,\complex \backslash \lac \pm 2j \rac)$ are given by~\cite{K}
\begin{align*}
\chi_{+} (R(j,u)) & = \frac{\prod_{\alpha \in \Delta^{+}_{1}} e^{\alpha/2} + e^{-\alpha/2}}{\prod_{\alpha \in \Delta^{+}_{0}} e^{\alpha/2} - e^{-\alpha/2}} \sum_{w\in W} \epsilon (w) e^{w(\Lambda+ \rho)}\\
\chi_{-} (R(j,u)) & = \frac{\prod_{\alpha \in \Delta^{+}_{1}} e^{\alpha/2} - e^{-\alpha/2}}{\prod_{\alpha \in \Delta^{+}_{0}} e^{\alpha/2} - e^{-\alpha/2}} \sum_{w\in W} \epsilon^{\prime} (w) e^{w(\Lambda+ \rho)},
\end{align*}
where $W$ is the Weyl group and $\Delta_{0}^{+}$ and $\Delta_{1}^{+}$ are sets of even and odd positive roots, respectively. Furthermore,
$$
\epsilon,\, \epsilon^{\prime} : W \rightarrow \lac \pm 1\rac 
$$
$\epsilon^{(\prime)}(w)=1$ if the number of reflections in $w$ expression is even and $\epsilon^{(\prime)}(w)=-1$ otherwise.\\
\noindent We observe that the difference from the character of $sl(2)$ is that a contribution from odd positive roots appears. Using coordinates of the maximal torus $y=e^{(e_1 -f)(h)}, z=e^{(e_2 -f)(h) }$ in which $e_k -f$ are odd positive roots, the above can be recast into a convenient form for our purpose, 
\begin{equation}
\chi_{\pm} (y,z;j,u) = (yz)^{\frac{u-1}{2}} (y^{\frac{1}{2}} \pm y^{-\frac{1}{2}})  (z^{\frac{1}{2}} \pm z^{-\frac{1}{2}}) \frac{\lb \frac{y}{z} \rb^{j+\frac{1}{2}} - \lb \frac{y}{z} \rb^{-j-\frac{1}{2}}}{\lb \frac{y}{z} \rb^{\frac{1}{2}} - \lb \frac{y}{z} \rb^{-\frac{1}{2}}}  \in \intg [y^{\pm 1/2}, z^{\pm 1/2}],
\end{equation}
The first and the last factors are from the maximal even subalgebra of $sl(2|1)$. The second and third factors are contributions from odd part of $sl(2|1)$. Physically, $j$ is spin and $b$ is $u(1)$ charge of a quantum particle. 
\begin{Rmk} The condition that $u\neq \pm 2j$ comes from typical property of the representations.
\end{Rmk}
A distinctive feature of (14) is that it contains contributions from $j\pm 1/2$,
\begin{equation}
\chi_{\pm} (y,z;j,u) = (yz)^{\frac{u-1}{2}} \lsb ((yz)^{1/2} + (yz)^{-1/2}) \chi_{j} \pm (\chi_{j+1/2} + \chi_{j-1/2} ) \rsb.
\end{equation}
\begin{Rmk} Note that a notation change for the highest weight compared to (9) (i.e. $2j=\nu$).
\end{Rmk}
Motivated by (7), the super $\hat{Z}$ (1) can be extended to the presence of loop operators $W_{(j_r,u_r)}(y_r,z_r)$ at vertices $r$ of $\Gamma$.
\begin{align}
\hat{Z}_{b+\mu+u, c+\mu+u} [Y (\Gamma);W_{(j,u)},q] & = (-1)^{\pi}  \prod_{v \in V} \int\limits_{\Omega} \frac{dy_v}{i2\pi y_v}\frac{dz_v}{i2\pi z_v} \lb \frac{y_v - z_v}{(1-y_v)(1-z_v)} \rb^{2- \text{deg}(v_s)} \bigg|_{\alpha_{\pm}} \\
& \times \lb \prod_{r\in V_W} \chi_{\pm} (y_r,z_r;j_r,u_r) \rb \bigg|_{\alpha_{\pm}} \Theta_{b+\mu+u, c+\mu+u} (\vec{y},\vec{z},q), \nonumber
\end{align}
\begin{equation*}
\Theta_{b+\mu+u, c+\mu+u}  = \sum_{\substack{ \vec{l_1} \in B \intg^s + \vec{b} + \vec{\mu}+ \vec{u} \\ \vec{l_2} \in B \intg^s + \vec{c} + \vec{\mu}+ \vec{u}}} q^{(\vec{l_1}, B^{-1} \vec{l_2}) } \prod_{v \in V} y_{v}^{l_{1,v}}z_{v}^{l_{2,v}}, 
\end{equation*}
where $\mu_r =2j_r$ and $\vec{\mu},\, \vec{u} \in \intg^s$ are vector representatives of highest weights $(\mu_r,u_r)$. The good chamber restriction of $\chi_{\pm}$ is determined by (3-4).
\begin{Rmk} It is important that we take the chamber restrictions of the two factors of the integrand separately.
\end{Rmk}

The super $\hat{Z}$ (1) is independent of the choice of a good chamber $\alpha_{\pm}$. Under a chamber change, the domains of $y_I$ and $z_I$ exchange. For example, $|y_I| <1$ and $|z_I| > 1$ become $|y_I| >1$ and $|z_I| < 1$ since $\alpha_{-}=-\alpha_{+}$. The symmetry of the chamber expansions (3-4) under the change ensures the independence of the choice of $\alpha_{\pm}$. However, when a Wilson loop present,  the defect super $\hat{Z}$ (16) is no longer independent of the choice of $\alpha_{\pm}$ since $\chi_{\pm} (y,z;j,u)$ in $\alpha_{+}$ chamber and in $\alpha_{+}$ chamber are not related by $y \leftrightarrow 1/y$ and $z \leftrightarrow 1/z$. This apparent inconsistency is resolved by the topological invariance.
\newline

\begin{Lem} The defect super $\hat{Z}$ (16) is invariant under the Kirby-Neumann moves only if $j>1/2$ and $u=1$.
\end{Lem}
\noindent \textit{Proof.} For move 1, the degree and framing change do not affect $\chi_{\pm }$, thus, no modification is needed. Its verification in \cite{C} (Proposition 3.3) is applicable.
\newline

\noindent For move 3, when a loop operator is wrapping a vertex of framing $k_1$ or $k_2$, under the fusion, the loop operator remains its form for the same reason as above. When loop operators are present at both vertices of framing $k_1$ and $k_2$, under fusion, the corresponding $\chi_{\pm }$'s multiply. We use the fact that $\chi_{\pm }$ are closed under multiplication
$$
\chi_{\pm }(j_1,u_1) \chi_{\pm }(j_2,u_2) = \chi_{\pm } (j_1 + j_2, u_1 + u_2).
$$
\newline
\noindent For move 2, the vertex of framing $-1$ case does not affect $\chi_{\pm }$. In the case of the vertex of framing $+1$, we recall from \cite{C} that it involves $z_v \mapsto 1/z_v$ and $y_v \mapsto 1/y_v$. After substitution, we get 
 $$
\chi_{\pm } (1/y_v, 1/z_v) = (y_v z_v)^{-\frac{u-1}{2}}  (y^{\frac{1}{2}} \pm y^{-\frac{1}{2}})  (z^{\frac{1}{2}} \pm z^{-\frac{1}{2}}) \frac{\lb \frac{y}{z} \rb^{j+\frac{1}{2}} - \lb \frac{y}{z} \rb^{-j-\frac{1}{2}}}{\lb \frac{y}{z} \rb^{\frac{1}{2}} - \lb \frac{y}{z} \rb^{-\frac{1}{2}}}.
$$
If $u\neq 1$, the product term associated with $gl(1)$ part of $sl(2|1)$ spoils the invariance. Thus, the invariance requires $u=1$, which in turn forbids $j= 1/2$.
\newline

\begin{Cor} The defect super $\hat{Z}$ (16) is independent of a choice of good chamber $\alpha_{\pm}$ for the highest weight typical representation of weight $(j>1/2,u=1)$.
\end{Cor}
\noindent \textit{Proof.} We have
$$
\chi_{\pm} (y,z;j,1) = (y^{\frac{1}{2}} \pm y^{-\frac{1}{2}})  (z^{\frac{1}{2}} \pm z^{-\frac{1}{2}}) \frac{\lb \frac{y}{z} \rb^{j+\frac{1}{2}} - \lb \frac{y}{z} \rb^{-j-\frac{1}{2}}}{\lb \frac{y}{z} \rb^{\frac{1}{2}} - \lb \frac{y}{z} \rb^{-\frac{1}{2}}} \in \intg [y^{\pm 1/2}, z^{\pm 1/2}].
$$
This is manifestly symmetric in $y \leftrightarrow 1/y$ and $z \leftrightarrow 1/z$. Consequently, under a change of good chamber $\alpha_{\pm} \mapsto \alpha_{\mp}$, 
the defect super $\hat{Z}$ (16) remains independent of a choice of $\alpha_{\pm}$.
\newline

\begin{Lem} The defect super $\hat{Z}$ (16) vanishes if $j \in \intg_{+}$.
\end{Lem}
\noindent \textit{Proof.} For $j \in \intg_{+}$, $\chi_{\pm}$ (15) are Laurent polynomials in $y^{\pm 1/2}$ and $z^{\pm 1/2}$. This implies that the integrand of (16) are series in $y^{\pm 1/2}$ and $z^{\pm 1/2}$ after the chamber expansions (3-4) are applied to the entire integrand. However, there are no $\vec{l}_1$ and $\vec{l}_2$ in the lattice theta function in (16) that can contribute since they are lattice vectors. Since the integrations over $y_v$ and $z_v$ amount to picking out constant terms after the chamber expansions, this implies (16) vanishes.
\begin{Rmk} Although it appears that only half integer values of $j$ are valid for (16), we observe from (15) that there are implicit contributions from integer $j\pm 1/2$ values.
\end{Rmk}

\subsection{The solid torus}

We compute the defect super $\hat{Z}$ of the solid torus  $S_{p/r}$ in the presence of a Wilson loop operator from (16)\, ($r> 0,\, gcd(p,r)=1$). Its plumbing graph is shown in Figure 4. We wrap the Wilson loop $W_{(j,1)}$ colored by a finite dimensional typical irreducible representation of the highest weight $(j,1)$ for $j\in \intg +1/2$ along the $T^2$ boundary of $S_{p/r}$ (i.e. the distinguished vertex). The defect super $\hat{Z}(S_{p/r}, W_{(j,1)})$ in $\alpha_i$ chamber is given by the partial surgery,
\begin{align}
\hat{Z}^{(\alpha_i)}_{b+\mu+1, c+\mu+1}(S_{p/r}, W_{(j,1)}; y_1,z_1,n,m,q) & = (-1)^{\pi} \chi_{\pm} (y_1,z_1;j,1)\bigg|_{\alpha_i}  \prod_{\substack{ v \in V \\ v \neq v_1 } } \int\limits_{\Omega} \frac{dy_v}{i2\pi y_v}\frac{dz_v}{i2\pi z_v}\\
& \times \frac{y_s - z_s}{(1-y_s)(1-z_s)} \bigg|_{\alpha_i} \sum_{\substack{ \vec{l_1} \in B \intg^s + \vec{b} + \vec{\mu}+ \vec{u} \\ \vec{l_2} \in B \intg^s + \vec{c} + \vec{\mu}+ \vec{u}}} q^{(\vec{l_1}, B^{-1} \vec{l_2}) } \prod_{v \in V} y_{v}^{l_{1,v}}z_{v}^{l_{2,v}},\nonumber
\end{align}
where $\vec{\mu}=(2j,0,\cdots,0),\, \vec{u}=(1,0,\cdots,0) \in \intg^s$.
\newline
\noindent In $\alpha_+$ chamber, the integrand becomes after applying (4)
$$
\lb \sum_{r_s =1}^{\infty} y_s^{r_s} + \sum_{w_s = 0}^{\infty} z_s^{-w_s} \rb y_s^{l_{1,s}}z_s^{l_{2,s}}
$$
Recalling Remark 2, integration over the variables $y_s$ and $z_s$ implies that
\begin{align*}
\begin{split}
\Lambda_{b,c}^{-,0} & = \lac \lb \vec{l_1} = ( r_1 + \mu_1 + 1, 0,...,0,-r_s) , \vec{l_2} = ( g_1+ \mu_1 + 1, 0,...,0,0) \rb \bigg| r_s \in \intg_+ , r_1, g_1 \in \intg \rac\\
\Lambda_{b,c}^{0,+} & = \lac \lb \vec{l_1} = ( d_1+ \mu_1 + 1, 0,...,0,0) , \vec{l_2} = (w_1+ \mu_1 + 1, 0,...,0,w_s) \rb \bigg| w_s \in \intg_{\geq 0} , d_1, w_1 \in \intg \rac.
\end{split}
\end{align*}
After the integration over $(y_s,z_s)$ we have
\begin{align}
\hat{Z}^{(\alpha_+)}_{b+\mu+1, c+\mu+1} & = (-1)^{\pi} \chi_{\pm} (y_1,z_1;j,1)\bigg|_{\alpha_+}  \lb \sum_{\Lambda_{b,c}^{-,0} } y_{1}^{r_1 + \mu_1 +1} z_{1}^{g_1 + \mu_1 +1} q^{(\vec{l_1}, B^{-1} \vec{l_2})} \right.\\
& \left. + \sum_{\Lambda_{b,c}^{0,+} } y_{1}^{d_1 + \mu_1 +1} z_{1}^{w_1 + \mu_1 +1} q^{(\vec{l_1}, B^{-1} \vec{l_2})} \rb \nonumber
\end{align}
where the exponents of $q$ are
\begin{align*}
(\vec{l_1}, B^{-1} \vec{l_2}) & = \frac{(g_1 + \mu_1 + 1)(r(r_1 + \mu_1 +1) - \epsilon r_s )}{p} \quad \text{for}\quad \Lambda_{b,c}^{-,0}\\
(\vec{l_1}, B^{-1} \vec{l_2}) & = \frac{(d_1 + \mu_1 + 1)(r(w_1 + \mu_1 +1) - \epsilon w_s )}{p} \quad \text{for}\quad \Lambda_{b,c}^{0,+}
\end{align*}
\noindent In the case of $\alpha_-$ chamber, the integrand becomes from applying (4)
$$
\lb -\sum_{w_s =0}^{\infty} y_s^{- w_s} - \sum_{r_s = 1}^{\infty} z_s^{r_s} \rb y_s^{l_{1,s}}z_s^{l_{2,s}}
$$
Applying the same method, we obtain
\begin{align}
\hat{Z}^{(\alpha_-)}_{b+\mu+1, c+\mu+1} & = (-1)^{\pi} \chi_{\pm} (y_1,z_1;j,1)\bigg|_{\alpha_-}  \lb -\sum_{\Lambda_{b,c}^{+,0} } y_{1}^{w_1 + \mu_1 +1} z_{1}^{h_1 + \mu_1 +1} q^{(\vec{l_1}, B^{-1} \vec{l_2})}  \right.\\
&  \left. - \sum_{\Lambda_{b,c}^{0,-} } y_{1}^{v_1 + \mu_1 +1} z_{1}^{r_1 + \mu_1 +1} q^{(\vec{l_1}, B^{-1} \vec{l_2})} \rb \nonumber
\end{align}
where
\begin{align*}
\begin{split}
\Lambda_{b,c}^{0,-} & = \lac \lb \vec{l_1} = ( r^{\prime}_1 + \mu_1 + 1, 0,...,0,-r^{\prime}_s) , \vec{l_2} = ( v_1+ \mu_1 + 1, 0,...,0,0) \rb \bigg| r^{\prime}_s \in \intg_+ , r^{\prime}_1, v_1 \in \intg \rac\\
\Lambda_{b,c}^{+,0} & = \lac \lb \vec{l_1} = ( h_1 + \mu_1 + 1, 0,...,0,0) , \vec{l_2} = (w^{\prime}_1+ \mu_1 + 1, 0,...,0,w^{\prime}_s) \rb \bigg| w^{\prime}_s \in \intg_{\geq 0} , h_1, w^{\prime}_1 \in \intg \rac.
\end{split}
\end{align*}
The exponents of $q$ are
\begin{align*}
(\vec{l_1}, B^{-1} \vec{l_2}) & = \frac{(h_1 + \mu_1 + 1)(r(w^{\prime}_1 + \mu_1 +1) + \epsilon w^{\prime}_s )}{p} \quad \text{for}\quad \Lambda_{b,c}^{+,0}\\
(\vec{l_1}, B^{-1} \vec{l_2}) & = \frac{(v_1 + \mu_1 + 1)(r(r^{\prime}_1 + \mu_1 +1) - \epsilon r^{\prime}_s )}{p} \quad \text{for}\quad \Lambda_{b,c}^{0,-}
\end{align*}

\noindent  Next we set in $\alpha_{+}$ chamber,
\begin{align}
r(r_1 + \mu_1 +1 ) & = pn +b + \mu_1 +1 + \epsilon r_s\\
r(g_1 + \mu_1 +1 ) & = pm +c + \mu_1 +1 \nonumber\\
r(w_1 + \mu_1 +1 ) & = pm +c + \mu_1 + 1 - \epsilon w_s \nonumber\\
r(d_1 + \mu_1 +1 ) & = pn +b + \mu_1 +1\nonumber
\end{align}
In  $\alpha_{-}$ chamber, we set
\begin{align}
r(w^{\prime}_1 + \mu_1 +1) & = pn +b + \mu_1 +1 - \epsilon w^{\prime}_s\\
r(h_1 + \mu_1 +1) & = pm +c  + \mu_1 +1\nonumber\\
r(r^{\prime}_1 + \mu_1 +1)  & = pm +c  + \mu_1 +1 + \epsilon r^{\prime}_s\nonumber\\
r(v_1 + \mu_1 + 1) & =   pn +b +  \mu_1 +1\nonumber
\end{align}
We arrive at
$$
\hat{Z}_{b+\mu+1, c+\mu+1}(S_{p/r}, W_{(j,1)}; y_1,z_1,n,m,q)  = \hat{Z}^{(\alpha_+)}_{b+\mu+1, c+\mu+1} + \hat{Z}^{(\alpha_-)}_{b+\mu+1, c+\mu+1}
$$
\begin{align}
& = (-1)^{\pi} \chi_{\pm} (y_1,z_1;j,1)\bigg|_{\alpha_+} q^{\frac{(pn+b+ \mu+1)(pm+c+\mu+1)}{pr}} \lb  y_1^{\frac{pn+b+\mu+1}{r}} z_1^{\frac{pm+c+\mu+1}{r}} + \sum_{ j = 1 }^{\infty} y_1^{\frac{pn+b+\mu+1 + \epsilon j}{r}} z_1^{\frac{pm+c+\mu+1}{r}} \right. \nonumber\\
&  \left. + y_1^{\frac{pn+b+\mu+1}{r}} z_1^{\frac{pm+c+\mu+1 - \epsilon j }{r}} \rb\nonumber\\
& + (-1)^{\pi +1} \chi_{\pm} (y_1,z_1;j,1)\bigg|_{\alpha_-}  q^{\frac{(pn+b+ \mu+1)(pm+c+\mu+1)}{pr}}\lb  y_1^{\frac{pn+b+\mu+1}{r}} z_1^{\frac{pm+c+\mu+1}{r}} + \sum_{ j = 1 }^{\infty} y_1^{\frac{pn+b+\mu+1 - \epsilon j}{r}} z_1^{\frac{pm+c+\mu+1}{r}} \right.\nonumber\\
& \left. + y_1^{\frac{pn+b+\mu+1}{r}} z_1^{\frac{pm+c+\mu+1 + \epsilon j }{r}} \rb
\end{align}
It is straightforward to verify that (22) satisfies the relative $Spin^c$ conjugation symmetry
$$
\hat{Z}_{-(b+\mu+1), -(c+\mu+1)}(S_{p/r}, W_{(j,1)}; y_1,z_1,n,m,q) = -\hat{Z}_{b+\mu+1, c+\mu+1}(S_{p/r}, W_{(j,1)};y_{1}^{-1},z_{1}^{-1},-n,-m,q)
$$
From above we deduce that
$$
b+\mu+1 \in \intg + r(\mu+1)\quad \text{mod}\, p,\qquad  c+\mu+1 \in \intg + r(\mu+1)\quad \text{mod}\, p
$$

\subsection{The defect surgery}

In \cite{C}, gluing between two plumbed 3-manifolds with torus boundaries $Y_1 \cup_{T^2} Y_2 = Y = Y(\Gamma)$ was characterized by the following formula.
\begin{equation*}
\hat{Z}_{b,c}[Y;q] = (-1)^{\tau} q^{\chi} \sum_{n,m} \int \frac{dy}{i2\pi y}\frac{dz}{i2\pi z} \hat{Z}^{(\alpha_i)}_{b_1 ,c_1} (Y_1 ; y,z,n,m,q) \hat{Z}^{(\alpha_i)}_{b_2 ,c_2} (Y_2 ; y,z,n,m,q)
\end{equation*}
where $\tau = \pi(Y) - \pi(Y_1) -\pi(Y_2)$ and $\chi \in \rational$~\footnote{Its formula is written in \cite{C} (Seciton 6.1); it is not be used here.} for any choice of chamber $\alpha_i , i=\pm$.
\newline
\noindent In the presence of a Wilson loop operator $W_{(j,1)}$ wrapping the $T^2$ boundary of $S_{p/r}$, a natural extension and application of above to $Y_1$ being plumbed knot complement and $Y_2$ being a $S_{p/r}$ is
\begin{equation}
\hat{Z}_{b+\mu+1, c+\mu+1} [Y (\Gamma); W_{(j,1)},q] = \sum_{n,m}  \int_{\Omega} \frac{dy}{i2\pi y} \frac{dz}{i2\pi z} F_{K}^{(\alpha_{\pm})} (y,z,q) \hat{Z}_{b+\mu+1, c+\mu+1} ( S_{p/r},W_{(j,1)};y,z,n,m,q )
\end{equation}
This leads to the following relation between the defect super $F_K$ and $\hat{Z}$. 
\begin{Thm}
Let $Y_K$ be the complement of a knot $K$ in the $S^3$ and let $Y_{p/r}$ be the result of Dehn surgery along $K$ with slope $p/r \in \rational^{\ast}$. A Wilson loop operator $W_{(j,1)}$ colored by a heighest weight typical finite dimensional irreducible representation of $sl(2|1)$ wrap the boundary of $S_{p/r}$. Assume that $Y_K$ and $Y_{p/r}$ are represented by negative definite plumbings. Then the invariants of $Y_{p/r}$ in the presence of $W_{(j,1)}$ are given by
$$
\hat{Z}_{b+\mu+1, c+\mu+1} [Y (\Gamma); W_{(j,1)},q] = (-1)^{\tau} \mathcal{L}^{(\alpha_{\pm} ;\, p/r )}_{b+\mu+u,c+\mu+u} \lsb F^{(\alpha_{\pm})}_K (y,z,q) \chi_{\pm}(y,z; j,1) \rsb,
$$
where the Laplace transform for the $\alpha_+ $ chamber is the sum of the following four:
$$
\mathcal{L}^{(\alpha_+ ;\, p/r )}_{1} : y^{\alpha}z^{\beta}q^{\gamma} \sum_{k=0}^{j-\frac{1}{2}} \frac{y^{j+\frac{1}{2}-k}}{z^{j-\frac{1}{2}-k}}\mapsto
$$
$$
q^{\gamma} 
\begin{cases}
\sum\limits_{k=0}^{j-\frac{1}{2}} \sum\limits_{r_s = r_{s,min}}^{\infty} q^{\frac{(\beta-(j-\frac{1}{2}-k))(r (\alpha +j +\frac{1}{2}-k ) + \epsilon r_s )}{p}}, &
\begin{aligned}
\text{if}\quad & r (\alpha +j +1/2-k) + \epsilon r_s + b +\mu+1 \in p\intg, \\
               & r( \beta-(j-1/2-k) ) + c +\mu+1 \in p\intg
\end{aligned} \\
\sum\limits_{k=0}^{j-\frac{1}{2}} \sum\limits_{w_s = w_{s,min} }^{\infty} q^{\frac{(\alpha +j +\frac{1}{2}-k )(r ( \beta-(j-\frac{1}{2}-k) )- \epsilon w_s )}{p}}, &
\begin{aligned}
\text{if}\quad & r ( \beta-(j-1/2-k)) - \epsilon w_s + c +\mu+1 \in p\intg, \\
               & r(\alpha +j +1/2-k ) + b +\mu+1 \in p\intg
\end{aligned} \\
0, & \text{otherwise}
\end{cases}
$$
$$
\mathcal{L}^{(\alpha_+ ;\, p/r )}_{2} : y^{\alpha}z^{\beta}q^{\gamma} \sum_{k=0}^{j-\frac{1}{2}} \frac{y^{j-\frac{1}{2}-k}}{z^{j+\frac{1}{2}-k}}\mapsto
$$
$$
q^{\gamma} 
\begin{cases}
\sum\limits_{k=0}^{j-\frac{1}{2}} \sum\limits_{r_s = r_{s,min}}^{\infty} q^{\frac{(\beta-(j+\frac{1}{2}-k))(r (\alpha + j -\frac{1}{2}-k ) + \epsilon r_s )}{p}}, &
\begin{aligned}
\text{if}\quad & r (\alpha +j -1/2-k) + \epsilon r_s + b +\mu+ 1 \in p\intg, \\
               & r (\beta- ( j+1/2-k) ) + c +\mu+ 1 \in p\intg
\end{aligned} \\
\sum\limits_{k=0}^{j-\frac{1}{2}} \sum\limits_{w_s = w_{s,min} }^{\infty} q^{\frac{(\alpha +j -\frac{1}{2}-k )(r ( \beta-(j+\frac{1}{2}-k) )- \epsilon w_s )}{p}}, &
\begin{aligned}
\text{if}\quad & r (\beta-(j+1/2-k)) - \epsilon w_s + c +\mu+1 \in p\intg, \\
               & r (\alpha +j -1/2-k ) + b +\mu+1 \in p\intg
\end{aligned} \\
0, & \text{otherwise}
\end{cases}
$$
$$
\mathcal{L}^{(\alpha_+ ;\, p/r )}_{3} : \pm y^{\alpha}z^{\beta} q^{\gamma} \sum_{k=0}^{j+\frac{1}{2}} \lb \frac{y}{z}\rb^{j+\frac{1}{2}-k}   \mapsto
$$
$$
\pm q^{\gamma} 
\begin{cases}
\sum\limits_{k=0}^{j+\frac{1}{2}} \sum\limits_{r_s = r_{s,min}}^{\infty} q^{\frac{(\beta-(j+\frac{1}{2}-k))(r (\alpha + j +\frac{1}{2}-k ) + \epsilon r_s )}{p}}, &
\begin{aligned}
\text{if}\quad & r (\alpha +j +1/2-k) + \epsilon r_s + b +\mu+ 1 \in p\intg, \\
               & r (\beta- (j+1/2-k) ) + c +\mu+ 1 \in p\intg
\end{aligned} \\
\sum\limits_{k=0}^{j+\frac{1}{2}} \sum\limits_{w_s = w_{s,min} }^{\infty} q^{\frac{(\alpha +j +\frac{1}{2}-k )(r ( \beta-(j+\frac{1}{2}-k) )- \epsilon w_s )}{p}}, &
\begin{aligned}
\text{if}\quad & r (\beta-(j+1/2-k)) - \epsilon w_s + c +\mu+1 \in p\intg, \\
               & r (\alpha +j +1/2-k ) + b +\mu+1 \in p\intg
\end{aligned} \\
0, & \text{otherwise}
\end{cases}
$$
$$
\mathcal{L}^{(\alpha_+ ;\, p/r )}_{4} : \pm y^{\alpha}z^{\beta} q^{\gamma} \sum_{k=0}^{j-\frac{1}{2}} \lb \frac{y}{z}\rb^{j-\frac{1}{2}-k}   \mapsto
$$
$$
\pm q^{\gamma} 
\begin{cases}
\sum\limits_{k=0}^{j-\frac{1}{2}} \sum\limits_{r_s = r_{s,min}}^{\infty} q^{\frac{(\beta-(j-\frac{1}{2}-k))(r (\alpha - j +\frac{1}{2}-k ) + \epsilon r_s )}{p}}, &
\begin{aligned}
\text{if}\quad & r (\alpha +j -1/2-k) + \epsilon r_s + b +\mu+ 1 \in p\intg, \\
               & r (\beta- (j-1/2-k) ) + c +\mu+ 1 \in p\intg
\end{aligned} \\
\sum\limits_{k=0}^{j-\frac{1}{2}} \sum\limits_{w_s = w_{s,min} }^{\infty} q^{\frac{(\alpha +j -\frac{1}{2}-k )(r ( \beta-(j-\frac{1}{2}-k) )- \epsilon w_s )}{p}}, &
\begin{aligned}
\text{if}\quad & r (\beta-(j-1/2-k)) - \epsilon w_s + c +\mu+1 \in p\intg, \\
               & r (\alpha +j -1/2-k ) + b +\mu+1 \in p\intg
\end{aligned} \\
0, & \text{otherwise}
\end{cases}
$$
$$
r_{s,min} \geq 1,\quad w_{s,min} \geq 0,
$$
$$
\mu  =2j,\quad j\in \intg_{+} + \frac{1}{2},\quad  \epsilon = (-1)^{\tau + 1} sign(p) ,\quad \tau = \pi(Y_{p/r}) - \pi(\intg HS \backslash n(K))  - \pi(S_{p/r}),
$$
where $\pm$ correspond to the character(+) and supercharacter(-). The Laplace transform for $\alpha_{-}$ chamber is recorded in Appendix A.
\end{Thm}
These Laplace transforms are the contributions from $\chi^{\pm}_j$ and $\chi^{\pm}_{j\pm 1/2}$.
\begin{Rmk} The ranges of the infinite sums over $r_s$ and $w_s$ are $r_{s,min}+ np$ and  $w_{s,min} + np,\, n\in \nat$.
\end{Rmk}
\noindent \textit{Proof}. Without loss of generality, we consider $|y|<1$ and $|z|>1$ case and call corresponding good chamber $\alpha_{+}$.
Expressing $F_K$ as
$$
F^{(\alpha_+)}_K (y,z,q) = \sum\limits_{\alpha , \beta , \gamma} c_{\alpha\beta\gamma} y^{\alpha} z^{\beta} q ^{\gamma},\quad \alpha \in \intg_{\geq 0},\, \beta \in \intg_{\leq 0},\, \gamma \in \intg
$$
where $(\alpha , \beta,\gamma) \neq (0,0, \intg^{\ast})$ and $c_{000}\in \intg^{\ast}$. Using (14) and (18), its integrand becomes
\begin{align}
F^{(\alpha_+)}_K \hat{Z}^{(\alpha_+)} & = \lb \sum_{\alpha,\beta,\gamma} c_{\alpha\beta\gamma}y^{\alpha}z^{\beta}q^{\gamma}\rb \lsb \sum_{k=0}^{j-1/2} \lb \frac{y^{j+1/2-k}}{z^{j-1/2-k}} + \frac{y^{j-1/2-k}}{z^{j+1/2-k}} \rb \pm \sum_{k=0}^{j+1/2} \lb \frac{y^{j}}{z} \rb^{j+1/2-k} \right.\nonumber\\
& \left. \pm \sum_{k=0}^{j-1/2} \lb \frac{y^{j}}{z} \rb^{j-1/2-k} \rsb  \lb \sum_{r_1,r_s,g_1,} y^{r_1 + \mu_1 + 1} z^{g_1 + \mu_1 + 1} q^{\frac{(g_1 + \mu_1 + 1)(r(r_1 + \mu_1 + 1) - \epsilon r_s)}{p}} \right. \nonumber\\
&  \left.   + \sum_{d_1,w_1,w_s} y^{d_1 + \mu_1 + 1} z^{w_1 + \mu_1 + 1} q^{\frac{(d_1 + \mu_1 + 1)(r(w_1 + \mu_1 + 1) - \epsilon w_s)}{p}} \rb
\end{align}
By Remark 2, the integrations in (23) pick out constant terms. For example, the first term in the (super)character and in the solid torus implies
$$
r_1 = - (\alpha + j+1/2-k + r_1 + \mu_1 + 1)\quad g_1 = - (\beta - (j-1/2-k) + \mu_1 + 1)
$$
Then this leads to one of $\mathcal{L}^{(\alpha_+ ;\, p/r )}_{1}$ 
$$
q^{\gamma} \sum_{k=0}^{j-1/2} \sum_{r_s = r_{s,min}}^{\infty} q^{\frac{(\beta-(j-\frac{1}{2}-k))(r (\alpha +j +\frac{1}{2}-k ) + \epsilon r_s )}{p}}.
$$
We find corresponding conditions from (20).
$$
-r (\alpha + j+1/2-k) = pn+b + \mu_1 + 1 +  \epsilon r_s , \quad -r (\beta-(j-1/2-k)) = pm + c + \mu_1 + 1 
$$
These imply
$$
r (\alpha + j+1/2-k) +b + \mu_1 + 1 +  \epsilon r_s \in p\intg, \quad r (\beta-(j- 1/2 -k)) + c + \mu_1 + 1 \in p\intg.
$$
Applying the same procedure to all the terms in (24), we arrive at the above Laplace transforms.

\subsection{Examples}

We compute examples using the defect surgery formula. 
\newline

\noindent $S^3_{-1}(3_{1}^{r})=\Sigma(2,3,7),\, \chi^{\pm}_{3/2,1}$
\begin{equation*}
\begin{split}
 \hat{Z} & \cong  4 q + 14 q^2 + 22 q^3 + 39 q^4 + 38 q^5 + 70 q^6 + 58 q^7 + 92 q^8 + 90 q^9  + \cdots\\
 \hat{Z} & \cong  -2 q^2 - 2 q^3 - 3 q^4 - 2 q^5 - 6 q^6 - 6 q^7 - 4 q^8 - 6 q^9   + \cdots
\end{split}
\end{equation*}

\noindent $S^3_{-1}(3_{1}^{r})=\Sigma(2,3,7),\, \chi^{\pm}_{5/2,1}$
\begin{equation*}
\begin{split}
 \hat{Z} & \cong  4 q + 14 q^2 + 22 q^3 + 40 q^4 + 38 q^5 + 74 q^6 + 58 q^7 + 98 q^8 + 93 q^9 + \cdots\\
 \hat{Z} & \cong  -2 q^2 - 2 q^3 - 4 q^4 - 2 q^5 - 6 q^6 - 6 q^7 - 6 q^8 - 5 q^9  + \cdots
\end{split}
\end{equation*}

\noindent $S^3_{-1}(3_{1}^{r})=\Sigma(2,3,7),\, \chi^{\pm}_{7/2,1}$
\begin{equation*}
\begin{split}
 \hat{Z} & \cong 4 q + 14 q^2 + 22 q^3 + 40 q^4 + 38 q^5 + 74 q^6 + 58 q^7 + 98 q^8 + 94 q^9  + \cdots\\
 \hat{Z} & \cong  -2 q^2 - 2 q^3 - 4 q^4 - 2 q^5 - 6 q^6 - 6 q^7 - 6 q^8 - 6 q^9   + \cdots
\end{split}
\end{equation*}

\noindent $S^3_{-\frac{1}{2}}(3_{1}^{r})=\Sigma(2,3,13),\, \chi^{\pm}_{3/2,1}$
\begin{equation*}
\begin{split}
 \hat{Z} & \cong   q + 8 q^2 + 12 q^3 + 20 q^4 + 16 q^5 + 36 q^6 + 22 q^7 + 45 q^8 + 42 q^9 + \cdots\\
 \hat{Z} & \cong 2 q - 4 q^2 - 4 q^3 - 4 q^4 - 4 q^6 - 2 q^7 - 5 q^8 - 6 q^9   + \cdots
\end{split}
\end{equation*}

\noindent $S^3_{-\frac{1}{2}}(3_{1}^{r})=\Sigma(2,3,13),\, \chi^{\pm}_{5/2,1}$
\begin{equation*}
\begin{split}
 \hat{Z} & \cong  2 q + 8 q^2 + 12 q^3 + 20 q^4 + 16 q^5 + 36 q^6 + 22 q^7 + 46 q^8 + 42 q^9 + \cdots\\
 \hat{Z} & \cong  2 q - 4 q^2 - 4 q^3 - 4 q^4 - 4 q^6 - 2 q^7 - 6 q^8 - 6 q^9   + \cdots
\end{split}
\end{equation*}


\noindent $S^3_{-\frac{1}{3}}(3_{1}^{r})=\Sigma(2,3,19),\, \chi^{\pm}_{3/2,1}$
\begin{equation*}
\begin{split}
 \hat{Z} & \cong 2 q+6 q^2+10 q^3+16 q^4+12 q^5+26 q^6+16 q^7+30 q^8+28 q^9 + \cdots\\
 \hat{Z} & \cong  2 q-2 q^2-2 q^3-8 q^4-4 q^5-6 q^6-2 q^8-4 q^9  + \cdots
\end{split}
\end{equation*}

\noindent $S^3_{-\frac{1}{3}}(3_{1}^{r})=\Sigma(2,3,19),\, \chi^{\pm}_{5/2,1}$
\begin{equation*}
\begin{split}
 \hat{Z} & \cong  2 q+6 q^2+10 q^3+16 q^4+12 q^5+26 q^6+16 q^7+30 q^8+28 q^9 + \cdots\\
 \hat{Z} & \cong  2 q-2 q^2-2 q^3-8 q^4-4 q^5-6 q^6-2 q^8-4 q^9 + \cdots
\end{split}
\end{equation*}
These results are in agreement with that of (16), where $S^3_{-1/r}(3_1)  \approx  \Sigma(2,3,6r+1)$ was used~\cite{M}.
\begin{Rmk} The symbol $\cong$ denotes equality up to the additive constant ($\in \rational$).
\end{Rmk}

\appendix
\section*{Appendix}
\addcontentsline{toc}{section}{Appendix}

\section{The surgery formula}

We write the Laplace transform for the $\alpha_{-}$ chamber in Theorem 3. We use (19), (21) and the following,
$$
F^{(\alpha_-)}_K (y,z,q) = \sum\limits_{\alpha , \beta , \gamma} c^{\prime}_{\alpha\beta\gamma} y^{\alpha} z^{\beta} q ^{\gamma},\quad \alpha \in \intg_{\leq 0},\, \beta \in \intg_{\geq 0},\, \gamma \in \intg
$$
where $(\alpha , \beta,\gamma) \neq (0,0, \intg^{\ast})$ and $c^{\prime}_{000}\in \intg^{\ast}$ and
$$
\chi^{\pm} (y,z;j,1) \bigg|_{\alpha_-} = \chi^{\pm} (1/y,1/z;j,1) \bigg|_{\alpha_+}.
$$
Applying the same method as in the $\alpha_{+}$ chamber, we get
$$
\mathcal{L}^{(\alpha_- ;\, p/r )} = \sum_{m=1}^{4} \mathcal{L}^{(\alpha_- ;\, p/r )}_{m},
$$

$$
\mathcal{L}^{(\alpha_- ;\, p/r )}_{1} : y^{\alpha}z^{\beta}q^{\gamma} \sum_{k=0}^{j-\frac{1}{2}} \frac{z^{j+\frac{1}{2}-k}}{y^{j-\frac{1}{2}-k}}\mapsto
$$
$$
- q^{\gamma} 
\begin{cases}
\sum\limits_{k=0}^{j-\frac{1}{2}} \sum\limits_{ w^{\prime}_s = w^{\prime}_{s,min}}^{\infty} q^{\frac{(\beta + j+1/2-k)(r (\alpha -( j -1/2-k))- \epsilon w^{\prime}_s )}{p}}, &
\begin{aligned}
\text{if}\quad & r (\alpha -( j -1/2-k)) - \epsilon w^{\prime}_s + b +\mu+1 \in p\intg, \\
               & r( \beta + j+1/2-k ) + c +\mu+1 \in p\intg
\end{aligned} \\
\sum\limits_{k=0}^{j-\frac{1}{2}} \sum\limits_{r^{\prime}_s = r^{\prime}_{s,min} }^{\infty} q^{\frac{(\alpha -(j -1/2-k) )(r ( \beta + j+ 1/2 -k) + \epsilon r^{\prime}_s)}{p}}, &
\begin{aligned}
\text{if}\quad & r( \beta + j+ 1/2 -k) + \epsilon r^{\prime}_s + c +\mu+1 \in p\intg, \\
               & r(\alpha -(j -1/2-k)) + b +\mu+1 \in p\intg
\end{aligned} \\
0, & \text{otherwise}
\end{cases}
$$
$$
\mathcal{L}^{(\alpha_- ;\, p/r )}_{2} : y^{\alpha}z^{\beta}q^{\gamma} \sum_{k=0}^{j-\frac{1}{2}} \frac{z^{j-\frac{1}{2}-k}}{y^{j+\frac{1}{2}-k}}\mapsto
$$
$$
- q^{\gamma} 
\begin{cases}
\sum\limits_{k=0}^{j-\frac{1}{2}} \sum\limits_{w^{\prime}_s = w^{\prime}_{s,min}}^{\infty} q^{\frac{((\beta + j-1/2-k )(r (\alpha -(j+1/2-k)- \epsilon w^{\prime}_s )}{p}}, &
\begin{aligned}
\text{if}\quad & r (\alpha -(j+1/2-k)) - \epsilon w^{\prime}_s + b +\mu+ 1 \in p\intg, \\
               & r (\beta + j-1/2-k )   + c  +\mu+ 1 \in p\intg
\end{aligned} \\
\sum\limits_{k=0}^{j-\frac{1}{2}} \sum\limits_{r^{\prime}_s = r^{\prime}_{s,min} }^{\infty} q^{\frac{(\alpha -( j +1/2-k) )(r (\beta + j- 1/2-k) ) + \epsilon r^{\prime}_s )}{p}}, &
\begin{aligned}
\text{if}\quad & r (\beta + j- 1/2-k)) + \epsilon r^{\prime}_s + c +\mu+1 \in p\intg, \\
               & r (\alpha -( j +1/2-k) ) + b +\mu+1 \in p\intg
\end{aligned} \\
0, & \text{otherwise}
\end{cases}
$$
$$
\mathcal{L}^{(\alpha_- ;\, p/r )}_{3} : \pm y^{\alpha}z^{\beta} q^{\gamma} \sum_{k=0}^{j+\frac{1}{2}} \lb \frac{z}{y}\rb^{j+\frac{1}{2}-k}   \mapsto
$$
$$
\mp  	q^{\gamma} 
\begin{cases}
\sum\limits_{k=0}^{j+\frac{1}{2}} \sum\limits_{w^{\prime}_s = w^{\prime}_{s,min}}^{\infty} q^{\frac{(\beta + j+1/2-k)(r (\alpha -( j +1/2-k)) - \epsilon w^{\prime}_s )}{p}}, &
\begin{aligned}
\text{if}\quad & r (\alpha -( j +1/2-k)) - \epsilon w^{\prime}_s + b +\mu+ 1 \in p\intg, \\
               & r (\beta + j+1/2-k ) + c +\mu+ 1 \in p\intg
\end{aligned} \\
\sum\limits_{k=0}^{j+\frac{1}{2}} \sum\limits_{ r^{\prime}_s = r^{\prime}_{s,min} }^{\infty} q^{\frac{(\alpha -(j + 1/2-k))(r(\beta + j+1/2-k )+ \epsilon r^{\prime}_s)}{p}}, &
\begin{aligned}
\text{if}\quad & r (\beta + j+1/2-k) + \epsilon r^{\prime}_s + c +\mu+1 \in p\intg, \\
               & r (\alpha -(j + 1/2-k) ) + b +\mu+1 \in p\intg
\end{aligned} \\
0, & \text{otherwise}
\end{cases}
$$
$$
\mathcal{L}^{(\alpha_- ;\, p/r )}_{4} : \pm y^{\alpha}z^{\beta} q^{\gamma} \sum_{k=0}^{j-\frac{1}{2}} \lb \frac{z}{y}\rb^{j-\frac{1}{2}-k}   \mapsto
$$
$$
\mp q^{\gamma} 
\begin{cases}
 \sum\limits_{k=0}^{j-\frac{1}{2}} \sum\limits_{w^{\prime}_s = w^{\prime}_{s,min}}^{\infty} q^{\frac{(\beta + j-1/2-k ))(r (\alpha - (j -1/2-k) ) - \epsilon w^{\prime}_s )}{p}}, &
\begin{aligned}
\text{if}\quad & r (\alpha - (j -1/2-k)) - \epsilon w^{\prime}_s + b +\mu+ 1 \in p\intg, \\
               & r (\beta + j-1/2-k) + c +\mu+ 1 \in p\intg
\end{aligned} \\
\sum\limits_{k=0}^{j-\frac{1}{2}} \sum\limits_{r^{\prime}_s = r^{\prime}_{s,min} }^{\infty} q^{\frac{(\alpha - (j -1/2-k) )(r ( \beta + j-1/2-k )+ \epsilon r^{\prime}_s )}{p}}, &
\begin{aligned}
\text{if}\quad & r (\beta + j-1/2-k) + \epsilon r^{\prime}_s + c +\mu+1 \in p\intg, \\
               & r (\alpha - (j -1/2-k) ) + b +\mu+1 \in p\intg
\end{aligned} \\
0, & \text{otherwise}
\end{cases}
$$

\section{Further examples}

We record additional examples. We display only the half of the quantum part of the super $F_K$; the other half and the classical part can be easily deduced. Results of these examples are  in agreement with that of (5).
\newline

\noindent $\underline{T(3,7)}$
\begin{enumerate}[label=(\arabic*)]

    \item The rectangular lattice from $G(T(3,7))$ is given by 
\begin{figure}[h]
    \centering
    \includegraphics[scale=0.4]{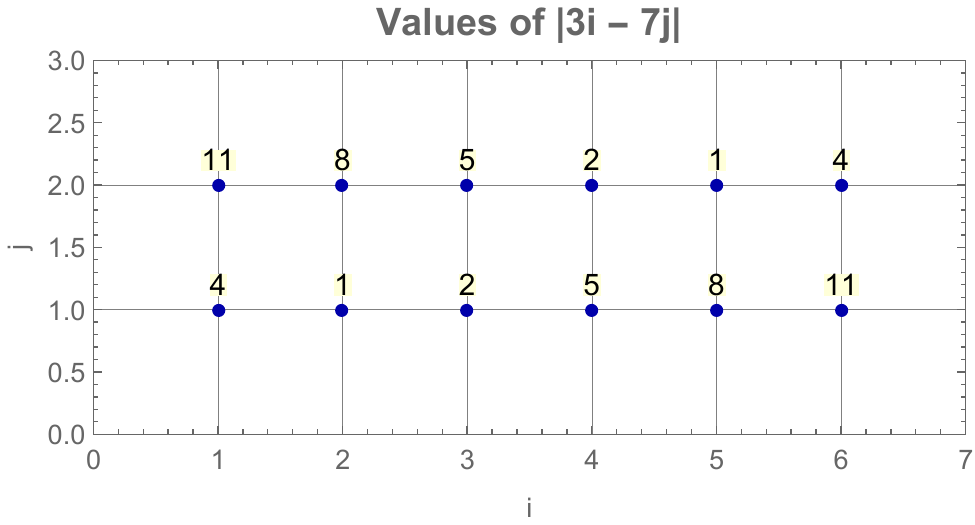}
\end{figure}
 
	\item The vertical symmetry line is $i=3.5$.
	
	\item After folding, we get $\lac (11,4), (8,1), (5,2) \rac$

	\item 
	$
	\epsilon_{m,m+11} =  \begin{cases}
+1, \, m \equiv 3,7  \quad \text{mod} \, 21\\
-1, \,  m \equiv 10,0 \quad \text{mod} \, 21 \\
0,  \, \text{otherwise}
\end{cases}
	$
	$
	\epsilon_{m,m+4} =  \begin{cases}
+1, \, m \equiv 3,14  \quad \text{mod} \, 21\\
-1, \,  m \equiv 17,0 \quad \text{mod} \, 21 \\
0,  \, \text{otherwise}
\end{cases}
	$
	\newline
		$
	\epsilon_{m,m+8} =  \begin{cases}
+1, \, m \equiv 6,7  \quad \text{mod} \, 21\\
-1, \,  m \equiv 13,0 \quad \text{mod} \, 21 \\
0,  \, \text{otherwise}
\end{cases}
	$
		$
	\epsilon_{m,m+1} =  \begin{cases}
+1, \, m \equiv 6,14  \quad \text{mod} \, 21\\
-1, \,  m \equiv 20,0 \quad \text{mod} \, 21 \\
0,  \, \text{otherwise}
\end{cases}
	$
	\newline
		$
	\epsilon_{m,m+5} =  \begin{cases}
+1, \, m \equiv 7,9  \quad \text{mod} \, 21\\
-1, \,  m \equiv 16,0 \quad \text{mod} \, 21 \\
0,  \, \text{otherwise}
\end{cases}
	$
		$
	\epsilon_{m,m+2} =  \begin{cases}
+1, \, m \equiv 7,12  \quad \text{mod} \, 21\\
-1, \,  m \equiv 19, 0 \quad \text{mod} \, 21 \\
0,  \, \text{otherwise}
\end{cases}
	$
\end{enumerate}
\begin{align*}
F^{(Q),+}_{T(3,7)} & = q \left(\frac{y^3}{z^7}+\frac{y^7}{z^3}\right)+q^2 \left(\frac{y^3}{z^{14}}+\frac{y^6}{z^7}+\frac{y^7}{z^6}+\frac{y^{14}}{z^3}\right) +q^3 \left(\frac{y^7}{z^9}+\frac{y^9}{z^7}\right)\\
& +q^4 \left(\frac{y^6}{z^{14}}+\frac{y^7}{z^{12}}+\frac{y^{12}}{z^7}+\frac{y^{14}}{z^6}\right) +q^5 \left(\frac{y^7}{z^{15}}+\frac{y^{15}}{z^7}\right)+q^6 \left(\frac{y^7}{z^{18}}+\frac{y^9}{z^{14}}+\frac{y^{14}}{z^9}+\frac{y^{18}}{z^7}\right)\\
& +q^8 \left(\frac{y^{12}}{z^{14}}+\frac{y^{14}}{z^{12}}\right) +q^{10} \left(-\frac{y^{10}}{z^{21}}+\frac{y^{14}}{z^{15}}+\frac{y^{15}}{z^{14}}-\frac{y^{21}}{z^{10}}\right)+q^{12}\left(\frac{y^{14}}{z^{18}}+\frac{y^{18}}{z^{14}}\right)\\
& +q^{13}\left(-\frac{y^{13}}{z^{21}}-\frac{y^{21}}{z^{13}}\right)+ \cdots
\end{align*}
\newline

\noindent $\underline{T(3,8)}$
\begin{enumerate}[label=(\arabic*)]

    \item The rectangular lattice from $G(T(3,8))$ is given by 
\begin{figure}[h]
    \centering
    \includegraphics[scale=0.4]{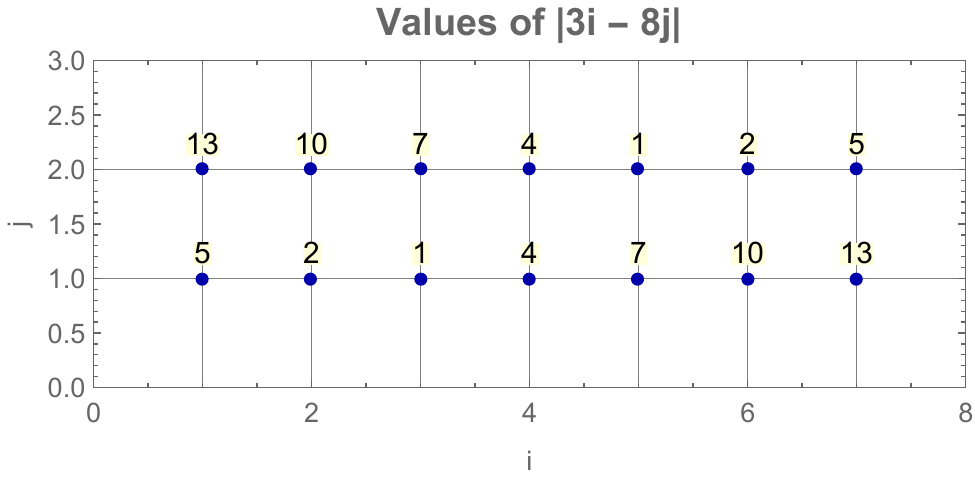}
\end{figure}
 
	\item The vertical symmetry line is $i=4$.
	
	\item After folding, we get $\lac (13,5), (10,2), (7,1) \rac$
	
	\item From the line, we have $\lac 4 \rac$ and
\newline
		$$
	\epsilon_{m,m+4} =  \begin{cases}
+1, \, m \equiv 8,12  \quad \text{mod} \, 24\\
-1, \,  m \equiv 20,0 \quad \text{mod} \, 24 \\
0,  \, \text{otherwise}
\end{cases}
	$$
	
	\item 
	
	$
	\epsilon_{m,m+13} =  \begin{cases}
+1, \, m \equiv 3,8  \quad \text{mod} \, 24\\
-1, \,  m \equiv 11,0 \quad \text{mod} \, 24 \\
0,  \, \text{otherwise}
\end{cases}
	$
	$
	\epsilon_{m,m+5} =  \begin{cases}
+1, \, m \equiv 3,16  \quad \text{mod} \, 24\\
-1, \,  m \equiv 19,0 \quad \text{mod} \, 24 \\
0,  \, \text{otherwise}
\end{cases}
	$
	\newline
		$
	\epsilon_{m,m+10} =  \begin{cases}
+1, \, m \equiv 6,8  \quad \text{mod} \, 24\\
-1, \,  m \equiv 14,0 \quad \text{mod} \, 24 \\
0,  \, \text{otherwise}
\end{cases}
	$
		$
	\epsilon_{m,m+2} =  \begin{cases}
+1, \, m \equiv 6,16  \quad \text{mod} \, 24\\
-1, \,  m \equiv 22,0 \quad \text{mod} \, 24 \\
0,  \, \text{otherwise}
\end{cases}
	$
	\newline
		$
	\epsilon_{m,m+7} =  \begin{cases}
+1, \, m \equiv 8,9  \quad \text{mod} \, 24\\
-1, \,  m \equiv 17,0 \quad \text{mod} \, 24 \\
0,  \, \text{otherwise}
\end{cases}
	$
		$
	\epsilon_{m,m+1} =  \begin{cases}
+1, \, m \equiv 8,15  \quad \text{mod} \, 24\\
-1, \,  m \equiv 23, 0 \quad \text{mod} \, 24 \\
0,  \, \text{otherwise}
\end{cases}
	$
\end{enumerate}
\begin{align*}
F^{(Q),+}_{T(3,8)} & = q \left(\frac{y^3}{z^8}+\frac{y^8}{z^3}\right)+q^2\left(\frac{y^3}{z^{16}}+\frac{y^6}{z^8}+\frac{y^8}{z^6}+\frac{y^{16}}{z^3}\right)+q^3
   \left(\frac{y^8}{z^9}+\frac{y^9}{z^8}\right)\\
	& +q^4\left(\frac{y^6}{z^{16}}+\frac{y^8}{z^{12}}+\frac{y^{12}}{z^8}+\frac{y^{16}}{z^6}\right)+q^5 \left(\frac{y^8}{z^{15}}+\frac{y^{15}}{z^8}\right)+q^6
   \left(\frac{y^8}{z^{18}}+\frac{y^9}{z^{16}}+\frac{y^{16}}{z^9}+\frac{y^{18}}{z^8}\right)\\
	& +q^7  \left(\frac{y^8}{z^{21}}+\frac{y^{21}}{z^8}\right)+q^8 \left(\frac{y^{12}}{z^{16}}+\frac{y^{16}}{z^{12}}\right)+q^{10}\left(\frac{y^{15}}{z^{16}}+\frac{y^{16}}{z^{15}}\right)+q^{11}\left(-\frac{y^{11}}{z^{24}}-\frac{y^{24}}{z^{11}}\right)\\
	& +q^{12} \left(\frac{y^{16}}{z^{18}}+\frac{y^{18}}{z^{16}}\right)+q^{14} \left(-\frac{y^{14}}{z^{24}}+\frac{y^{16}}{z^{21}}+\frac{y^{21}}{z^{16}}-\frac{y^{24}}{z^{14}}\right)+q^{17} \left(-\frac{y^{17}}{z^{24}}-\frac{y^{24}}{z^{17}}\right))+ \cdots\\
\end{align*}
\newline

\noindent $\underline{T(4,9)}$
\begin{enumerate}[label=(\arabic*)]

    \item The rectangular lattice from $G(T(4,9))$ is given by 
\begin{figure}[h]
    \centering
    \includegraphics[scale=0.4]{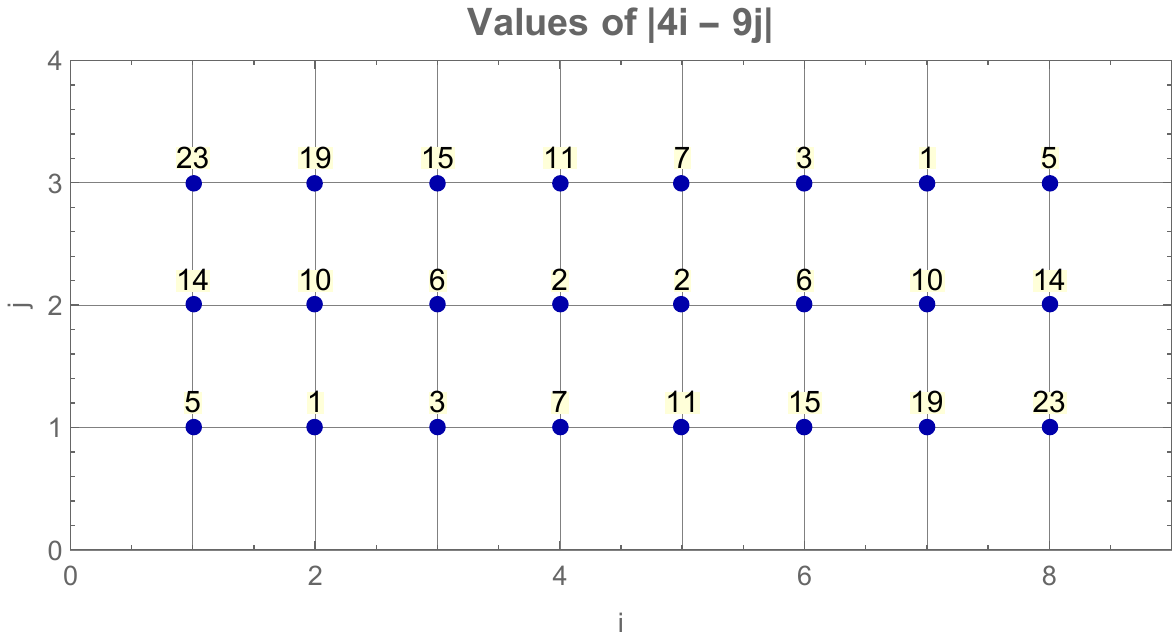}
\end{figure}
 
	\item The horizontal symmetry line is $j=2$.
	
	\item After folding, we get $\lac (23,5), (19,1), (15,3), (11,7) \rac$
	
	\item From the line, we have $\lac 2,6,10,14 \rac$ and
\newline
		$
	\epsilon_{m,m+2} =  \begin{cases}
+1, \, m \equiv 16,18  \quad \text{mod} \, 36\\
-1, \,  m \equiv 34,0 \quad \text{mod} \, 36 \\
0,  \, \text{otherwise}
\end{cases}
	$
			$
	\epsilon_{m,m+6} =  \begin{cases}
+1, \, m \equiv 12,18  \quad \text{mod} \, 36\\
-1, \,  m \equiv 30,0 \quad \text{mod} \, 36 \\
0,  \, \text{otherwise}
\end{cases}
	$
	\newline
			$
	\epsilon_{m,m+10} =  \begin{cases}
+1, \, m \equiv 8,18  \quad \text{mod} \, 36\\
-1, \,  m \equiv 26,0 \quad \text{mod} \, 36 \\
0,  \, \text{otherwise}
\end{cases}
	$
	$
	\epsilon_{m,m+14} =  \begin{cases}
+1, \, m \equiv 4,18  \quad \text{mod} \, 36\\
-1, \,  m \equiv 22,0 \quad \text{mod} \, 36 \\
0,  \, \text{otherwise}
\end{cases}
	$
	
	\item 
	
	$
	\epsilon_{m,m+23} =  \begin{cases}
+1, \, m \equiv 4,9  \quad \text{mod} \, 36\\
-1, \,  m \equiv 13,0 \quad \text{mod} \, 36 \\
0,  \, \text{otherwise}
\end{cases}
	$
	$
	\epsilon_{m,m+5} =  \begin{cases}
+1, \, m \equiv 4,27  \quad \text{mod} \, 36\\
-1, \,  m \equiv 31,0 \quad \text{mod} \, 36 \\
0,  \, \text{otherwise}
\end{cases}
	$
	\newline
		$
	\epsilon_{m,m+19} =  \begin{cases}
+1, \, m \equiv 6,8  \quad \text{mod} \, 36\\
-1, \,  m \equiv 14,0 \quad \text{mod} \, 36 \\
0,  \, \text{otherwise}
\end{cases}
	$
		$
	\epsilon_{m,m+1} =  \begin{cases}
+1, \, m \equiv 8,27 \quad \text{mod} \, 36\\
-1, \,  m \equiv 35,0 \quad \text{mod} \, 36 \\
0,  \, \text{otherwise}
\end{cases}
	$
	\newline
		$
	\epsilon_{m,m+15} =  \begin{cases}
+1, \, m \equiv 9,12  \quad \text{mod} \, 36\\
-1, \,  m \equiv 21,0 \quad \text{mod} \, 36 \\
0,  \, \text{otherwise}
\end{cases}
	$
		$
	\epsilon_{m,m+3} =  \begin{cases}
+1, \, m \equiv 9,24  \quad \text{mod} \, 36\\
-1, \,  m \equiv 33, 0 \quad \text{mod} \, 36 \\
0,  \, \text{otherwise}
\end{cases}
	$
		\newline
		$
	\epsilon_{m,m+11} =  \begin{cases}
+1, \, m \equiv 9,16  \quad \text{mod} \, 24\\
-1, \,  m \equiv 25,0 \quad \text{mod} \, 24 \\
0,  \, \text{otherwise}
\end{cases}
	$
		$
	\epsilon_{m,m+7} =  \begin{cases}
+1, \, m \equiv 9,20  \quad \text{mod} \, 24\\
-1, \,  m \equiv 29, 0 \quad \text{mod} \, 24 \\
0,  \, \text{otherwise}
\end{cases}
	$
\end{enumerate}

\begin{align*}
F^{(Q),+}_{T(4,9)} & = q \left(\frac{y^4}{z^9}+\frac{y^9}{z^4}\right)+q^2\left(\frac{y^4}{z^{18}}+\frac{y^8}{z^9}+\frac{y^9}{z^8}+\frac{y^{18}}{z^4}\right)+q^3
   \left(\frac{y^4}{z^{27}}+\frac{y^9}{z^{12}}+\frac{y^{12}}{z^9}+\frac{y^{27}}{z^4}\right)\\
	& +q^4 \left(\frac{y^8}{z^{18}}+\frac{y^9}{z^{16}}+\frac{y^{16}}{z^9}+\frac{y^{18}}{z^8}\right)+q^5 \left(\frac{y^9}{z^{20}}+\frac{y^{20}}{z^9}\right)\\
	& +q^6 \left(\frac{y^8}{z^{27}}+\frac{y^9}{z^{24}}+\frac{y^{12}}{z^{18}}+\frac{y^{18}}{z^{12}}+\frac{y^{24}}{z^9}+\frac{y^{27}}{z^8}\right)+q^7 \left(\frac{y^9}{z^{28}}+\frac{y^{28}}{z^9}\right)\\
	& +q^8\left(\frac{y^9}{z^{32}}+\frac{y^{16}}{z^{18}}+\frac{y^{18}}{z^{16}}+\frac{y^{32}}{z^9}\right)+q^9 \left(\frac{y^{12}}{z^{27}}+\frac{y^{27}}{z^{12}}\right)+q^{10} \left(\frac{y^{18}}{z^{20}}+\frac{y^{20}}{z^{18}}\right)\\
	& +q^{12}\left(\frac{y^{16}}{z^{27}}+\frac{y^{18}}{z^{24}}+\frac{y^{24}}{z^{18}}+\frac{y^{27}}{z^{16}}\right)+q^{13}\left(-\frac{y^{13}}{z^{36}}-\frac{y^{36}}{z^{13}}\right)+ \cdots
\end{align*}
\newline

\noindent $\underline{T(4,11)}$
\begin{enumerate}[label=(\arabic*)]

    \item The rectangular lattice from $G(T(4,11))$ is given by 
\begin{figure}[h]
    \centering
    \includegraphics[scale=0.4]{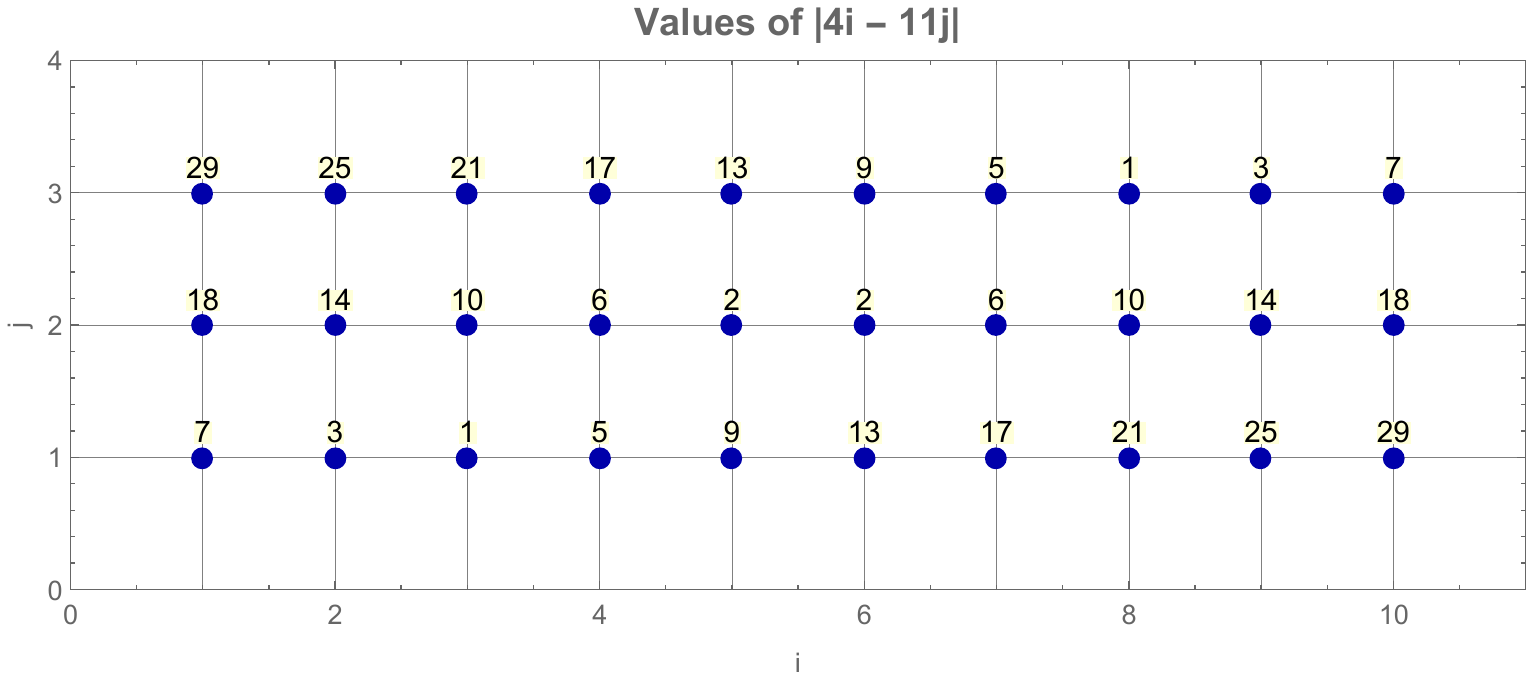}
\end{figure}
 
	\item The horizontal symmetry line is $j=2$.
	
	\item After folding, we get $\lac (29,7), (25,3), (21,1), (17,5), (13,9) \rac$
	
	\item From the line, we have $\lac 2,6,10,14,18 \rac$ and
\newline
		$
	\epsilon_{m,m+2} =  \begin{cases}
+1, \, m \equiv 20,22  \quad \text{mod} \, 44\\
-1, \,  m \equiv 42,0 \quad \text{mod} \, 44 \\
0,  \, \text{otherwise}
\end{cases}
	$
			$
	\epsilon_{m,m+6} =  \begin{cases}
+1, \, m \equiv 16,22  \quad \text{mod} \, 44\\
-1, \,  m \equiv 38,0 \quad \text{mod} \, 44 \\
0,  \, \text{otherwise}
\end{cases}
	$
	\newline
			$
	\epsilon_{m,m+10} =  \begin{cases}
+1, \, m \equiv 12,22  \quad \text{mod} \, 44\\
-1, \,  m \equiv 34,0 \quad \text{mod} \, 44 \\
0,  \, \text{otherwise}
\end{cases}
	$
	$
	\epsilon_{m,m+14} =  \begin{cases}
+1, \, m \equiv 8,22  \quad \text{mod} \, 44\\
-1, \,  m \equiv 30,0 \quad \text{mod} \, 44 \\
0,  \, \text{otherwise}
\end{cases}
	$
	\newline	
		$
	\epsilon_{m,m+18} =  \begin{cases}
+1, \, m \equiv 4,22  \quad \text{mod} \, 44\\
-1, \,  m \equiv 26,0 \quad \text{mod} \, 44 \\
0,  \, \text{otherwise}
\end{cases}
	$

\end{enumerate}
After the final step, we get
\begin{align*}
F^{(Q),+}_{T(4,11)} & =q \left(\frac{y^4}{z^{11}}+\frac{y^{11}}{z^4}\right)+q^2\left(\frac{y^4}{z^{22}}+\frac{y^8}{z^{11}}+\frac{y^{11}}{z^8}+\frac{y^{22}}{z^4}\right)\\
& +q^3  \left(\frac{y^4}{z^{33}}+\frac{y^{11}}{z^{12}}+\frac{y^{12}}{z^{11}}+\frac{y^{33}}{z^4}\right)+q^4 \left(\frac{y^8}{z^{22}}+\frac{y^{11}}{z^{16}}+\frac{y^{16}}{z^{11}}+\frac{y^{22}}{z^8}\right)+q^5\left(\frac{y^{11}}{z^{20}}+\frac{y^{20}}{z^{11}}\right)\\
& +q^6 \left(\frac{y^8}{z^{33}}+\frac{y^{11}}{z^{24}}+\frac{y^{12}}{z^{22}}+\frac{y^{22}}{z^{12}}+\frac{y^{24}}{z^{11}}+\frac{y^{33}}{z^8}\right)+q^7 \left(\frac{y^{11}}{z^{28}}+\frac{y^{28}}{z^{11}}\right)\\
& +q^8 \left(\frac{y^{11}}{z^{32}}+\frac{y^{16}}{z^{22}}+\frac{y^{22}}{z^{16}}+\frac{y^{32}}{z^{11}}\right) +q^9\left(\frac{y^{11}}{z^{36}}+\frac{y^{12}}{z^{33}}+\frac{y^{33}}{z^{12}}+\frac{y^{36}}{z^{11}}\right)\\
& +q^{10}\left(\frac{y^{11}}{z^{40}}+\frac{y^{20}}{z^{22}}+\frac{y^{22}}{z^{20}}+\frac{y^{40}}{z^{11}}\right) +q^{12}\left(\frac{y^{16}}{z^{33}}+\frac{y^{22}}{z^{24}}+\frac{y^{24}}{z^{22}}+\frac{y^{33}}{z^{16}}\right) +q^{14}\left(\frac{y^{22}}{z^{28}}+\frac{y^{28}}{z^{22}}\right)+ \cdots
\end{align*}
\newline

\noindent $\underline{T(5,6)}$  
\begin{enumerate}[label=(\arabic*)]

    \item The rectangular lattice from $G(T(5,6))$ is given by 
\begin{figure}[h]
    \centering
    \includegraphics[scale=0.4]{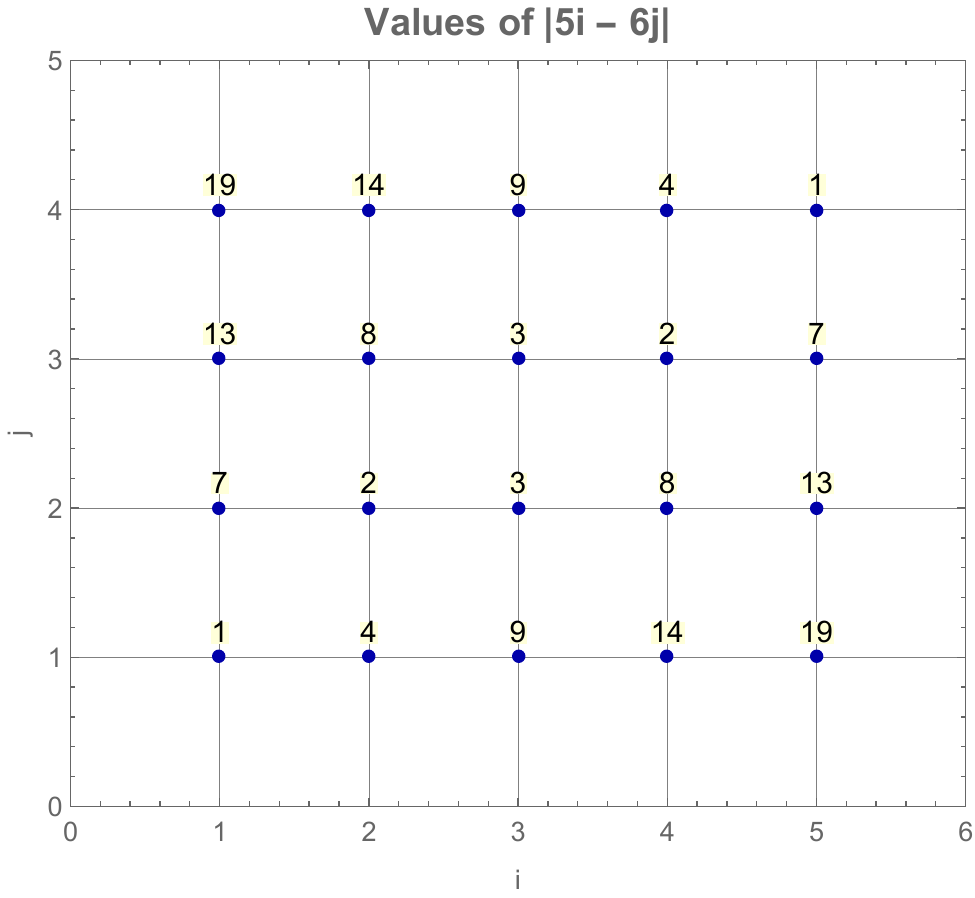}
\end{figure}
 
	\item The vertical symmetry line is $i=3$.
	
	\item After folding, we get $\lac (19,1), (14,4), (13,7), (8,2) \rac$
	
	\item From the line, we have $\lac 3,9 \rac$ and
\newline
		$
	\epsilon_{m,m+3} =  \begin{cases}
+1, \, m \equiv 12,15  \quad \text{mod} \, 30\\
-1, \,  m \equiv 27,0 \quad \text{mod} \, 30 \\
0,  \, \text{otherwise}
\end{cases}
	$
		$
	\epsilon_{m,m+9} =  \begin{cases}
+1, \, m \equiv 6,15  \quad \text{mod} \, 30\\
-1, \,  m \equiv 21,0 \quad \text{mod} \, 30 \\
0,  \, \text{otherwise}
\end{cases}
	$

	\item 
	$
	\epsilon_{m,m+19} =  \begin{cases}
+1, \, m \equiv 5,6  \quad \text{mod} \, 30\\
-1, \,  m \equiv 11,0 \quad \text{mod} \, 30 \\
0,  \, \text{otherwise}
\end{cases}
	$
	$
	\epsilon_{m,m+1} =  \begin{cases}
+1, \, m \equiv 5,24  \quad \text{mod} \, 30\\
-1, \,  m \equiv 29,0 \quad \text{mod} \, 30 \\
0,  \, \text{otherwise}
\end{cases}
	$
\newline
		$
	\epsilon_{m,m+14} =  \begin{cases}
+1, \, m \equiv 6,10  \quad \text{mod} \, 30\\
-1, \,  m \equiv 16,0 \quad \text{mod} \, 30 \\
0,  \, \text{otherwise}
\end{cases}
	$
		$
	\epsilon_{m,m+4} =  \begin{cases}
+1, \, m \equiv 6,20  \quad \text{mod} \, 30\\
-1, \,  m \equiv 26,0 \quad \text{mod} \, 30 \\
0,  \, \text{otherwise}
\end{cases}
	$
\newline
		$
	\epsilon_{m,m+13} =  \begin{cases}
+1, \, m \equiv 5,12  \quad \text{mod} \, 30\\
-1, \,  m \equiv 17,0 \quad \text{mod} \, 30 \\
0,  \, \text{otherwise}
\end{cases}
	$
		$
	\epsilon_{m,m+7} =  \begin{cases}
+1, \, m \equiv 5,18  \quad \text{mod} \, 30\\
-1, \,  m \equiv 23, 0 \quad \text{mod} \, 30 \\
0,  \, \text{otherwise}
\end{cases}
	$
\newline
			$
	\epsilon_{m,m+8} =  \begin{cases}
+1, \, m \equiv 10,12  \quad \text{mod} \, 30\\
-1, \,  m \equiv 22,0 \quad \text{mod} \, 30 \\
0,  \, \text{otherwise}
\end{cases}
	$
		$
	\epsilon_{m,m+2} =  \begin{cases}
+1, \, m \equiv 10,18  \quad \text{mod} \, 30\\
-1, \,  m \equiv 28,0 \quad \text{mod} \, 30 \\
0,  \, \text{otherwise}
\end{cases}
	$
\end{enumerate}
\begin{align*}
F^{(Q),+}_{T(5,6)} & = q \left(\frac{y^5}{z^6}+\frac{y^6}{z^5}\right)+q^2\left(\frac{y^5}{z^{12}}+\frac{y^6}{z^{10}}+\frac{y^{10}}{z^6}+\frac{y^{12}}{z^5}\right)+q^3
   \left(\frac{y^5}{z^{18}}+\frac{y^6}{z^{15}}+\frac{y^{15}}{z^6}+\frac{y^{18}}{z^5}\right)\\
	& +q^4 \left(\frac{y^5}{z^{24}}+\frac{y^6}{z^{20}}+\frac{y^{10}}{z^{12}}+\frac{y^{12}}{z^{10}}+\frac{y^{20}}{z^6}+\frac{y^{24}}{z^5}\right)+q^5 \left(\frac{y^6}{z^{25}}+\frac{y^{25}}{z^6}\right) + \cdots\\
\end{align*}
\newline

\noindent $\underline{T(5,7)}$
\begin{enumerate}[label=(\arabic*)]

    \item The rectangular lattice from $G(T(5,7))$ is given by 
\begin{figure}[h]
    \centering
    \includegraphics[scale=0.4]{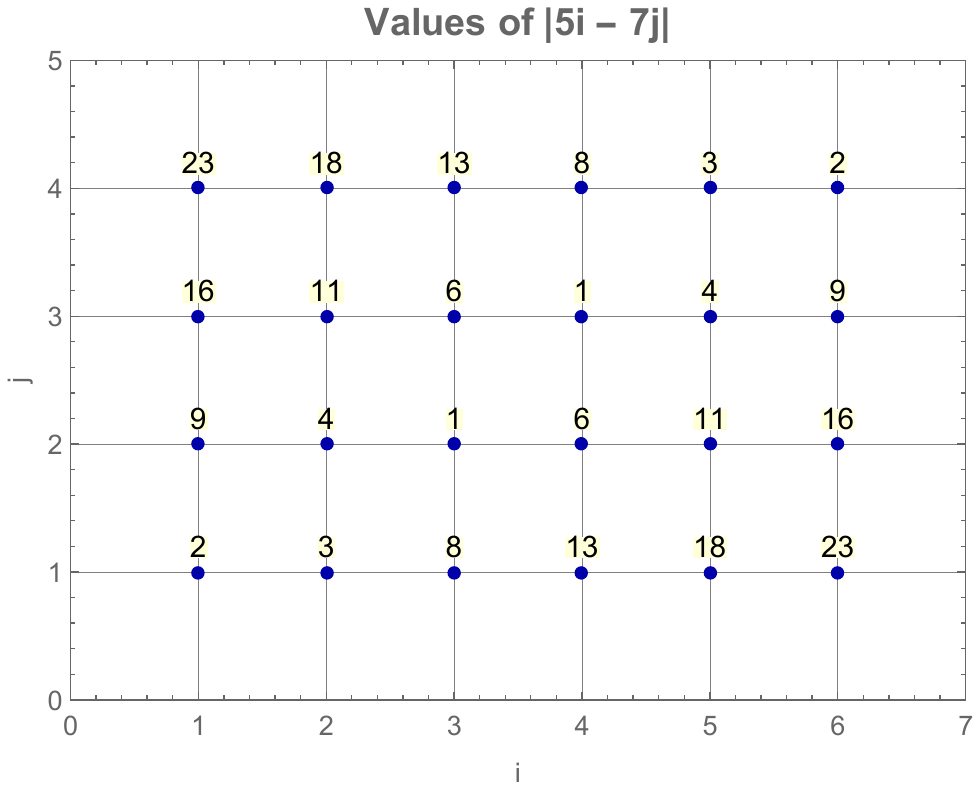}
\end{figure}
 
	\item The vertical symmetry line is $i=3.5$.
	
	\item After folding, we get $\lac (23,2), (18,3), (13,8), (16,9), (11,4),(6,1) \rac$

\end{enumerate}
After the final step, we get
\begin{align*}
F^{(Q),+}_{T(5,7)} & = q \left(\frac{y^5}{z^7}+\frac{y^7}{z^5}\right)+q^2\left(\frac{y^5}{z^{14}}+\frac{y^7}{z^{10}}+\frac{y^{10}}{z^7}+\frac{y^{14}}{z^5}\right)+q^3
   \left(\frac{y^7}{z^{15}}+\frac{y^{15}}{z^7}\right)\\
	& +q^4\left(\frac{y^5}{z^{28}}+\frac{y^7}{z^{20}}+\frac{y^{10}}{z^{14}}+\frac{y^{14}}{z^{10}}+\frac{y^{20}}{z^7}+\frac{y^{28}}{z^5}\right)+q^5 \left(\frac{y^7}{z^{25}}+\frac{y^{25}}{z^7}\right)\\
	 & +q^6 \left(\frac{y^7}{z^{30}}+\frac{y^{14}}{z^{15}}+\frac{y^{15}}{z^{14}}+\frac{y^{30}}{z^7}\right)+q^8\left(\frac{y^{10}}{z^{28}}+\frac{y^{14}}{z^{20}}+\frac{y^{20}}{z^{14}}+\frac{y^{28}}{z^{10}}\right)\\
	& +q^9 \left(\frac{y^{15}}{z^{21}}+\frac{y^{21}}{z^{15}}\right)+q^{12} \left(-\frac{y^{12}}{z^{35}}+\frac{y^{15}}{z^{28}}+\frac{y^{20}}{z^{21}}+\frac{y^{21}}{z^{20}}+\frac{y^{28}}{z^{15}}-\frac{y^{35}}{z^{12}}\right)+ \cdots
	\end{align*}
\newline

\noindent $\underline{T(5,8)}$
\begin{enumerate}[label=(\arabic*)]

    \item The rectangular lattice from $G(T(5,8))$ is given by 
\begin{figure}[h]
    \centering
    \includegraphics[scale=0.4]{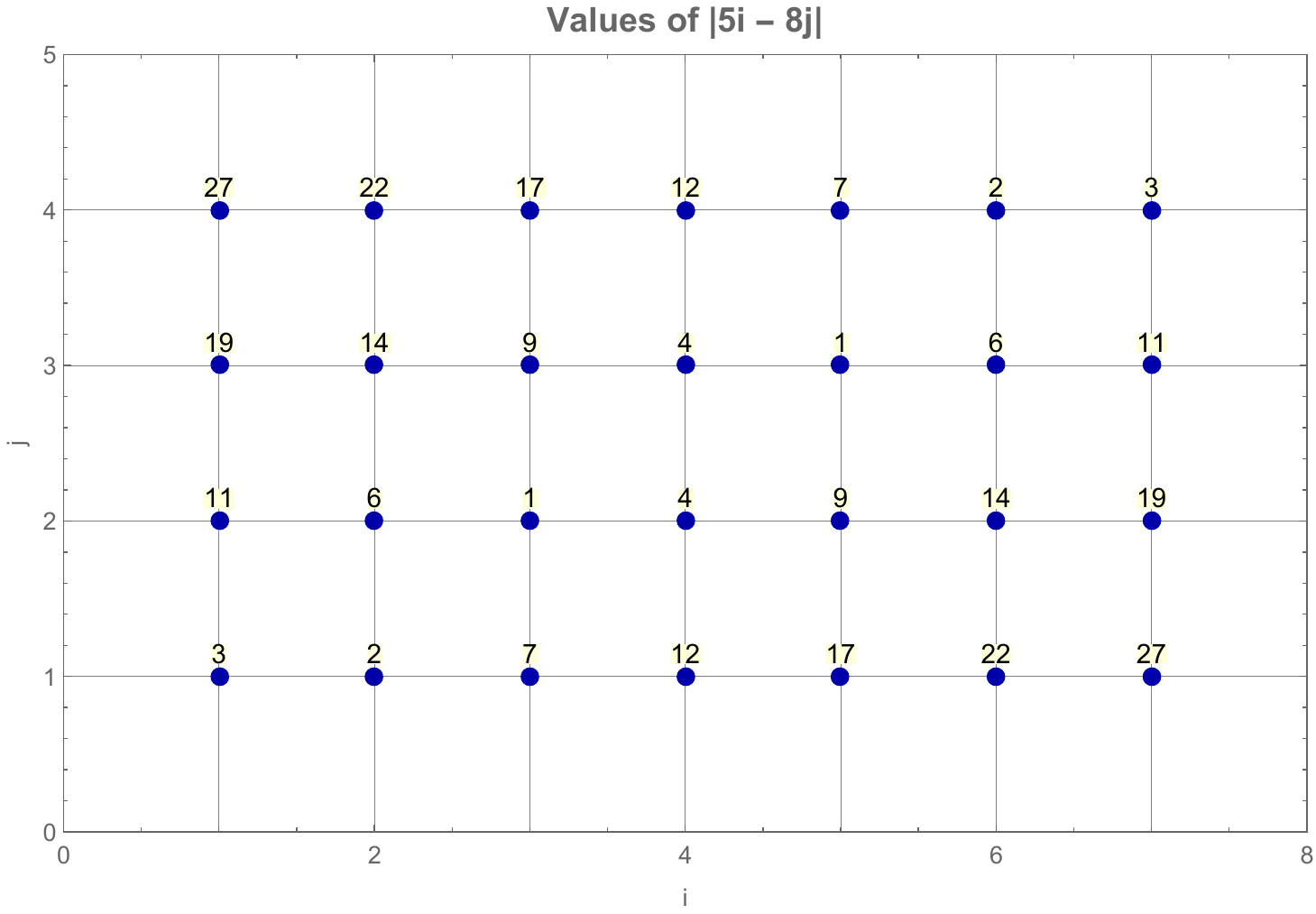}
\end{figure}
 
	\item The vertical symmetry line is $i=4$.
	
	\item After folding, we get $\lac (27,3), (22,2), (17,7), (19,11), (14,6),(9,1) \rac$
	
	\item From the line, we have $\lac 4,12 \rac$ and
\newline
		$
	\epsilon_{m,m+4} =  \begin{cases}
+1, \, m \equiv 16,20  \quad \text{mod} \, 40\\
-1, \,  m \equiv 36,0 \quad \text{mod} \, 40\\
0,  \, \text{otherwise}
\end{cases}
	$
		$
	\epsilon_{m,m+12} =  \begin{cases}
+1, \, m \equiv 8,20  \quad \text{mod} \, 40\\
-1, \,  m \equiv 28,0 \quad \text{mod} \, 40 \\
0,  \, \text{otherwise}
\end{cases}
	$

\end{enumerate}
After the final step, we get
\begin{align*}
F^{(Q),+}_{T(5,8)} & = q \left(\frac{y^5}{z^8}+\frac{z^8}{y^5}\right)+q^2 \left(\frac{y^5}{z^{16}}+\frac{y^8}{z^{10}}+\frac{z^{10}}{y^8}+\frac{z^{16}}{y^5}\right)+q^3  \left(\frac{y^5}{z^{24}}+\frac{y^8}{z^{15}}+\frac{z^{15}}{y^8}+\frac{z^{24}}{y^5}\right)\\
& +q^4 \left(\frac{y^5}{z^{32}}+\frac{y^8}{z^{20}}+\frac{y^{10}}{z^{16}}+\frac{z^{16}}{y^{10}}+\frac{z^{20}}{y^8}+\frac{z^{32}}{y^5}\right) +q^5 \left(\frac{y^8}{z^{25}}+\frac{z^{25}}{y^8}\right)\\
& +q^6 \left(\frac{y^8}{z^{30}}+\frac{y^{10}}{z^{24}}+\frac{y^{15}}{z^{16}}+\frac{z^{16}}{y^{15}}+\frac{z^{24}}{y^{10}}+\frac{z^{30}}{y^8}\right)+q^7 \left(\frac{y^8}{z^{35}}+\frac{z^{35}}{y^8}\right)\\
& +q^8\left(\frac{y^{10}}{z^{32}}+\frac{y^{16}}{z^{20}}+\frac{z^{20}}{y^{16}}+\frac{z^{32}}{y^{10}}\right)+q^9 \left(\frac{y^{15}}{z^{24}}+\frac{z^{24}}{y^{15}}\right)+q^{10}\left(\frac{y^{16}}{z^{25}}+\frac{z^{25}}{y^{16}}\right)\\
& +q^{12}\left(\frac{y^{15}}{z^{32}}+\frac{y^{16}}{z^{30}}+\frac{y^{20}}{z^{24}}+\frac{z^{24}}{y^{20}}+\frac{z^{30}}{y^{16}}+	\frac{z^{32}}{y^{15}}\right)+q^{13} \left(-\frac{y^{13}}{z^{40}}-\frac{z^{40}}{y^{13}}\right)+ \cdots
\end{align*}
\newline

\noindent $\underline{T(5,9)}$
\begin{enumerate}[label=(\arabic*)]

    \item The rectangular lattice from $G(T(5,9))$ is given by 
\begin{figure}[h]
    \centering
    \includegraphics[scale=0.4]{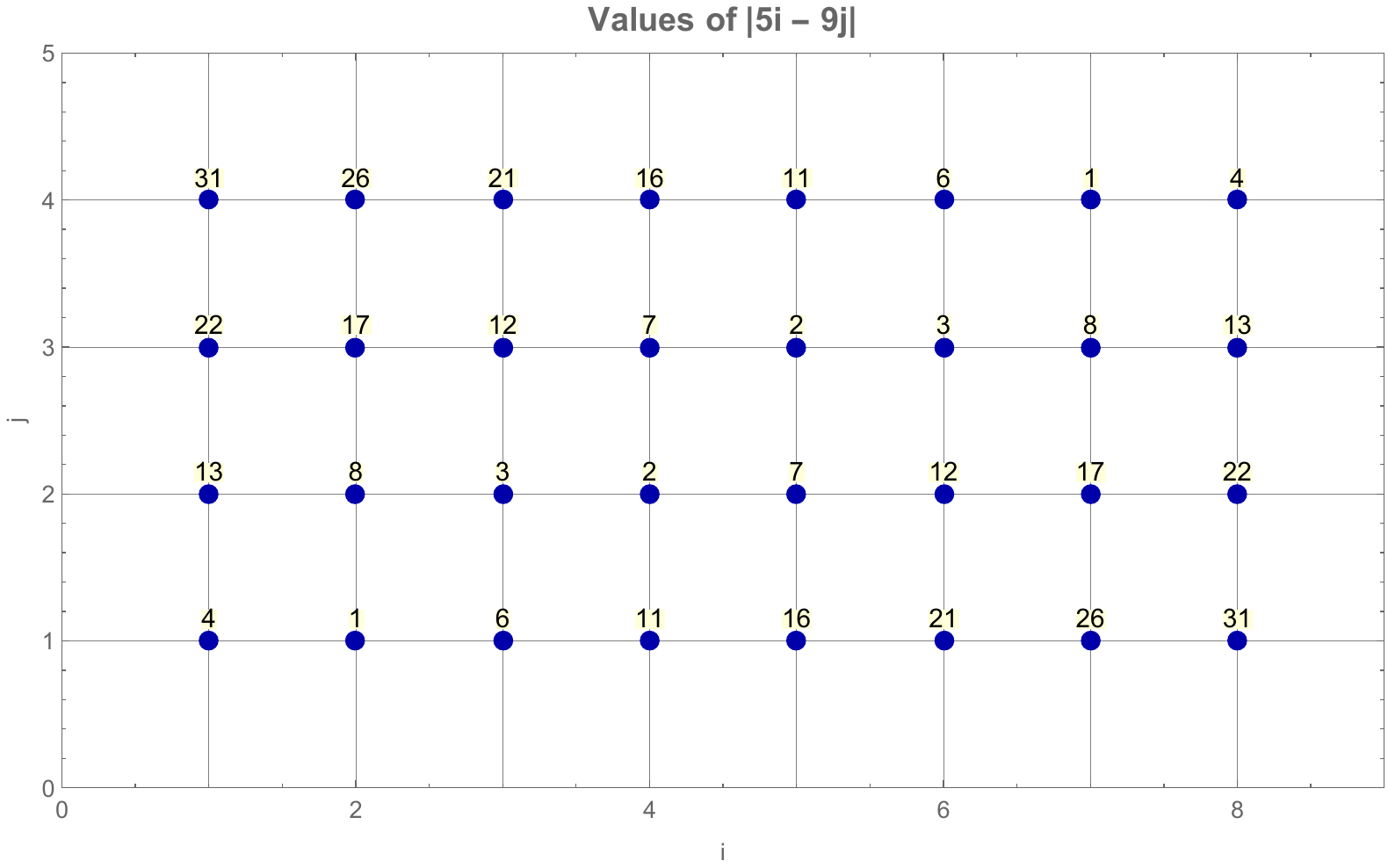}
\end{figure}
 
	\item The vertical symmetry line is $i=4.5$.
	
	\item After folding, we get $\lac (31,4), (26,1), (21,6), (16,11), (22,13),(17,8),(12,3),(7,2) \rac$
\end{enumerate}
After the final step, we get
\begin{align*}
F^{(Q),+}_{T(5,9)} & = q \left(\frac{y^5}{z^9}+\frac{y^9}{z^5}\right)+q^2  \left(\frac{y^5}{z^{18}}+\frac{y^9}{z^{10}}+\frac{y^{10}}{z^9}+\frac{y^{18}}{z^5}\right)+q^3
   \left(\frac{y^5}{z^{27}}+\frac{y^9}{z^{15}}+\frac{y^{15}}{z^9}+\frac{y^{27}}{z^5}\right)\\
	& +q^4 \left(\frac{y^5}{z^{36}}+\frac{y^9}{z^{20}}+\frac{y^{10}}{z^{18}}+\frac{y^{18}}{z^{10}}+\frac{y^{20}}{z^9}+\frac{y^{36}}{z^5}\right)+q^5 \left(\frac{y^9}{z^{25}}+\frac{y^{25}}{z^9}\right)\\
	& +q^6 \left(\frac{y^9}{z^{30}}+\frac{y^{10}}{z^{27}}+\frac{y^{15}}{z^{18}}+\frac{y^{18}}{z^{15}}+\frac{y^{27}}{z^{10}}+\frac{y^{30}}{z^9}\right)+q^7 \left(\frac{y^9}{z^{35}}+\frac{y^{35}}{z^9}\right)\\
	& +q^8 \left(\frac{y^9}{z^{40}}+\frac{y^{10}}{z^{36}}+\frac{y^{18}}{z^{20}}+\frac{y^{20}}{z^{18}}+\frac{y^{36}}{z^{10}}+\frac{y^{40}}{z^9}\right)+q^9 \left(\frac{y^{15}}{z^{27}}+\frac{y^{27}}{z^{15}}\right)\\
	& +q^{10} \left(\frac{y^{18}}{z^{25}}+\frac{y^{25}}{z^{18}}\right)+q^{12}\left(\frac{y^{15}}{z^{36}}+\frac{y^{18}}{z^{30}}+\frac{y^{20}}{z^{27}}+\frac{y^{27}}{z^{20}}+\frac{y^{30}}{z^{18}}+\frac{y^{36}}{z^{15}}\right)\\
	& +q^{14}\left(-\frac{y^{14}}{z^{45}}+\frac{y^{18}}{z^{35}}+\frac{y^{35}}{z^{18}}-\frac{y^{45}}{z^{14}}\right) + \cdots
\end{align*}
\newline

\noindent $\underline{T(5,11)}$
\begin{enumerate}[label=(\arabic*)]

    \item The rectangular lattice from $G(T(5,11))$ is given by 
\begin{figure}[h]
    \centering
    \includegraphics[scale=0.4]{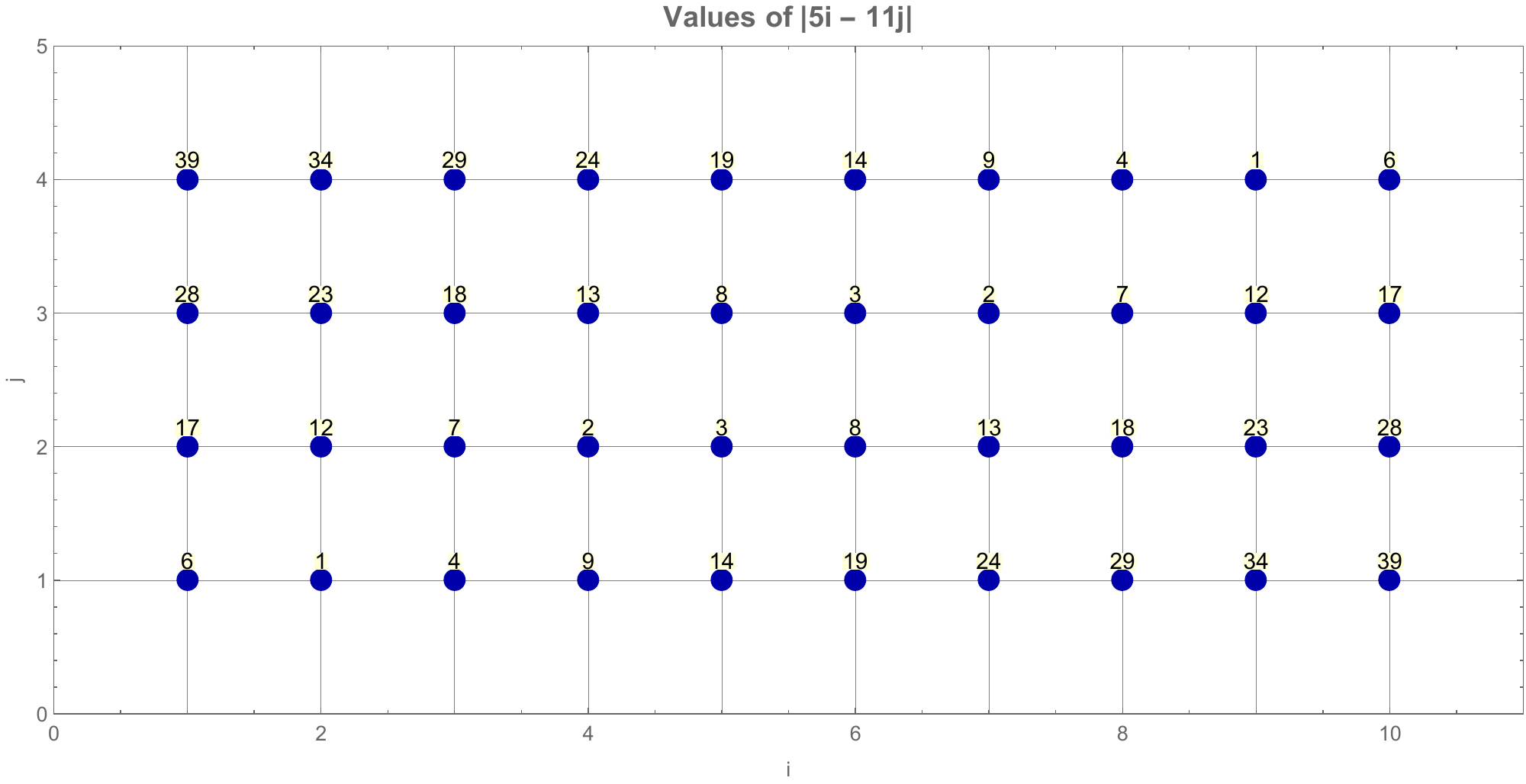}
\end{figure}
 
	\item The vertical symmetry line is $i=5.5$.
	
	\item After folding, we get 
	$$\lac (39,6), (34,1), (29,4), (24,9), (19,14),(28,17),(23,12), (18,7),(13,2),(8,3) \rac$$

\end{enumerate}
After applying the final step,
\begin{align*}
F^{(Q),+}_{T(5,11)} & = q \left(\frac{y^5}{z^{11}}+\frac{y^{11}}{z^5}\right)+q^2\left(\frac{y^5}{z^{22}}+\frac{y^{10}}{z^{11}}+\frac{y^{11}}{z^{10}}+\frac{y^{22}}{z^5}\right)+q^3 \left(\frac{y^5}{z^{33}}+\frac{y^{11}}{z^{15}}+\frac{y^{15}}{z^{11}}+\frac{y^{33}}{z^5}\right)\\
& +q^4\left(\frac{y^5}{z^{44}}+\frac{y^{10}}{z^{22}}+\frac{y^{11}}{z^{20}}+\frac{y^{20}}{z^{11}}+\frac{y^{22}}{z^{10}}+\frac{y^{44}}{z^5}\right)+q^5 \left(\frac{y^{11}}{z^{25}}+\frac{y^{25}}{z^{11}}\right)\\
& +q^6\left(\frac{y^{10}}{z^{33}}+\frac{y^{11}}{z^{30}}+\frac{y^{15}}{z^{22}}+\frac{y^{22}}{z^{15}}+\frac{y^{30}}{z^{11}}+\frac{y^{33}}{z^{10}}\right) +q^7 \left(\frac{y^{11}}{z^{35}}+\frac{y^{35}}{z^{11}}\right)\\
& +q^8\left(\frac{y^{10}}{z^{44}}+\frac{y^{11}}{z^{40}}+\frac{y^{20}}{z^{22}}+\frac{y^{22}}{z^{20}}+\frac{y^{40}}{z^{11}}+\frac{y^{44}}{z^{10}}\right)+q^9\left(\frac{y^{11}}{z^{45}}+\frac{y^{15}}{z^{33}}+\frac{y^{33}}{z^{15}}+\frac{y^{45}}{z^{11}}\right)\\
	& +q^{10} \left(\frac{y^{11}}{z^{50}}+\frac{y^{22}}{z^{25}}+\frac{y^{25}}{z^{22}}+\frac{y^{50}}{z^{11}}\right)+q^{12}  \left(\frac{y^{15}}{z^{44}}+\frac{y^{20}}{z^{33}}+\frac{y^{22}}{z^{30}}+\frac{y^{30}}{z^{22}}+\frac{y^{33}}{z^{20}}+\frac{y^{44}}{z^{15}}\right) + \cdots
\end{align*}
\newline

\noindent $\underline{T(5,12)}$
\begin{enumerate}[label=(\arabic*)]

    \item The rectangular lattice from $G(T(5,12))$ is given by 
\begin{figure}[h]
    \centering
    \includegraphics[scale=0.4]{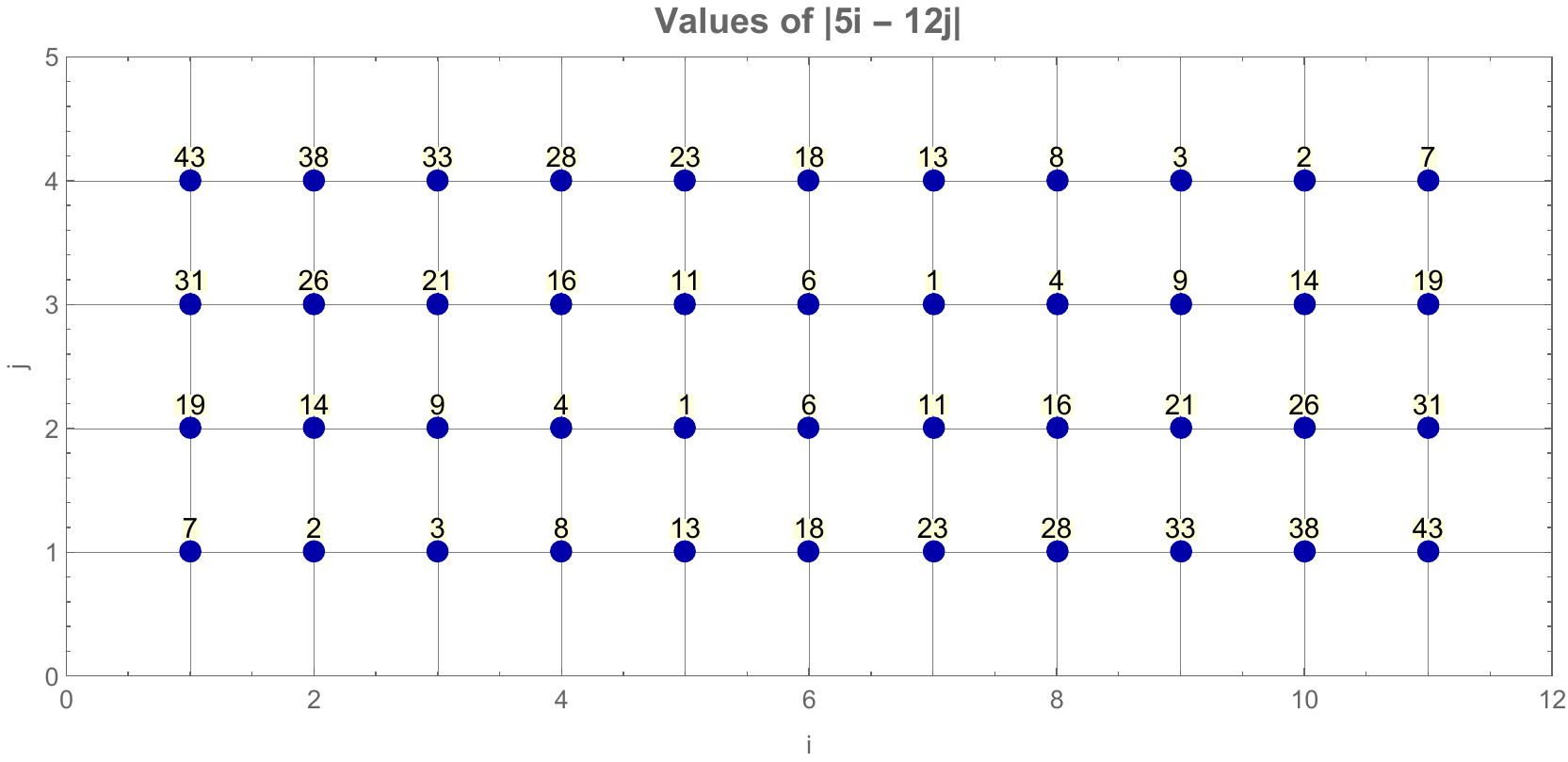}
\end{figure}
 
	\item The vertical symmetry line is $i=6$.
	
	\item After folding, we get 
	$$\lac (43,7), (38,2), (33,3), (28,8), (23,13),(31,19),(26,14), (21,9),(16,4),(11,1) \rac$$

	\item From the line, we have $\lac 6,18 \rac$ and 
\newline
		$
	\epsilon_{m,m+6} =  \begin{cases}
+1, \, m \equiv 24,30  \quad \text{mod} \, 60\\
-1, \,  m \equiv 54,0 \quad \text{mod} \, 60\\
0,  \, \text{otherwise}
\end{cases}
	$
		$
	\epsilon_{m,m+18} =  \begin{cases}
+1, \, m \equiv 12,30  \quad \text{mod} \, 60\\
-1, \,  m \equiv 42,0 \quad \text{mod} \, 60 \\
0,  \, \text{otherwise}
\end{cases}
	$
\end{enumerate}
After applying the final step,
\begin{align*}
F^{(Q),+}_{T(5,12)} & = q \left(\frac{y^5}{z^{12}}+\frac{y^{12}}{z^5}\right)+q^2\left(\frac{y^5}{z^{24}}+\frac{y^{10}}{z^{12}}+\frac{y^{12}}{z^{10}}+\frac{y^{24}}{z^5}\right)+q^3\left(\frac{y^5}{z^{36}}+\frac{y^{12}}{z^{15}}+\frac{y^{15}}{z^{12}}+\frac{y^{36}}{z^5}\right)\\
& +q^4 \left(\frac{y^5}{z^{48}}+\frac{y^{10}}{z^{24}}+\frac{y^{12}}{z^{20}}+\frac{y^{20}}{z^{12}}+\frac{y^{24}}{z^{10}}+\frac{y^{48}}{z^5}\right)+q^5 \left(\frac{y^{12}}{z^{25}}+\frac{y^{25}}{z^{12}}\right)\\
& +q^6 \left(\frac{y^{10}}{z^{36}}+\frac{y^{12}}{z^{30}}+\frac{y^{15}}{z^{24}}+\frac{y^{24}}{z^{15}}+\frac{y^{30}}{z^{12}}+\frac{y^{36}}{z^{10}}\right)+q^7 \left(\frac{y^{12}}{z^{35}}+\frac{y^{35}}{z^{12}}\right)\\
& +q^8 \left(\frac{y^{10}}{z^{48}}+\frac{y^{12}}{z^{40}}+\frac{y^{20}}{z^{24}}+\frac{y^{24}}{z^{20}}+\frac{y^{40}}{z^{12}}+ \frac{y^{48}}{z^{10}}\right)+q^9 \left(\frac{y^{12}}{z^{45}}+\frac{y^{15}}{z^{36}}+\frac{y^{36}}{z^{15}}+\frac{y^{45}}{z^{12}}\right)\\
& +q^{10} \left(\frac{y^{12}}{z^{50}}+\frac{y^{24}}{z^{25}}+\frac{y^{25}}{z^{24}}+\frac{y^{50}}{z^{12}}\right)+q^{11}\left(\frac{y^{12}}{z^{55}}+\frac{y^{55}}{z^{12}}\right)\\
& +q^{12} \left(\frac{y^{15}}{z^{48}}+\frac{y^{20}}{z^{36}}+\frac{y^{24}}{z^{30}}+\frac{y^{30}}{z^{24}}+\frac{y^{36}}{z^{20}}+ \frac{y^{48}}{z^{15}}\right) +\cdots
\end{align*}
\newline

\noindent $\underline{T(5,13)}$
\begin{enumerate}[label=(\arabic*)]

    \item The rectangular lattice from $G(T(5,13))$ is given by 
\begin{figure}[h]
    \centering
    \includegraphics[scale=0.4]{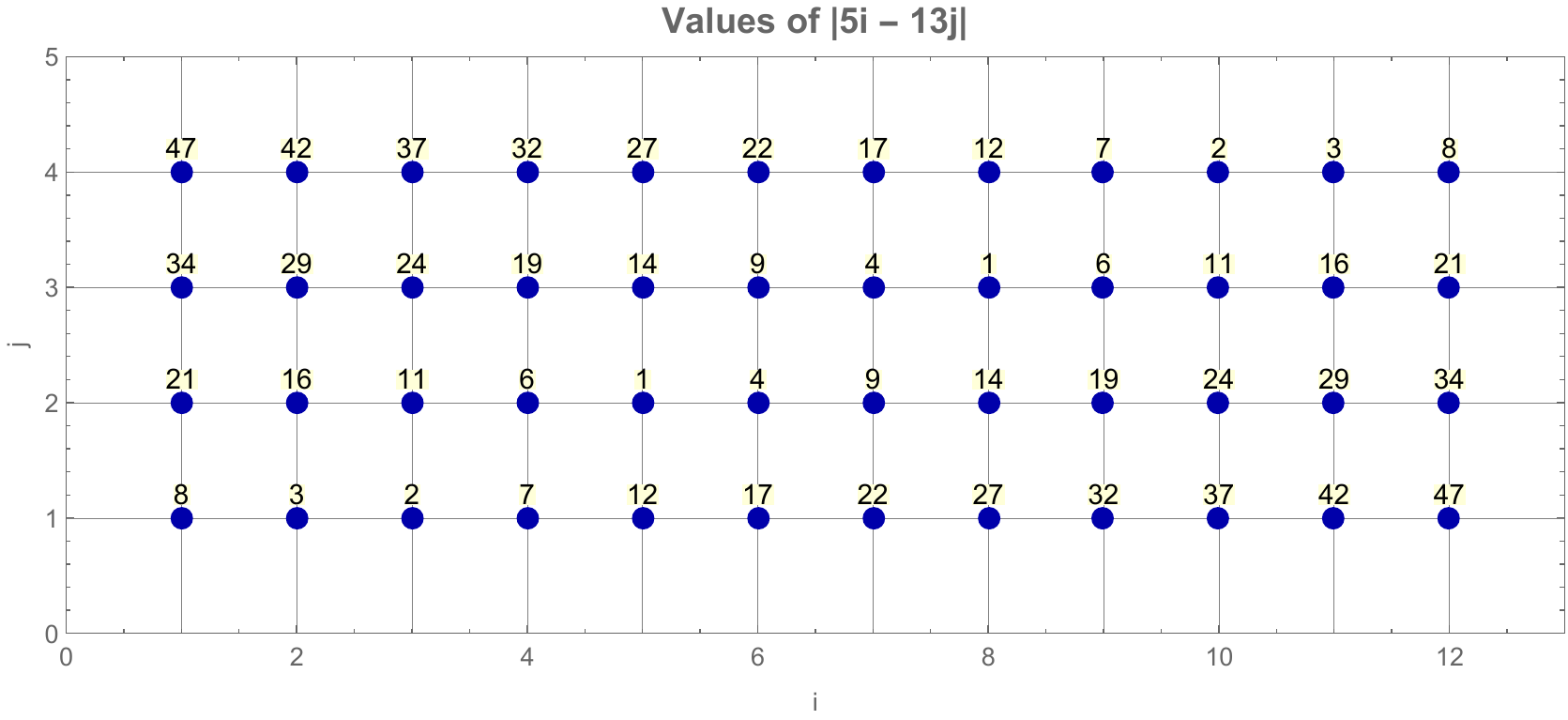}
\end{figure}
 
	\item The vertical symmetry line is $i=6.5$.
	
	\item After folding, we get 
	$$\lac (47,8), (42,3), (37,2), (32,7), (27,12),(22,17),(34,21), (29,16),(24,11),(19,6),(14,1),(9,4) \rac$$
\end{enumerate}
After applying the final step,
\begin{align*}
F^{(Q),+}_{T(5,13)} & = q \left(\frac{y^5}{z^{13}}+\frac{y^{13}}{z^5}\right)+q^2 \left(\frac{y^5}{z^{26}}+\frac{y^{10}}{z^{13}}+\frac{y^{13}}{z^{10}}+\frac{y^{26}}{z^5}\right)+q^3 \left(\frac{y^5}{z^{39}}+\frac{y^{13}}{z^{15}}+\frac{y^{15}}{z^{13}}+\frac{y^{39}}{z^5}\right)\\
& +q^4 \left(\frac{y^5}{z^{52}}+\frac{y^{10}}{z^{26}}+\frac{y^{13}}{z^{20}}+\frac{y^{20}}{z^{13}}+\frac{y^{26}}{z^{10}}+\frac{y^{52}}{z^5}\right)+q^5 \left(\frac{y^{13}}{z^{25}}+\frac{y^{25}}{z^{13}}\right)\\
& +q^6 \left(\frac{y^{10}}{z^{39}}+\frac{y^{13}}{z^{30}}+\frac{y^{15}}{z^{26}}+\frac{y^{26}}{z^{15}}+\frac{y^{30}}{z^{13}}+\frac{y^{39}}{z^{10}}\right)+q^7 \left(\frac{y^{13}}{z^{35}}+\frac{y^{35}}{z^{13}}\right)\\
& +q^8 \left(\frac{y^{10}}{z^{52}}+\frac{y^{13}}{z^{40}}+\frac{y^{20}}{z^{26}}+\frac{y^{26}}{z^{20}}+\frac{y^{40}}{z^{13}}+\frac{y^{52}}{z^{10}}\right)+q^9\left(\frac{y^{13}}{z^{45}}+\frac{y^{15}}{z^{39}}+\frac{y^{39}}{z^{15}}+\frac{y^{45}}{z^{13}}\right)\\
& +q^{10}\left(\frac{y^{13}}{z^{50}}+\frac{y^{25}}{z^{26}}+\frac{y^{26}}{z^{25}}+\frac{y^{50}}{z^{13}}\right)+q^{11}\left(\frac{y^{13}}{z^{55}}+\frac{y^{55}}{z^{13}}\right)\\
& +q^{12}\left(\frac{y^{13}}{z^{60}}+\frac{y^{15}}{z^{52}}+\frac{y^{20}}{z^{39}}+\frac{y^{26}}{z^{30}}+\frac{y^{30}}{z^{26}}+\frac{y^{39}}{z^{20}}+\frac{y^{52}}{z^{15}}+\frac{y^{60}}{z^{13}}\right) +\cdots
\end{align*}
\newline

\noindent $\underline{T(5,14)}$
\begin{enumerate}[label=(\arabic*)]

    \item The rectangular lattice from $G(T(5,14))$ is given by 
\begin{figure}[h]
    \centering
    \includegraphics[scale=0.4]{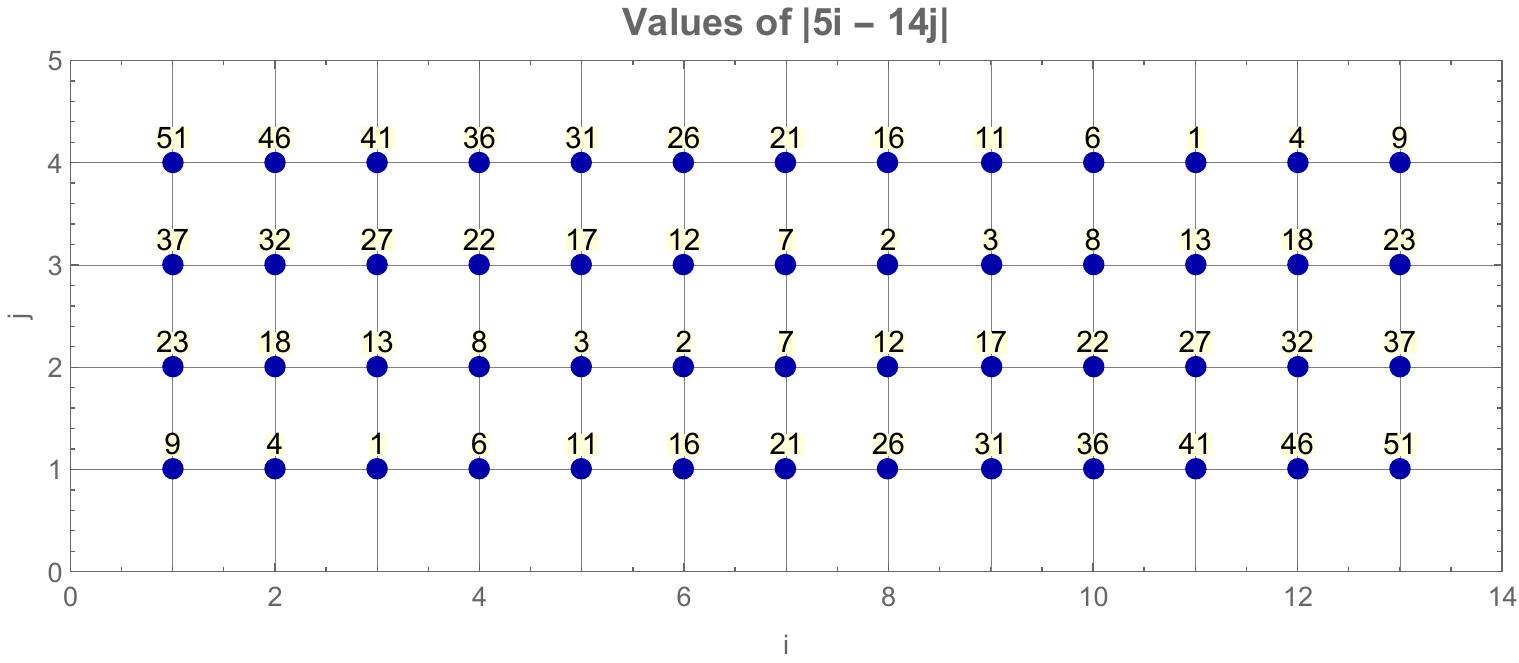}
\end{figure}
 
	\item The vertical symmetry line is $i=7$.
	
	\item After folding, we get 
	$$\lac (51,9), (46,4), (41,1), (36,6), (26,16),(37,23),(32,18), (27,13),(22,8),(17,3),(12,2) \rac$$

	\item From the line, we have $\lac 7,21 \rac$ and
\newline
		$
	\epsilon_{m,m+7} =  \begin{cases}
+1, \, m \equiv 28,35  \quad \text{mod} \, 70\\
-1, \,  m \equiv 63,0 \quad \text{mod} \, 70\\
0,  \, \text{otherwise}
\end{cases}
	$
		$
	\epsilon_{m,m+21} =  \begin{cases}
+1, \, m \equiv 14,35  \quad \text{mod} \, 70\\
-1, \,  m \equiv 49,0 \quad \text{mod} \, 70 \\
0,  \, \text{otherwise}
\end{cases}
	$
\end{enumerate}
After applying the final step,
\begin{align*}
F^{(Q),+}_{T(5,14)} & = q \left(\frac{y^5}{z^{14}}+\frac{y^{14}}{z^5}\right)+q^2 \left(\frac{y^5}{z^{28}}+\frac{y^{10}}{z^{14}}+\frac{y^{14}}{z^{10}}+\frac{y^{28}}{z^5}\right)+q^3 \left(\frac{y^5}{z^{42}}+\frac{y^{14}}{z^{15}}+\frac{y^{15}}{z^{14}}+\frac{y^{42}}{z^5}\right)\\
& + q^4 \left(\frac{y^5}{z^{56}}+\frac{y^{10}}{z^{28}}+\frac{y^{14}}{z^{20}}+\frac{y^{20}}{z^{14}}+\frac{y^{28}}{z^{10}}+\frac{y^{56}}{z^5}\right)+q^5 \left(\frac{y^{14}}{z^{25}}+\frac{y^{25}}{z^{14}}\right)\\
& +q^6 \left(\frac{y^{10}}{z^{42}}+\frac{y^{14}}{z^{30}}+\frac{y^{15}}{z^{28}}+\frac{y^{28}}{z^{15}}+\frac{y^{30}}{z^{14}}+\frac{y^{42}}{z^{10}}\right)+q^7 \left(\frac{y^{14}}{z^{35}}+\frac{y^{35}}{z^{14}}\right)\\
& +q^8 \left(\frac{y^{10}}{z^{56}}+\frac{y^{14}}{z^{40}}+\frac{y^{20}}{z^{28}}+\frac{y^{28}}{z^{20}}+\frac{y^{40}}{z^{14}}+ \frac{y^{56}}{z^{10}}\right)+q^9
   \left(\frac{y^{14}}{z^{45}}+\frac{y^{15}}{z^{42}}+\frac{y^{42}}{z^{15}}+\frac{y^{45}}{z^{14}}\right)\\
& +q^{10} \left(\frac{y^{14}}{z^{50}}+\frac{y^{25}}{z^{28}}+\frac{y^{28}}{z^{25}}+\frac{y^{50}}{z^{14}}\right)+q^{11} \left(\frac{y^{14}}{z^{55}}+\frac{y^{55}}{z^{14}}\right)\\
& +q^{12}\left(\frac{y^{14}}{z^{60}}+\frac{y^{15}}{z^{56}}+\frac{y^{20}}{z^{42}}+\frac{y^{28}}{z^{30}}+\frac{y^{30}}{z^{28}}+\frac{y^{42}}{z^{20}}+\frac{y^{56}}{z^{15}}+\frac{y^{60}}{z^{14}}\right)  +\cdots
\end{align*}
\newline

\noindent $\underline{T(6,7)}$
\begin{enumerate}[label=(\arabic*)]
 
 \item The rectangular lattice from $G(T(6,7))$ is given by 
		\begin{figure}[h!]
    \centering
    \includegraphics[scale=0.4]{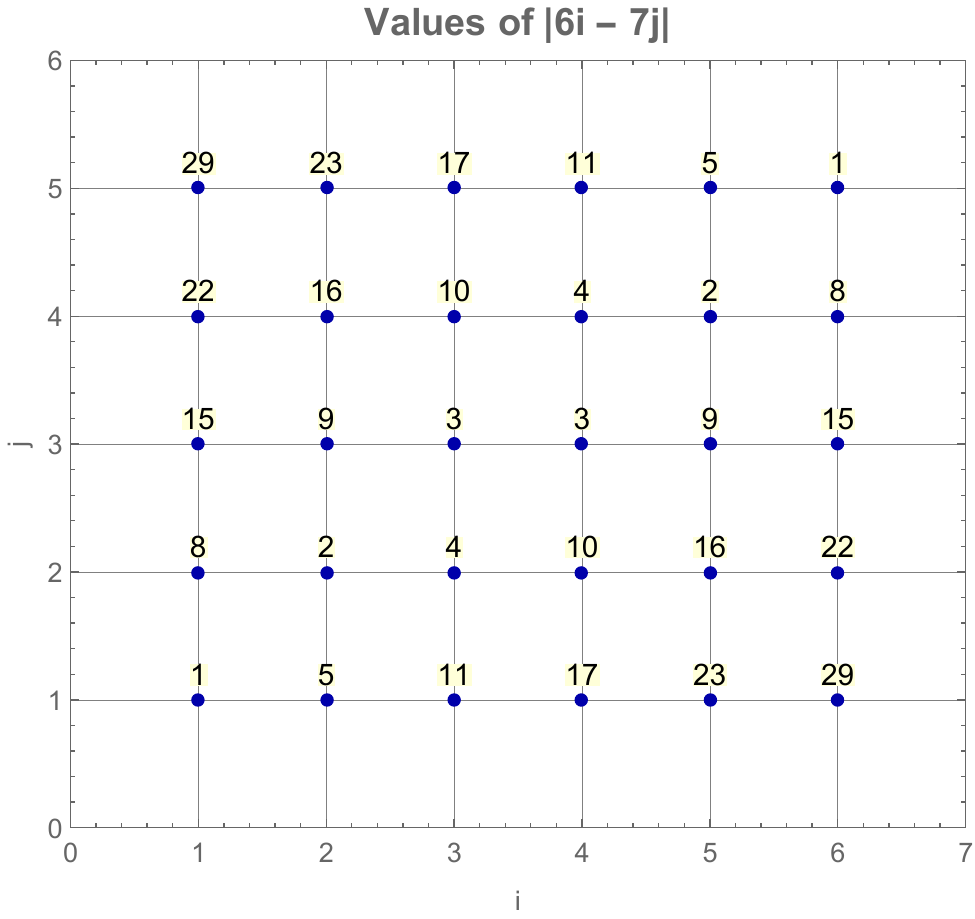}
\end{figure}

  \item The horizontal symmetry line is $j=3$.
	
	\item After folding, we get $\lac (29,1), (23,5), (17,11), (22,8),(16,2),(10,4)\rac$.
	
	\item From the lattice points on the line we have $\lac 3,9,15\rac$.\\
		$
	\epsilon_{m,m+3} =  \begin{cases}
+1, \, m \equiv 18,21  \quad \text{mod} \, 42\\
-1, \,  m \equiv 39,0 \quad \text{mod} \, 42 \\
0,  \, \text{otherwise}
\end{cases}
	$
		$
	\epsilon_{m,m+9} =  \begin{cases}
+1, \, m \equiv 12,21  \quad \text{mod} \, 42\\
-1, \,  m \equiv 33,0 \quad \text{mod} \, 42 \\
0,  \, \text{otherwise}
\end{cases}
	$
	\newline
			$
	\epsilon_{m,m+15} =  \begin{cases}
+1, \, m \equiv 6,21  \quad \text{mod} \, 42\\
-1, \,  m \equiv 27,0 \quad \text{mod} \, 42 \\
0,  \, \text{otherwise}
\end{cases}
	$

\end{enumerate}
After the final step, we get
\begin{align*}
F^{(Q),+}_{T(6,7)} & = q \left(\frac{y^6}{z^7}+\frac{y^7}{z^6}\right)+q^2\left(\frac{y^6}{z^{14}}+\frac{y^7}{z^{12}}+\frac{y^{12}}{z^7}+\frac{y^{14}}{z^6}\right)+q^3\left(\frac{y^6}{z^{21}}+\frac{y^7}{z^{18}}+\frac{y^{18}}{z^7}+\frac{y^{21}}{z^6}\right)\\
	& +q^4\left(\frac{y^6}{z^{28}}+\frac{y^7}{z^{24}}+\frac{y^{12}}{z^{14}}+\frac{y^{14}}{z^{12}}+\frac{y^{24}}{z^7}+\frac{y^{28}}{z^6}\right)+q^5 \left(\frac{y^6}{z^{35}}+\frac{y^7}{z^{30}}+\frac{y^{30}}{z^7}+\frac{y^{35}}{z^6}\right)\\
	& +q^6 \left(\frac{y^7}{z^{36}}+\frac{y^{12}}{z^{21}}+\frac{y^{14}}{z^{18}}+\frac{y^{18}}{z^{14}}+\frac{y^{21}}{z^{12}}+\frac{y^{36}}{z^7}\right) +q^8 \left(\frac{y^{12}}{z^{28}}+\frac{y^{14}}{z^{24}}+\frac{y^{24}}{z^{14}}+\frac{y^{28}}{z^{12}}\right)\\
	& +q^9 \left(\frac{y^{18}}{z^{21}}+\frac{y^{21}}{z^{18}}\right) +q^{10}\left(\frac{y^{12}}{z^{35}}+\frac{y^{14}}{z^{30}}+\frac{y^{30}}{z^{14}}+\frac{y^{35}}{z^{12}}\right)\\
	& +q^{12} \left(\frac{y^{14}}{z^{36}}+\frac{y^{18}}{z^{28}}+\frac{y^{21}}{z^{24}}+\frac{y^{24}}{z^{21}}+\frac{y^{28}}{z^{18}}+\frac{y^{36}}{z^{14}}\right)+q^{13} \left(-\frac{y^{13}}{z^{42}}-\frac{y^{42}}{z^{13}}\right) + \cdots
\end{align*}
\newline

\noindent $\underline{T(6,11)}$
\begin{enumerate}[label=(\arabic*)]
 
 \item The rectangular lattice from $G(T(6,11))$ is given by 
		\begin{figure}[h!]
    \centering
    \includegraphics[scale=0.4]{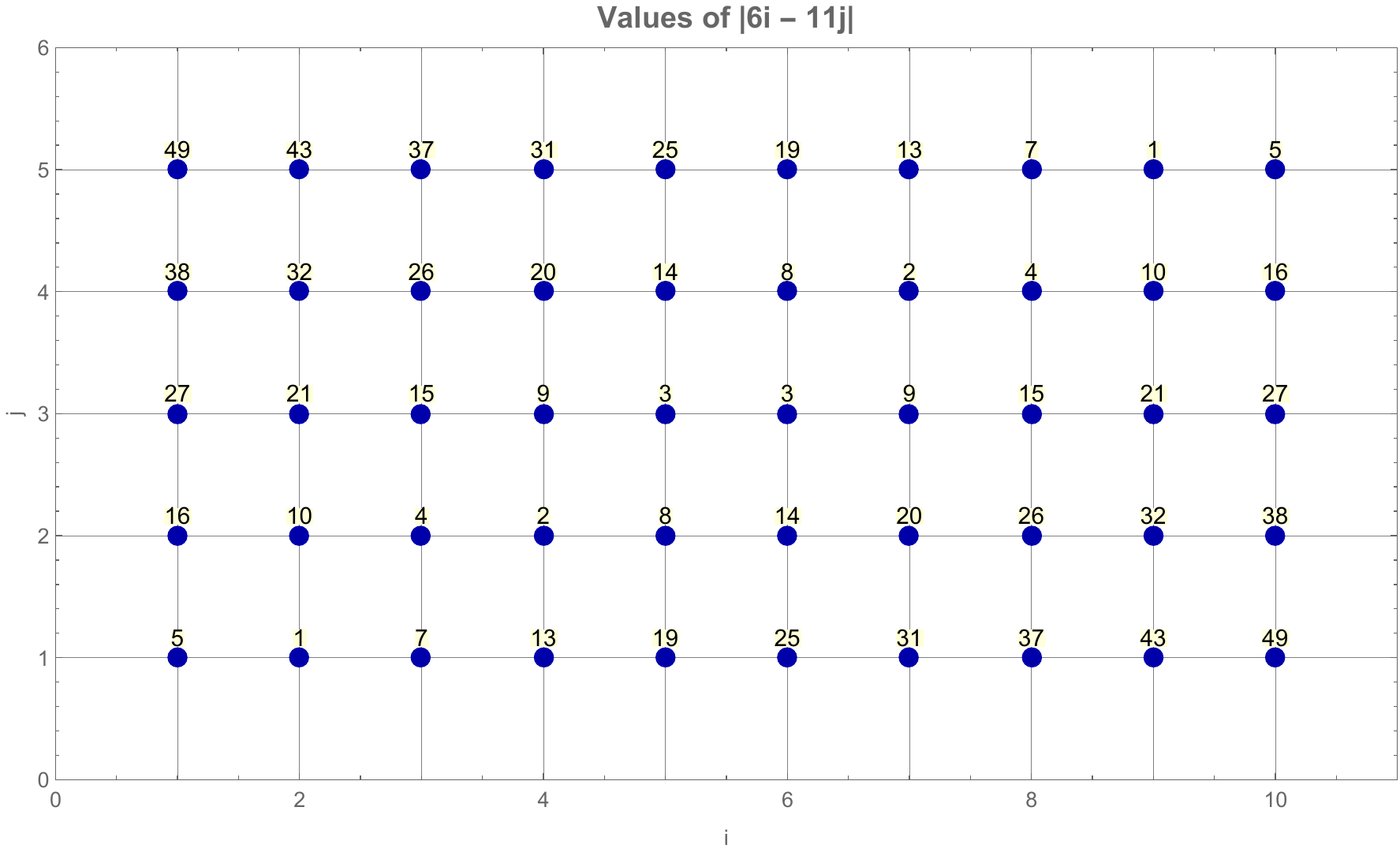}
\end{figure}

  \item The horizontal symmetry line is $j=3$.
	
	\item After folding, we get 
	$$\lac (49,5), (43,1), (37,7), (31,13),(25,19),(38,16),(32,10),(26,4),(20,2),(14,8)\rac $$.
	
	\item From the lattice points on the line we have $\lac 3,9,15,21,27\rac$.\\
		$
	\epsilon_{m,m+3} =  \begin{cases}
+1, \, m \equiv 30,33  \quad \text{mod} \, 66\\
-1, \,  m \equiv 63,0 \quad \text{mod} \, 66 \\
0,  \, \text{otherwise}
\end{cases}
	$
		$
	\epsilon_{m,m+9} =  \begin{cases}
+1, \, m \equiv 24,33  \quad \text{mod} \, 66\\
-1, \,  m \equiv 57,0 \quad \text{mod} \, 66 \\
0,  \, \text{otherwise}
\end{cases}
	$
	\newline
			$
	\epsilon_{m,m+15} =  \begin{cases}
+1, \, m \equiv 18,33  \quad \text{mod} \, 66\\
-1, \,  m \equiv 51,0 \quad \text{mod} \, 66 \\
0,  \, \text{otherwise}
\end{cases}
	$
				$
	\epsilon_{m,m+21} =  \begin{cases}
+1, \, m \equiv 12,33  \quad \text{mod} \, 66\\
-1, \,  m \equiv 45,0 \quad \text{mod} \, 66 \\
0,  \, \text{otherwise}
\end{cases}
	$
		\newline
			$
	\epsilon_{m,m+27} =  \begin{cases}
+1, \, m \equiv 6,33  \quad \text{mod} \, 66\\
-1, \,  m \equiv 39,0 \quad \text{mod} \, 66 \\
0,  \, \text{otherwise}
\end{cases}
	$
	\end{enumerate}
After applying the final step,
\begin{align*}
F^{(Q),+}_{T(6,11)} & = q \left(\frac{y^6}{z^{11}}+\frac{y^{11}}{z^6}\right)+q^2 \left(\frac{y^6}{z^{22}}+\frac{y^{11}}{z^{12}}+\frac{y^{12}}{z^{11}}+\frac{y^{22}}{z^6}\right)+q^3 \left(\frac{y^6}{z^{33}}+\frac{y^{11}}{z^{18}}+\frac{y^{18}}{z^{11}}+\frac{y^{33}}{z^6}\right)\\
 & +q^4\left(\frac{y^6}{z^{44}}+\frac{y^{11}}{z^{24}}+\frac{y^{12}}{z^{22}}+\frac{y^{22}}{z^{12}}+\frac{y^{24}}{z^{11}}+\frac{y^{44}}{z^6}\right)+q^5
   \left(\frac{y^6}{z^{55}}+\frac{y^{11}}{z^{30}}+\frac{y^{30}}{z^{11}}+\frac{y^{55}}{z^6}\right)\\
	& +q^6\left(\frac{y^{11}}{z^{36}}+\frac{y^{12}}{z^{33}}+\frac{y^{18}}{z^{22}}+\frac{y^{22}}{z^{18}}+\frac{y^{33}}{z^{12}}+\frac{y^{36}}{z^{11}}\right)+q^7 \left(\frac{y^{11}}{z^{42}}+\frac{y^{42}}{z^{11}}\right)\\
	& +q^8 \left(\frac{y^{11}}{z^{48}}+\frac{y^{12}}{z^{44}}+\frac{y^{22}}{z^{24}}+\frac{y^{24}}{z^{22}}+\frac{y^{44}}{z^{12}}+\frac{y^{48}}{z^{11}}\right)+q^9
   \left(\frac{y^{11}}{z^{54}}+\frac{y^{18}}{z^{33}}+\frac{y^{33}}{z^{18}}+\frac{y^{54}}{z^{11}}\right)\\
	& +q^{10}\left(\frac{y^{11}}{z^{60}}+\frac{y^{12}}{z^{55}}+\frac{y^{22}}{z^{30}}+\frac{y^{30}}{z^{22}}+\frac{y^{55}}{z^{12}}+\frac{y^{60}}{z^{11}}\right)\\
	& +q^{12}\left(\frac{y^{18}}{z^{44}}+\frac{y^{22}}{z^{36}}+\frac{y^{24}}{z^{33}}+\frac{y^{33}}{z^{24}}+\frac{y^{36}}{z^{22}}+\frac{y^{44}}{z^{18}}\right) + \cdots
\end{align*}
\newline

\noindent $\underline{T(6,13)}$
\begin{enumerate}[label=(\arabic*)]
 
 \item The rectangular lattice from $G(T(6,13))$ is given by 
		\begin{figure}[h!]
    \centering
    \includegraphics[scale=0.4]{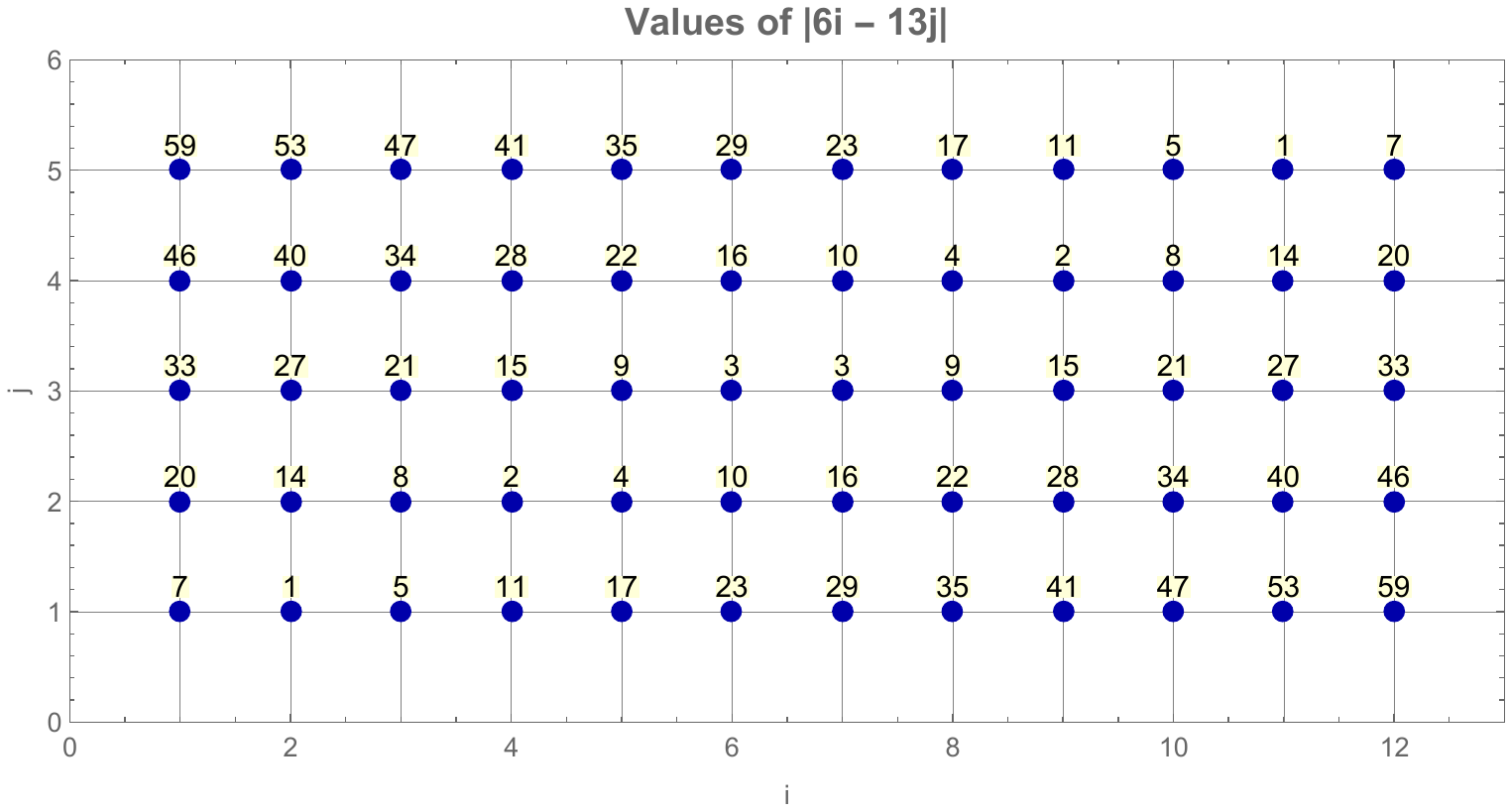}
\end{figure}

  \item The horizontal symmetry line is $j=3$.
	
	\item After folding, we get 
	$$\lac (59,7), (53,1), (47,5), (41,11),(35,17),(29,23),(46,20),(40,14),(34,8),(28,2), \right.$$
	$	\left. (22,4),(16,10)\rac $.
	
	\item From the lattice points on the line we have $\lac 3,9,15,21,27,33\rac$. 
	\end{enumerate}
After applying the final step,
\begin{align*}
F^{(Q),+}_{T(6,13)} & =q \left(\frac{y^6}{z^{13}}+\frac{y^{13}}{z^6}\right)+q^2\left(\frac{y^6}{z^{26}}+\frac{y^{12}}{z^{13}}+\frac{y^{13}}{z^{12}}+\frac{y^{26}}{z^6}\right)+q^3 \left(\frac{y^6}{z^{39}}+\frac{y^{13}}{z^{18}}+\frac{y^{18}}{z^{13}}+\frac{y^{39}}{z^6}\right)\\
& +q^4\left(\frac{y^6}{z^{52}}+\frac{y^{12}}{z^{26}}+\frac{y^{13}}{z^{24}}+\frac{y^{24}}{z^{13}}+\frac{y^{26}}{z^{12}}+\frac{y^{52}}{z^6}\right)+q^5 \left(\frac{y^6}{z^{65}}+\frac{y^{13}}{z^{30}}+\frac{y^{30}}{z^{13}}+\frac{y^{65}}{z^6}\right)\\
& +q^6 \left(\frac{y^{12}}{z^{39}}+\frac{y^{13}}{z^{36}}+\frac{y^{18}}{z^{26}}+\frac{y^{26}}{z^{18}}+\frac{y^{36}}{z^{13}}+\frac{y^{39}}{z^{12}}\right)+q^7 \left(\frac{y^{13}}{z^{42}}+\frac{y^{42}}{z^{13}}\right)\\
& +q^8\left(\frac{y^{12}}{z^{52}}+\frac{y^{13}}{z^{48}}+\frac{y^{24}}{z^{26}}+\frac{y^{26}}{z^{24}}+\frac{y^{48}}{z^{13} }+\frac{y^{52}}{z^{12}}\right)+q^9\left(\frac{y^{13}}{z^{54}}+\frac{y^{18}}{z^{39}}+\frac{y^{39}}{z^{18}}+\frac{y^{54}}{z^{13}}\right)\\
& +q^{10}\left(\frac{y^{12}}{z^{65}}+\frac{y^{13}}{z^{60}}+\frac{y^{26}}{z^{30}}+\frac{y^{30}}{z^{26}}+\frac{y^{60}}{z^{13}}+\frac{y^{65}}{z^{12}}\right)+q^{11} \left(\frac{y^{13}}{z^{66}}+\frac{y^{66}}{z^{13}}\right)\\
& +q^{12} \left(\frac{y^{13}}{z^{72}}+\frac{y^{18}}{z^{52}}+\frac{y^{24}}{z^{39}}+\frac{y^{26}}{z^{36}}+\frac{y^{36}}{z^{26}}+\frac{y^{39}}{z^{24}}+\frac{y^{52}}{z^{18}}+\frac{y^{72}}{z^{13}}\right) + \cdots
\end{align*}
\newline

\noindent $\underline{T(6,17)}$
\begin{enumerate}[label=(\arabic*)]
 
 \item The rectangular lattice from $G(T(6,17))$ is given by 
		\begin{figure}[h!]
    \centering
    \includegraphics[scale=0.4]{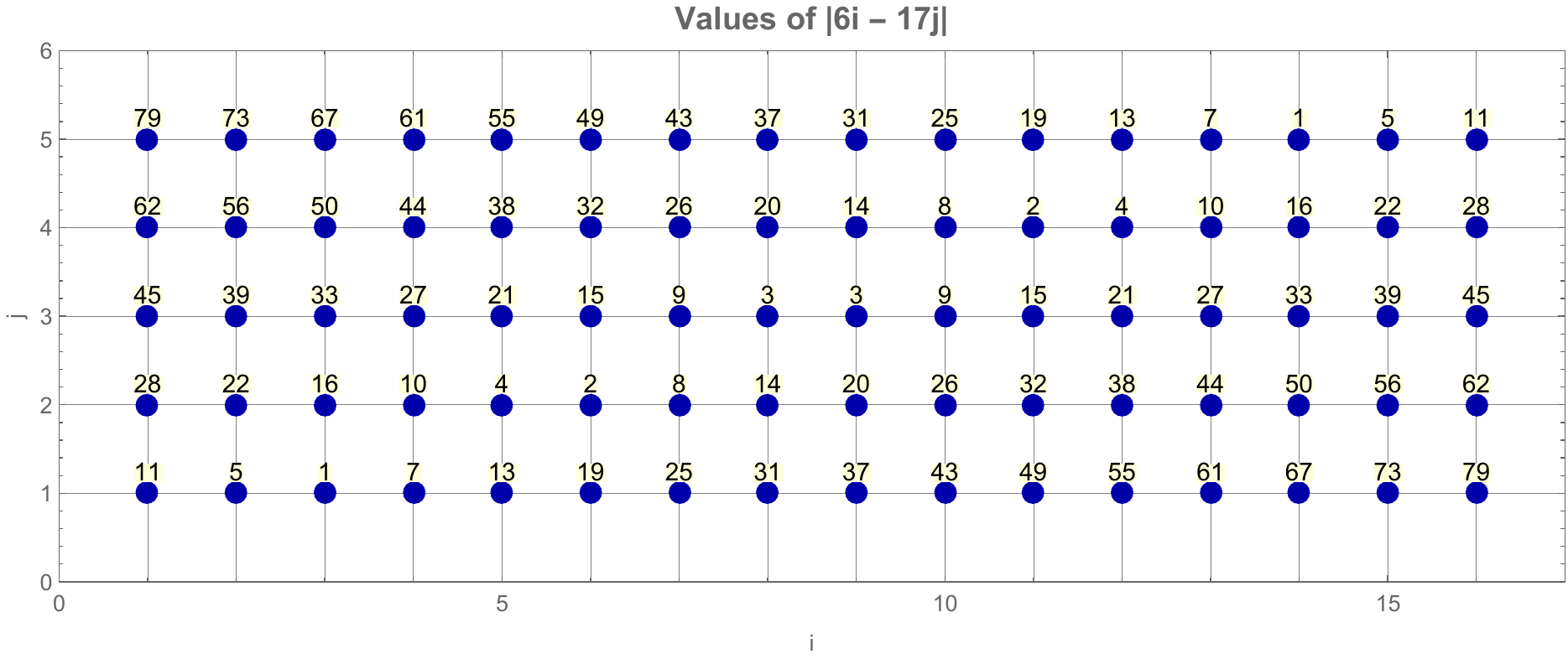}
\end{figure}

  \item The horizontal symmetry line is $j=3$.
	
	\item After folding, we get 
	$$\lac (79,11), (73,5), (67,1), (61,7),(55,13),(49,19),(43,25),(37,31),(62,28),(56,22), \right.$$
	$	\left. (50,16),(44,10),(38,4),(32,2),(26,8),(20,14)\rac $.
	
	\item From the lattice points on the line we have $\lac 3,9,15,21,27,33,39,45\rac$. 
\end{enumerate}
After applying the final step,
\begin{align*}
F^{(Q),+}_{T(6,17)} & =q \left(\frac{y^6}{z^{17}}+\frac{y^{17}}{z^6}\right)+q^2 \left(\frac{y^6}{z^{34}}+\frac{y^{12}}{z^{17}}+\frac{y^{17}}{z^{12}}+\frac{y^{34}}{z^6}\right)+q^3 \left(\frac{y^6}{z^{51}}+\frac{y^{17}}{z^{18}}+\frac{y^{18}}{z^{17}}+\frac{y^{51}}{z^6}\right)\\
& +q^4 \left(\frac{y^6}{z^{68}}+\frac{y^{12}}{z^{34}}+\frac{y^{17}}{z^{24}}+\frac{y^{24}}{z^{17}}+\frac{y^{34}}{z^{12}}+\frac{y^{68}}{z^6}\right)+q^5\left(\frac{y^6}{z^{85}}+\frac{y^{17}}{z^{30}}+\frac{y^{30}}{z^{17}}+\frac{y^{85}}{z^6}\right)\\
& +q^6 \left(\frac{y^{12}}{z^{51}}+\frac{y^{17}}{z^{36}}+\frac{y^{18}}{z^{34}}+\frac{y^{34}}{z^{18}}+\frac{y^{36}}{z^{17}}+\frac{y^{51}}{z^{12}}\right)+q^7 \left(\frac{y^{17}}{z^{42}}+\frac{y^{42}}{z^{17}}\right)\\
& +q^8 \left(\frac{y^{12}}{z^{68}}+\frac{y^{17}}{z^{48}}+\frac{y^{24}}{z^{34}}+\frac{y^{34}}{z^{24}}+\frac{y^{48}}{z^{17}}+\frac{y^{68}}{z^{12}}\right)+q^9 \left(\frac{y^{17}}{z^{54}}+\frac{y^{18}}{z^{51}}+\frac{y^{51}}{z^{18}}+\frac{y^{54}}{z^{17}}\right)\\
& +q^{10} \left(\frac{y^{12}}{z^{85}}+\frac{y^{17}}{z^{60}}+\frac{y^{30}}{z^{34}}+\frac{y^{34}}{z^{30}}+\frac{y^{60}}{z^{17} }+\frac{y^{85}}{z^{12}}\right)+q^{11} \left(\frac{y^{17}}{z^{66}}+\frac{y^{66}}{z^{17}}\right)\\
& +q^{12} \left(\frac{y^{17}}{z^{72}}+\frac{y^{18}}{z^{68}}+\frac{y^{24}}{z^{51}}+\frac{y^{34}}{z^{36}}+\frac{y^{36}}{z^{34} }+\frac{y^{51}}{z^{24}}+\frac{y^{68}}{z^{18}}+\frac{y^{72}}{z^{17}}\right)+ \cdots
\end{align*}
\newline

\noindent Classical limits of torus knots in the family in Section 4 are
\begin{align*}
\lim_{q \rightarrow 1} F_{T(4,11)}^{(Q),+} (y,z,q) & = \sum_{ \substack {r\in G \\ r \neq 2,6,10,14,18 } }  \lb \frac{1}{z^r} + y^r \rb   \frac{H_r (w)}{\Delta_{T(4,5)}(w)} +  \lb \frac{1}{z^{2}} + y^{2} \rb  \frac{\Delta_{T(2,11)}(w) }{\Delta_{T(4,11)}(w)} w^{10}\\
 & +  \lb \frac{1}{z^{6}} + y^{6} \rb  \frac{\Delta_{C_{(2,11)}(3_1)}(w) }{\Delta_{T(4,11)}(w)} w^{8} +  \lb \frac{1}{z^{10}} + y^{10} \rb  \frac{\Delta_{C_{(2,11)}(5_1)}(w) }{\Delta_{T(4,11)}(w)} w^{6}\\
 & +  \lb \frac{1}{z^{14}} + y^{14} \rb  \frac{\Delta_{C_{(2,11)}(7_1)}(w) }{\Delta_{T(4,11)}(w)} w^{4} +  \lb \frac{1}{z^{18}} + y^{18} \rb  \frac{\Delta_{C_{(2,11)}(9_1)}(w) }{\Delta_{T(4,11)}(w)} w^{2	}\\
\lim_{q \rightarrow 1} F_{T(4,13)}^{(Q),+} (y,z,q) & = \sum_{\substack{ r\in G \\ r\neq 2,6,10,14,18,22 }}  \lb \frac{1}{z^r} + y^r \rb   \frac{H_r (w)}{\Delta_{T(4,13)}(w)} +  \lb \frac{1}{z^{2}} + y^{2} \rb  \frac{\Delta_{T(2,13)}(w) }{\Delta_{T(4,13)}(w)} w^{12}\\
 & +  \lb \frac{1}{z^{6}} + y^{6} \rb  \frac{\Delta_{C_{(2,13)}(3_1)}(w) }{\Delta_{T(4,13)}(w)} w^{10} +  \lb \frac{1}{z^{10}} + y^{10} \rb  \frac{\Delta_{C_{(2,13)}(5_1)}(w) }{\Delta_{T(4,13)}(w)} w^{8}\\
& +  \lb \frac{1}{z^{14}} + y^{14} \rb  \frac{\Delta_{C_{(2,13)}(7_1)}(w) }{\Delta_{T(4,13)}(w)} w^{6}+  \lb \frac{1}{z^{18}} + y^{18} \rb  \frac{\Delta_{C_{(2,13)}(9_1)}(w) }{\Delta_{T(4,13)}(w)} w^{4}\\
& +  \lb \frac{1}{z^{22}} + y^{22} \rb  \frac{\Delta_{C_{(2,13)}(11_1)}(w) }{\Delta_{T(4,13)}(w)} w^{2}\\
\end{align*}
\newline
\noindent Roots of unity limits of torus knots in Section 5 are

\noindent \underline{T(2,3)} $p=5$
$$
D^{+}_1 = w^4 + w^3 - \zeta_5 w - \zeta_{5}^2 - w^{-1} + \zeta_{5}^2 w^{-3} + \zeta_{5} w^{-4}
$$
\noindent \underline{T(2,5)} $p=5$
\begin{align*}
D^{+}_1 & =  w^8 + w^7 - \phi^{-1} \zeta_5 w^3  - \phi^{-1} \zeta_{5}^{-1} w^2 +  \phi^{-1} \zeta_{5}^{-1/2} w^{-2} +  \phi^{-1} \zeta_{5}^{1/2} w^{-3} -   \zeta_{5}^{1/2} w^{-7}  - \zeta_{5}^{-1/2} w^{-8}\\
D^{+}_3 & = w^9 + w^6 -  \phi \zeta_{5}^{3/4}w^4  - \phi \zeta_{5}^{-3/4}w  + \phi \zeta_{5} w^{-1} + \phi \zeta_{5}^{-1} w^{-4} +  \zeta_{5}^{-1} w^{-6} + \zeta_{5} w^{-9}
\end{align*}
where $\phi = (1 + \sqrt{5})/2 $ is the Golden ratio.\\

\noindent \underline{T(2,7)} $p=2$
\begin{align*}
D^{+}_1 & = w^3-\frac{1}{w^3}+w^2+\frac{1}{w^2}-w+\frac{1}{w}-1 \\
D^{+}_3 & = w^4+\frac{1}{w^4}-w^2-\frac{1}{w^2}+w-\frac{1}{w}+1 \\
D^{+}_5 & = w^5-\frac{1}{w^5}-w^3+\frac{1}{w^3}+w-\frac{1}{w}+1 \\
\end{align*}

\noindent $p=3$
\begin{align*}
D^{+}_1 & = w^6 + w^5 - w^3 -w^2 +1 -  \zeta_{3} w^{-2} - w^{-3}+  \zeta_{3}w^{-5} + w^{-6} \\
D^{+}_3 & = w^7 + \zeta_{3}^{1/2} - \zeta_{3}^{1/2} w^{-7} \\
D^{+}_5 & =  w^8 - w^5 + w^3 +w^2 -\zeta_{3} w -1 -  w^{-1}+  w^{-3}-\zeta_{3}w^{-5} + \zeta_{3}w^{-8}\\
\end{align*}

\noindent $p=4$
\begin{align*}
D^{+}_1 & =-\frac{ \zeta_{4}}{w^9}+\frac{1}{w^8}+\frac{\zeta_{4}}{w^5}-\frac{1}{w^4}-\frac{\zeta_{4}}{w^2}+  1 +\zeta_{4} w^2-w^4-w^5+w^8+w^9  \\
D^{+}_3 & = -\frac{1}{w^{10}}+\frac{\zeta_{4}}{w^7}+\frac{1}{w^6}-\frac{1}{w^2} -\zeta_{4} +w^2-w^6+w^7+w^{10} \\
D^{+}_5 & = \frac{\zeta_{4}}{w^{11}}-\frac{\zeta_{4}}{w^7}-\frac{1}{w^6}-\frac{\zeta_{4}}{w^4}+\frac{\zeta_{4}}{w^3}+\frac{1}{w^2}+ \zeta_{4}-w^2+w^3-\zeta_{4} w^4+w^6-w^7+w^{11} \\
\end{align*}

\noindent \underline{T(3,7)} $p=3$
\begin{align*}
D^{+}_1 & = w^{15} + w^{14} - w^{12} - w^{11} +\zeta_3^{1/2} w^{8} +w^{6} +\zeta_3 w^{5} -w^3 -w^2 -\zeta_3 + \zeta_{3}^{1/2} w^{-1}\\
&  + \zeta_{3}^{1/2} w^{-3}- \zeta_{3} w^{-4} -\zeta_{3}^{1/2} w^{-6} + \zeta_{3} w^{-7} +  \zeta_{3}^{1/2} w^{-12} -  \zeta_{3}^{1/2} w^{-15}\\
D^{+}_2 & = w^{29/2} + w^{25/2} - w^{23/2} - w^{-19/2} + w^{7/2} +\zeta_{3} w^{1/2} +  \zeta_{3}^{-1}w^{-5/2}+  w^{-11/2}\\
&  -\zeta_{3}^{-1}w^{-13/2}+ \zeta_{3}^{-1}w^{-19/2}-w^{-23/2} + w^{-29/2}\\
D^{+}_4 & = w^{33/2} - w^{27/2} + w^{25/2} + \zeta_{3}^{-1} w^{19/2} + w^{15/2} +\zeta_{3} w^{13/2} - w^{9/2} + w^{7/2} \\
& - \zeta_{3}^{-1} w^{1/2} + \zeta_{3} w^{-5/2} -\zeta_{3} w^{-9/2} + w^{-11/2} + \zeta_{3}  w^{-15/2} - \zeta_{3}  w^{-27/2} + \zeta_{3} w^{-33/2} \\
D^{+}_5 & = w^{29/2} - w^{23/2} + w^{19/2} - w^{13/2} + w^{11/2} +\zeta_{3}^{-1} w^{5/2} +  \zeta_{3} w^{-1/2} + w^{-7/2} \\
& - w^{-19/2} - \zeta_{3}  w^{-23/2} +  w^{-25/2} + \zeta_{3} w^{-29/2} \\
D^{+}_8 & =   w^{15} - w^{12} + w^{7} + w^{6} - w^{4} - w^{3} - \zeta_{3} w -\zeta_{3}^{-1} -\zeta_{3}^{-1} w^{-2} -\zeta_{3} w^{-3} - w^{-5}\\
&   + \zeta_{3} w^{-6} - \zeta_{3} w^{-8} - \zeta_{3}^{-1}  w^{-11} -\zeta_{3}  w^{-12} + \zeta_{3}^{-1}  w^{-14} + \zeta_{3}  w^{-15}   \\
D^{+}_{11} & = w^{33/2} - w^{27/2} + w^{15/2} +  w^{11/2} - w^{9/2} +\zeta_{3} w^{5/2} + \zeta_{3}^{-1} w^{-1/2} +  w^{-7/2} \\
& - \zeta_{3}^{-1} w^{-9/2} + \zeta_{3} w^{-13/2} + \zeta_{3}^{-1} w^{-15/2} + \zeta_{3}^{-1} w^{-19/2} + w^{-25/2} - \zeta_{3}^{-1}  w^{-27/2} + \zeta_{3}^{-1} w^{-33/2}
\end{align*}

\noindent $p=4$
\begin{align*}
D^{+}_1 & = -\frac{1}{w^{21}}+\frac{1}{w^{17}}-\frac{1}{w^{13}}-\frac{1}{w^7}+\frac{1}{w^6}+\frac{1}{w^5}+\frac{1}{w^3}-\frac{1}{w^2}-\frac{1}{w}+1-w^4-w^5\\
& +w^6+w^8 +w^9 -w^{10}+w^{14}-w^{16}-w^{17}+w^{20}+w^{21}\\
D^{+}_2 & = w^{41/2}+w^{37/2}-w^{33/2}-w^{29/2}+\zeta_4  w^{23/2}+w^{17/2}-\zeta_4  w^{15/2}-w^{9/2}\\
& -\frac{\zeta_4 }{w^{5/2}} +\frac{1}{w^{7/2}} +\frac{\zeta_4 }{w^{13/2}}-\frac{1}{w^{23/2}}+\frac{1}{w^{31/2}}+\frac{\zeta_4 }{w^{33/2}}-\frac{\zeta_4 }{w^{41/2}}\\
D^{+}_4 & = w^{45/2}- \zeta_4  w^{31/2}-w^{29/2}+ \zeta_4  w^{23/2}+w^{21/2}-w^{9/2}-\zeta_4  w^{7/2}-w^{5/2}+\zeta_4  w^{3/2}\\
& +\frac{1}{w^{3/2}} -\frac{\zeta_4 }{w^{13/2}}-\frac{1}{w^{15/2}}-\frac{\zeta_4 }{w^{17/2}}+\frac{\zeta_4 }{w^{21/2}}+\frac{1}{w^{23/2}}-\frac{\zeta_4 }{w^{37/2}}+\frac{\zeta_4 }{w^{45/2}}+\sqrt{w}+\frac{\zeta_4 }{\sqrt{w}}\\
D^{+}_5 & = w^{41/2}-w^{33/2}+w^{31/2}-w^{23/2}+w^{13/2}+w^{7/2}-w^{5/2}-\frac{1}{w^{9/2}}+\frac{1}{w^{15/2}}\\
& +\frac{1}{w^{17/2}} -\frac{1}{w^{23/2}} +\frac{1}{w^{29/2}}-\frac{1}{w^{33/2}}-\frac{1}{w^{37/2}}+\frac{1}{w^{41/2}}\\
D^{+}_8 & =  \zeta_4 +\frac{1}{w^{21}}+\frac{\zeta_4}{w^{20}}-\frac{1}{w^{17}}-\frac{\zeta_4}{w^{16}}-\frac{\zeta_4}{w^{14}}+\frac{\zeta_4}{w^{10}}+\frac{1}{w^9}+\frac{\zeta_4}{w^8}-\frac{\zeta_4}{w^6}-\frac{1}{w^5}\\
& -\frac{\zeta_4}{w^4}+w +\zeta_4 w^2 +w^3-w^5-\zeta_4 w^6-w^7+w^{13}-w^{17}+w^{21}\\
D^{+}_{11} & = w^{45/2}-w^{37/2}+w^{23/2}+w^{21/2}+w^{17/2}-w^{15/2}-w^{13/2}-w^{3/2}+\frac{1}{w^{3/2}}\\
& +\frac{1}{w^{5/2}} +\frac{1}{w^{7/2}} -\frac{1}{w^{9/2}}-\frac{1}{w^{21/2}}-\frac{1}{w^{23/2}}+\frac{1}{w^{29/2}}+\frac{1}{w^{31/2}}-\frac{1}{w^{45/2}}-\sqrt{w}+\frac{1}{\sqrt{w}}
\end{align*}

\section{Physical Interpretation}

We highlight the features of torus knots $T(s,t)$ in Section 3 that appear in the minimal string theory~\cite{SS1,SS2}~\footnote{The minimal string theory is not the critical string theory, however, it is  exactly solvable. It exhibits the features of the critical theory, for example, D-branes, holography and open/closed duality.}. Its closed string sector is described by minimal (worldsheet) conformal field theory(CFT) $M(s,t)$~\cite{BPZ} and Liouville CFT~\cite{Na,SG}. In the former, It was shown that the physical properties of $M(s,t)$ are determined by the torus knots and their quantum invariants in \cite{HK}.  Specifically, the central charge $c(s,t)$ of $M(s,t)$ is set by
$$
c_{M}(s,t) = 1- \frac{6(s-t)^2}{st}.
$$
In the algorithm in Section 3.1, we observed that $G(T(s,t))$ set in the first step plays the core role in computing the super $F_K$ for all valid $(s,t)$ parameters. This set determines the conformal dimensions of primaries $O_{j,i}$, equivalently the weights of the highest weight irreducible representations of the Virasoro algebra,
$$
\Delta_{(s,t)}(O_{j,i}) = \frac{(si-tj)^2 - (s-t)^2}{4st},\quad 1\leq j\leq s-1,\quad 1\leq i\leq t-1, 
$$
where $(n,m) \in \intg^2$. This informs us that for every lattice point of the plot of $G(T(s,t))$, there is a $O_{j,i}$, which provides the sign functions that control the structure of the super $F_{T(s,t)}$. The above two are ingredients for computing the partition function of the theory, equivalently the character of the above algebra. Furthermore, we conjectured that $|G(T(s,t))|$ is equal to the genus of $T(s,t)$ (Conjecture 1). This value corresponds to the number of
conformal primary fields in $M(s,t)$.
\newline

\noindent In the latter CFT, the coupling constant parameter $b$ of the theory is set by
$$
b^2 = \frac{s}{t},
$$ 
which in turn sets the central charge of the theory via $Q$
$$
c_{L}(s,t)= 1+ 6Q(b)^2 \geq 25,\quad Q(b)=b + \frac{1}{b}.
$$
Moreover, the conformal dimensions of the primaries $e^{2\alpha_{j,i} \phi}$ corresponding to degenerate representation of Virasoro algebra are
\begin{align*}
\Delta (e^{2\alpha_{j,i} \phi}) & = \frac{Q^2}{4} - \lb \frac{Q}{2} - \alpha \rb^2\\
2\alpha_{j,i} & = b(1-i) + \frac{1}{b}(1-j).
\end{align*}
where $\phi(z)$ is the scalar field in the theory.
\newline

\noindent  In minimal string theory, physical operators are built out of minimal, Liouville and ghost operators. In particular, ghost number one operators are given by
\begin{align}
T_{j,i} & = c\bar{c} O_{j,i} e^{2\beta_{j,i}\phi},\quad 1\leq j\leq s-1,\quad 1\leq i\leq t-1\\
2\beta_{j,i} & = \frac{s+t -|si-tj|}{\sqrt{st}}\nonumber
\end{align}
where c and $\bar{c}$ are the ghosts and antighosts, respectively. The second relation ensures the vanishing of the conformal dimensions, which is required by the BRST invariance. Again, we observe the appearance of the $G$-set from the algorithm. These operators are often called tachyons and their numbers are same as that of $e^{2\alpha_{j,i} \phi}$.
\newline

\begin{figure}[t!]
  \centering
  \includegraphics[scale=0.6]{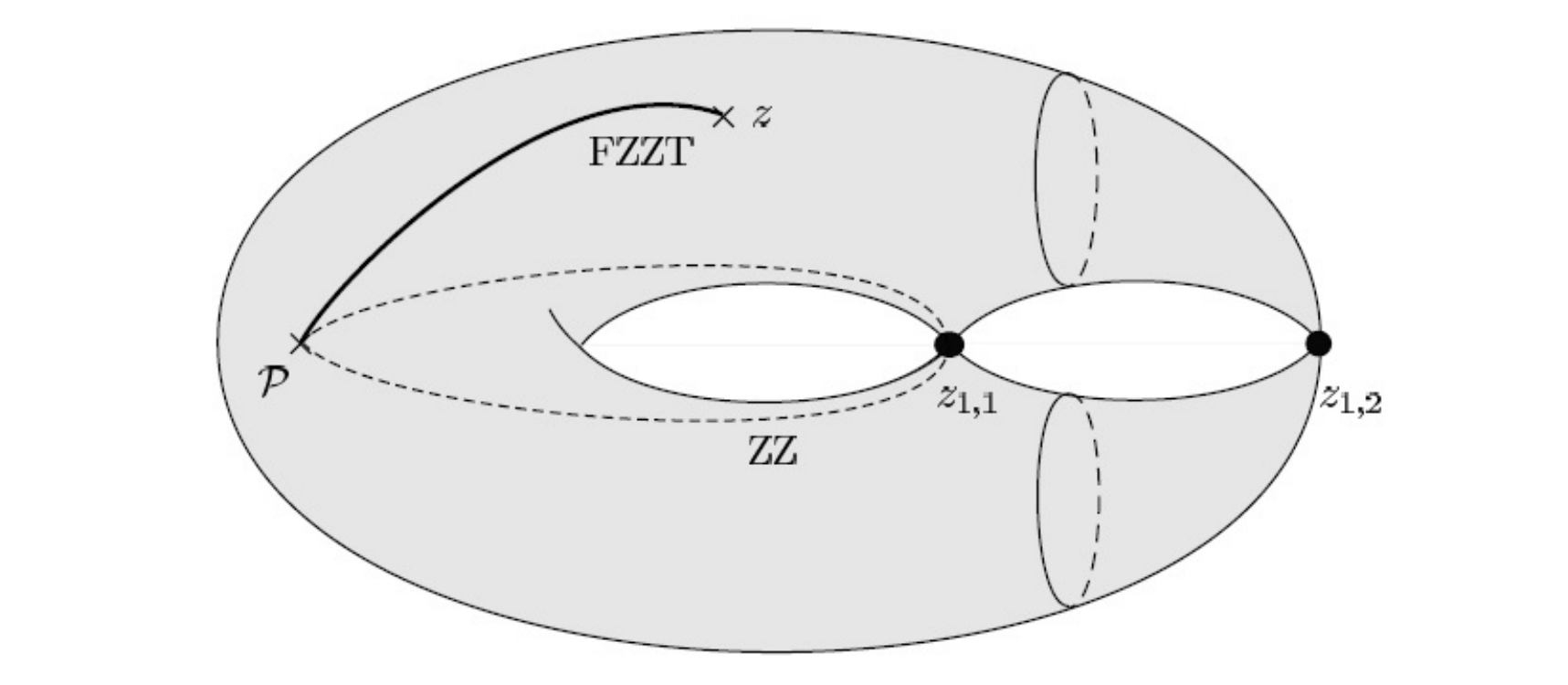}
  \caption{ZZ and FZZT branes from line integrals on $\Sigma_{(s,t)}$~\cite{SS1}.}
\end{figure}

We move onto open string sector. It contains branes from $M(s,t)$ and Liouville CFTs~\footnote{These branes are associated with a Cardy state.}. In the former case, D-branes labelled by $|j,i\rangle$ are in one to one correspondence with the primary operators $O_{j,i}$ of $M(s,t)$, hence, the Virasoro representations. Consequently, there are same number of D-brane states and $O_{j,i}$'s. 
\newline

\noindent There are two kinds of Liouville branes~\cite{FZZ,T,ZZ}: FZZT and ZZ branes. The former lives in the weakly coupled regime and 1-dimensional whereas the latter lives in the strongly coupled regime of the (scalar) field space and 0-dimensional. Furthermore, FZZT branes correspond to the nondegenerate representations whereas ZZ branes correspond to the degenerate representations of the Virasoro algebra. Combining the branes from the CFTs, the independent branes are
\begin{align*}
\text{FZZT} &: |z\rangle \otimes |1,1\rangle, \quad z \in \mathbb{C}\\
\text{ZZ}   &: |j,i\rangle \otimes |1,1\rangle, \quad 1 \leq j \leq s-1, \quad 1 \leq i \leq t-1, \quad tj - si > 0
\end{align*}
The first factors correspond to $M(s,t)$ contributions and the second factors correspond to the Liouville theory. This informs us that for every lattice point of the plot of $G(T(s,t))$ from the algorithm, there is a ZZ brane state. Therefore, from the viewpoint of the open strings, the structure of (8) comes from the ZZ branes; equivalently, from the primary operators $O_{j,i}$ via the closed string sector point of view.
\newline

There is a geometric perspective of the branes. Specifically, the FZZT branes originate as a open contour integral of a certain 1-form on $\Sigma_{(s,t)}$~\footnote{They come from the disk amplitude of the FZZT brane. An algebraic origin is that the tachyons operators (21) form a module whose relations include the Riemann surface equation.}. The ZZ branes arise as a closed contour integral of the 1-form (see Figure 6). The genus of $\Sigma_{(s,t)}$ is the genus of $T(s,t)$ that was conjectured in Section 3.

yjchae@formerstudents.ucdavis.edu
\newline
\noindent URL- https://sites.google.com/view/john-chae/home

\end{document}